\documentclass[11pt,reqno]{amsart}
\usepackage[letterpaper,margin=1.12in]{geometry}
\usepackage{amsmath,amssymb,amsthm,mathtools}
\usepackage{enumitem,etoolbox,microtype,needspace}
\usepackage[hidelinks]{hyperref}
\hypersetup{
  pdftitle={Nonspherical Closed k-Convex Self-Shrinkers for the Flow by Powers of sigma-k},
  pdfauthor={Hui Ma and Lele Zhang},
  pdfsubject={Spherical rigidity and multiplicity for rotational self-shrinkers},
  pdfkeywords={curvature flow, self-shrinkers, strict k-convexity, Hermite functions}}
\makeatletter
\patchcmd{\@settitle}{\uppercasenonmath\@title}{}{}{}
\makeatother
\numberwithin{equation}{section}
\newtheorem{theorem}{Theorem}[section]
\newtheorem{corollary}[theorem]{Corollary}
\newtheorem{lemma}[theorem]{Lemma}
\newtheorem{proposition}[theorem]{Proposition}
\theoremstyle{remark}
\newtheorem*{remark}{Remark}
\newcommand{\R}{\mathbb R}

\newcommand{\ip}[2]{\langle #1,#2\rangle}
\newcommand{\norm}[1]{\left\|#1\right\|}

\newcommand{\dd}{\,\mathrm d}
\newcommand{\sgn}{\operatorname{sgn}}
\newcommand{\ceil}[1]{\left\lceil #1\right\rceil}
\newcommand{\floor}[1]{\left\lfloor #1\right\rfloor}
\newcommand{\ind}{\mathbf 1}
\setlist[enumerate]{label=(\arabic*),leftmargin=*,itemsep=3pt,topsep=4pt}
\allowdisplaybreaks[2]
\title[Nonspherical closed $k$-convex self-shrinkers]{Nonspherical Closed $k$-Convex Self-Shrinkers for the $\sigma_k^\alpha$-Flow}

\author[H.~Ma]{Hui Ma}
\author[L.~Zhang]{Lele Zhang}
\address{Department of Mathematical Sciences, Tsinghua University, Beijing 100084,
P.R. China}
\email[Hui Ma]{ma-h@tsinghua.edu.cn}
\email[Lele Zhang]{zhang-ll25@mails.tsinghua.edu.cn}

\thanks{This project was partially supported by the National Natural Science Foundation of China\newline
(grant numbers~12471048 and~W2521103).}
\date{}

\begin{document}
\begin{abstract}
For $1\le k<n$, we construct nonspherical self-shrinkers for the
$\sigma_k^\alpha$-flow in regimes where strict convexity forces
roundness. Our examples are smooth, closed, embedded hypersurfaces
of revolution in $\mathbb R^{n+1}$. They are strictly $k$-convex
and diffeomorphic to $S^n$. For $\beta=k\alpha>3$, we realize every
neck count from one to $\lceil(\beta-3)/2\rceil$. At each odd integer
$\beta_0=2m+1\ge3$, an explicit dimension bound yields at least $m$
noncongruent examples at $\beta_0$ and at least $m+1$ just below it.
In the latter case two examples have $m$ necks. As $\beta\uparrow\beta_0$,
one pole height stays bounded while the other tends to infinity.
We count turns using a Hermite expansion about the cylinder.
At $\beta_0$ the quadratic term in the equatorial slope gives the dimension bound.
For the $H^2$-flow in $\mathbb R^3$ and the $\sigma_2$-flow in
$\mathbb R^4$, where $H=\sigma_1$, analytic barriers yield at least
two noncongruent examples per flow, each with a single equatorial neck.
\end{abstract}

\maketitle

\section{Introduction and rotational reduction}\label{sec:intro}

For $1\le k<n$ and $k\alpha\ge1$, Gao, Li, and Ma~\cite[Theorem~1.4]{glm2018}
proved that every closed strictly convex self-shrinker for the
$\sigma_k^\alpha$-flow is round. Does strict $k$-convexity suffice?
We construct smooth embedded counterexamples diffeomorphic to $S^n$.
At a neck, the meridional curvature is negative, yet the rotational
curvatures keep the first $k$ elementary symmetric functions positive.
For fixed $n$ and $k$, we can prescribe any positive number of necks
by taking $\alpha$ sufficiently large. Even at fixed $\alpha$, two
solutions with the same number of necks can have different distances
between their poles.

Let $M^n$ be a connected, closed, oriented manifold of dimension $n\ge2$,
and let $X:M^n\to\R^{n+1}$ be a smooth immersion with unit normal $\nu$.
For an embedding we take the outward normal. Our conventions are
$A(V)=\bar\nabla_V\nu$ and $\mathrm{II}(V,W)=\ip{A(V)}{W}$, where
$\bar\nabla$ is the Euclidean connection. For the principal curvatures
$\lambda_1,\ldots,\lambda_n$, write
\[
 \sigma_k=\sum_{1\le i_1<\cdots<i_k\le n}
 \lambda_{i_1}\cdots\lambda_{i_k},\qquad H=\sigma_1,\quad K=\sigma_n .
\]
Strict convexity means that all principal curvatures are positive.
By \emph{strict $k$-convexity} we mean $\sigma_j>0$ for $1\le j\le k$.
Thus strict $1$-convexity is strict mean convexity.

Write $u=\ip{X}{\nu}$ for the support function. For $1\le k\le n$
and $\alpha>0$ we consider the self-shrinker equation
\begin{equation}\label{eq:shrinker}
 \sigma_k^\alpha=u .
\end{equation}
We work on the branch $\sigma_k>0$ in our construction. The speed
is homogeneous of degree $\beta=k\alpha$. Thus for any solution $X$ of
\eqref{eq:shrinker}, the family
\mbox{$X_t=((\beta+1)(T-t))^{1/(\beta+1)}X$}, $t<T$, shrinks
homothetically under the flow
\begin{equation}\label{eq:flow}
 (\partial_t X)^\perp=-\sigma_k^\alpha\nu .
\end{equation}

\medskip
\needspace{6\baselineskip}
\noindent\textbf{Rigidity results.}
For $k=\alpha=1$, Huisken~\cite[Theorem~4.1]{huisken1990} required only $H\ge0$.

\begin{theorem}\label{thm:huisken}
Let $X:M^n\to\R^{n+1}$ be a smooth immersion with $M$ closed and $n\ge2$.
If $H=\ip{X}{\nu}\ge0$ on $M$, then $X(M)=S^n(\sqrt n)$.
\end{theorem}

Strict $n$-convexity is equivalent to strict convexity. The following classification is due to
Brendle, Choi, and Daskalopoulos~\cite[Theorems~4 and~6]{bcd2017}.

\begin{theorem}\label{thm:bcd}
Suppose $K^\alpha=\ip{X}{\nu}$ on a smooth, closed, strictly convex
hypersurface of dimension $n\ge2$. If $\alpha>1/(n+2)$, then $X(M)=S^n(1)$.
If $\alpha=1/(n+2)$, then $X(M)$ is an ellipsoid centered at the origin.
\end{theorem}

For $u=K^{1/(n+2)}$, the affine conormal is $-\nu/u$ and the affine normal is $-X$.
Thus $X(M)$ is an elliptic affine sphere
(Calabi~\cite[pp.~191, 195--196, 198]{calabi1981}).

For $k=n$ and $\alpha=1$, Wang~\cite[Theorem~1.1]{wang2026} removed the convexity assumption.

\begin{theorem}\label{thm:wang}
Let $M^n$ be connected, closed and orientable, with $n\ge2$.
If a smooth immersion $X:M^n\to\R^{n+1}$ admits a smooth global unit
normal $\nu$ with $K=\sigma_n=\ip{X}{\nu}$ on $M$, then $X$ is an
embedding onto the unit sphere $S^n(1)$.
\end{theorem}

Gao, Li, and Ma~\cite[Theorem~A]{glm2018} also allowed a constant term in \eqref{eq:shrinker}.

\begin{theorem}\label{thm:rigidity}
Let $M$ be a smooth, closed, embedded, strictly
convex hypersurface satisfying $\sigma_k^\alpha+C=u$ for some constant
$C$. Then $M$ is a round sphere in either case below.
\begin{enumerate}
\item $1\le k<n$, $C\le0$, and $\alpha\ge1/k$.
\item $k=n$, $C<0$, and $\alpha\ge1/(n+2)$.
\end{enumerate}
\end{theorem}

\medskip
\noindent\textbf{Existence and multiplicity.}
We take $C=0$ in Theorem~\ref{thm:rigidity}(1) and weaken strict
convexity to strict $k$-convexity. We count up to Euclidean congruence
and use the ceiling function $\ceil{\,\cdot\,}$.

\begin{theorem}\label{thm:main}
Fix integers $1\le k<n$. For $\beta>0$ set $\alpha=\beta/k$.
The following lower bounds hold for the number of nonspherical
solutions of \eqref{eq:shrinker} in $\R^{n+1}=\R^n\times\R$.
All the solutions counted here are smooth, closed, embedded, strictly
$k$-convex hypersurfaces diffeomorphic to $S^n$. They are invariant
under rotations about the $z$-axis and reflection across $z=0$.
\begin{enumerate}
\item If $\beta>3$, there are at least $\ceil{(\beta-3)/2}$ solutions.
\item Let $m\ge1$ be an integer and set $\beta_0=2m+1$. Suppose that
\begin{equation}\label{eq:dimension-condition}
 2n<k+\frac{\beta_0(9\beta_0^2+14\beta_0-7)}
 {(\beta_0-1)(\beta_0+3)}.
\end{equation}
At $\beta=\beta_0$ there are at least $m$ solutions. Moreover, there
exists $\varepsilon=\varepsilon(n,k,m)\in(0,1)$ such that for every
$\beta\in(\beta_0-\varepsilon,\beta_0)$ there are at least $m+1$ solutions.
\end{enumerate}
\end{theorem}

\begin{remark}
If $2n<k+29$, part~(2) with $\beta_0=3$ gives at least one solution
at $3$ and at least two just below $3$. For $m\ge2$,
\eqref{eq:dimension-condition} improves the bound $m-1$ in part~(1)
to $m$ at $\beta_0$ and $m+1$ just below it.
\end{remark}

At $\beta=2$, pole heights distinguish solutions with the same neck count.

\begin{theorem}\label{thm:low}
For each $(n,k,\alpha)\in\{(2,1,2),(3,2,1)\}$, equation
\eqref{eq:shrinker} admits at least two noncongruent nonspherical
real-analytic solutions with the geometric properties stated in
Theorem~\ref{thm:main}. Two such solutions can be chosen with upper
pole heights satisfying
\[
 4<h_-<6<h_+<8.
\]
For both profiles, the only critical points of the radius $r(z)$ between the poles
are two local maxima and a local minimum at the equator $z=0$.
\end{theorem}

\begin{remark}
At the equatorial neck in Theorem~\ref{thm:low}, the zero of $r'$ is
simple by Lemma~\ref{lem:finite}. The meridional curvature $a$ and the
rotational curvature $b$ satisfy
\[
 -\frac{n-k}{k}\,b<a=-r''(0)<0,\qquad b=\frac1{r(0)}>0 .
\]
The left inequality is equivalent to $\sigma_k>0$ by the formula following \eqref{eq:curvatures}.
\end{remark}

\noindent\textbf{Additional hypotheses for rigidity.}
Gao and Ma~\cite[Theorem~1.9]{gm2016} proved rigidity for closed
strictly $k$-convex solutions when $k u\sigma_k-(n-k+1)\sigma_{k-1}$
has one sign, with $\sigma_0=1$. On our solutions the difference
integrates to zero by the Minkowski formula and is positive at the
poles. Indeed, it equals $(n-k+1)\sigma_{k-1}(hb_h-1)$ there,
where $b_h$ is the common principal curvature and $hb_h>1$
since our closing heights exceed the spherical radius
(see the proof of Lemma~\ref{lem:height}).
At a neck, $u=1/b$ and the difference is
$\binom{n-1}{k-1}b^{k-1}(a/b-1)<0$.

For closed immersed mean-convex surfaces of genus zero satisfying $H^2=u$ in $\R^3$,
Alencar, Silva Neto, and Zhou~\cite[Corollary~1.3]{asz2020} proved
roundness under the assumption $H^2-4K\ge\varepsilon H^2|X^\top|^2$
for some $\varepsilon>0$, where $X^\top$ is the tangential part of $X$.
They identified the obstruction at a rotational pole
\cite[Proposition~3.2]{asz2020}. For both $H^2$ examples in
Theorem~\ref{thm:low}, \eqref{eq:pole-expansion} gives
$u=h+\tfrac12 b_h(1-hb_h)r^2+O(r^4)$ and
$|X^\top|=(hb_h-1)r+O(r^3)$. Since $2b+rb_r=H=\sqrt u$ and
$2b_h=\sqrt h$, comparison of coefficients gives
\[
 a-b=rb_r=\frac{1-hb_h}{16}r^2+O(r^4),\qquad
 \frac{H|X^\top|}{\sqrt{H^2-4K}}=\frac{16\sqrt h}{r}+O(r).
\]
Since $\dd\mu\sim r\dd r\dd\theta$, the ratio fails to lie in
$L^2$ near the pole. This excludes both the uniform bound above
and the weaker condition in \cite[Corollary~3.8]{asz2022}, which
bounds this ratio on a punctured neighborhood by an $L^p$ function
for some $p>2$.

By Alencar, Bessa, and Silva Neto~\cite[arXiv v2, p.~5, Theorem~1.1(ii)]{abs2025},
a closed solution of $\sigma_2=u$ in $\R^4$ is round if $P_1=HI-A$ is
positive definite and $\operatorname{tr}(P_1A^2)\le2$. Compactness ensures
completeness, properness, and boundedness of $P_1$ and excludes the cylinder $S^2(1)\times\R$.
For both $\sigma_2$ examples in Theorem~\ref{thm:low}, $P_1$ has positive eigenvalues
$2b,a+b,a+b$. At either pole $A=b_hI$ and $3b_h^2=h$, so
$\operatorname{tr}(P_1A^2)=6b_h^3=2hb_h>2$.

Smooth closed convex surfaces in
$\R^3$ with $H>0$ shrink to round points under $H^\alpha$ for $1\le\alpha\le5$
\cite[Theorem~A.1]{schulze2006}. The same holds for smooth closed strictly
convex hypersurfaces moving by $\sigma_k$, $2\le k<n$
\cite[Theorem~1.1 and Corollary~4.2]{lwzz2026}. The latter result
uses the speed $\sigma_k/\binom nk$, a constant change of time.
Under strict $k$-convexity we obtain the following examples.

\begin{corollary}\label{cor:classical}
For $\alpha=1$, the equation $\sigma_k=\ip{X}{\nu}$ admits at least one
nonspherical solution with the geometric properties of
Theorem~\ref{thm:main} in each of the following cases.
\[
 \begin{cases}
 k=2,& n=3,\\
 k=3,& 4\le n\le15,\\
 k\ge4,& n>k.
 \end{cases}
\]
Moreover, if $k\ge3$ is odd and
\[
 k<n<\frac{k(5k^2+8k-5)}{(k+3)(k-1)},
\]
then there are at least $(k-1)/2$ pairwise noncongruent such solutions.
\end{corollary}
\begin{proof}
For $k=2$ and $n=3$, Theorem~\ref{thm:low} gives at least two solutions.
For $k\ge4$, apply Theorem~\ref{thm:main}(1) with $\beta=k$.
For odd $k\ge3$, setting $\beta_0=k$ in \eqref{eq:dimension-condition}
gives the displayed upper bound on $n$, and Theorem~\ref{thm:main}(2)
gives the multiplicity bound. For $k=3$ the strict inequality $n<16$
gives $4\le n\le15$.
\end{proof}

\medskip
\noindent\textbf{From a pole to a closed hypersurface.}
Normalize the cylinder to have radius one as in \eqref{eq:normalized}.
For a cap with pole height $h$, let $r_h(z)$ be its radius and
$p_h=r_h'$. For $\beta>1$, the derivative of the energy
\eqref{eq:energy} with respect to $z$ is a positive multiple of
\[
 p\big[(r-zp)^{1/\alpha}-r^{1/\alpha}\big]\le0
 \qquad (z\ge0,\ r>0,\ r-zp>0).
\]
The energy is positive just below the pole and nondecreasing as
we descend, even when the slope changes sign. Compactness of its
positive superlevel sets in $(0,\infty)\times\R$ and a separate
estimate for the support function give continuation to the equator
(Proposition~\ref{prop:extension}). We track the slope and turn count
\[
 F_\beta(h)=p_h(0),\qquad
 \mathcal N_\beta(h)=\#\{z\in(0,h):p_h(z)=0\}.
\]
All turns are simple and the pole expansion excludes turns uniformly
near the pole for nearby heights. The count can change only at the
equator, by at most one. When $F_\beta(h)=0$, reflection closes the
profile and $\mathcal N_\beta(h)$ counts its necks. Distinct closing
heights above the spherical radius give noncongruent solutions
(Lemmas~\ref{lem:lsc}--\ref{lem:shoot}).

\medskip
\noindent\textbf{Two ways to force a change in the count.}
The count is one just above the spherical radius. As $h\to\infty$,
the caps approach the unit cylinder locally. Linearization gives a Hermite equation.

Q.-M. Cheng, Lai, and Wei~\cite[Theorem~1.1 for $\lambda>0$ and Lemma~6.6]{qclw2026}
counted zeros of a linearized perturbation of the cylinder to construct
nonround embedded mean-convex spheres. In our convention their
inhomogeneous equation is
$H-\lambda=u$ with $\lambda\ge4\sqrt{(n-1)/5}$.
For odd $3\le k<n$, H. Cheng, Lai, and Wei~\cite[Theorem~1.1 and Lemma~5.3]{clw2026}
constructed embedded rotational tori with two singular latitudes.
Their tori satisfy $\sigma_k=u$ almost everywhere. They used the first
positive critical point of the Hermite polynomial of degree $k+1$
to exclude initial radii just below the cylindrical radius.

Angenent, Daskalopoulos, and \v{S}e\v{s}um~\cite[arXiv v3, Lemma~4.4 and \S8.5]{ads2019}
used rotational self-shrinking caps as barriers for ancient mean curvature
flow ($\beta=1$). At large pole heights their leading perturbation of
the cylinder is a multiple of the quadratic Hermite polynomial.

For $\beta>1$, a Gaussian-weighted Wronskian shows that regularity at the
pole selects the Hermite function of order $\beta+1$
with polynomial growth at $+\infty$ (Theorem~\ref{thm:asym}).
Each of its $\ceil{(\beta-1)/2}$ positive critical points gives a turn.
For $\beta>3$, varying $h$ yields closed hypersurfaces with prescribed
neck counts (Section~\ref{sec:counts}).
At $\beta_0=2m+1\ge3$ the linear term
in the equatorial slope vanishes. Under \eqref{eq:dimension-condition},
the quadratic term forces an extra turn. Just below $\beta_0$, the count is
$m+1$ at a fixed large height and $m$ at all sufficiently large heights.
Section~\ref{sec:odd} thus gives two $m$-neck solutions. As
$\beta\uparrow\beta_0$, one pole height stays bounded and the other
tends to infinity.

For both flows in Theorem~\ref{thm:low} the two limiting counts
are one. Two turns at $h=6$ force two closing heights. The estimates
at $4$ and $8$ locate them (Section~\ref{sec:low}).

\subsection{Rotational reduction}\label{sec:rotation}

The action $Q\cdot(x,z)=(Qx,z)$ of $SO(n)$ has orbit coordinates
$(r,z)$, where $r=|x|$. For a profile given as a graph over the
$z$-axis, write
\[
X(z,\omega)=(r(z)\omega,z),\qquad \omega\in S^{n-1}.
\]
The induced metric and outward unit normal are
\[
g=(1+(r')^2)\dd z^2+r^2g_{S^{n-1}},\qquad
\nu=\frac{(\omega,-r')}{\sqrt{1+(r')^2}}.
\]
With $p=r'$ and $q=(1+p^2)^{-1/2}$, the second fundamental form is
\[
\mathrm{II}=-r''q\dd z^2+rqg_{S^{n-1}}.
\]
Consequently the principal curvatures are
\begin{equation}\label{eq:curvatures}
a:=\lambda_1=-p'q^3,\qquad b:=\lambda_2=\cdots=\lambda_n=\frac qr.
\end{equation}
In particular, $b>0$ wherever the graph is defined with $r>0$. We have
\begin{align*}
\sigma_k&=\binom{n-1}{k-1}ab^{k-1}+\binom{n-1}{k}b^k\\
&=\binom{n-1}{k-1}b^{k-1}\left(a+\frac{n-k}{k}b\right)\\
&=\binom{n-1}{k-1}\frac{q^k}{r^{k-1}}\left(-p'q^2+\frac{n-k}{kr}\right).
\end{align*}

\begin{remark}
For $b>0$, positivity of $\sigma_k$ implies positivity of $\sigma_j$ for every $1\leq j<k$, since
\[
a+\frac{n-k}{k}b>0\quad\Longrightarrow\quad a+\frac{n-j}{j}b>0.
\]
Thus $\sigma_k>0$ suffices for strict $k$-convexity on the graph.
\end{remark}

The support function is $u=q(r-zp)$. For the construction we fix $1\leq k<n$ and work on the branch $\sigma_k>0$, $u>0$, so that $\sigma_k^\alpha=u$ is equivalent to $\sigma_k=u^{1/\alpha}$. To normalize the cylindrical solution to have radius one, set $s=1/\alpha$ and $B=\binom{n-1}{k}$. After rescaling lengths by $B^{-1/(k+s)}$, equation \eqref{eq:shrinker} becomes
\begin{equation}\label{eq:normalized}
\sigma_k=Bu^s.
\end{equation}
In these units the cylinder has radius one and the sphere has radius
\[
R_s=\left(\frac{n}{n-k}\right)^{1/(k+s)}.
\]
We introduce the notation
\begin{equation}\label{eq:parameters}
\beta=k\alpha=\frac{k}{s},\qquad
d=\frac{n-k}{k},\qquad D=ds=\frac{n-k}{\beta},\qquad N=\beta+1.
\end{equation}
Substituting \eqref{eq:curvatures} into \eqref{eq:normalized} gives the system
\begin{equation}\label{eq:ode}
\begin{cases}
r_z=p,\\[3pt]
p_z=d\left[\dfrac{1+p^2}{r}-r^{k-1}(r-zp)^s(1+p^2)^{(k+2-s)/2}\right].
\end{cases}
\end{equation}
The system is regular and real analytic for $r>0$ and $r-zp>0$.
In this region the graph is strictly $k$-convex. Reflection takes a
solution $(r(z),p(z))$ to $(r(-z),-p(-z))$. We seek a profile starting
at a pole $(0,h)$, $h>0$, with $p(0)=0$ at the equator.

For $\alpha=1$, Alencar, Batista, and Silva Neto~\cite[Theorem~B]{abs2026}
solved the same profile equation with a prescribed conical asymptote
at infinity. Their coefficient is $c=-B$ in our units. Here the profile
starts at a regular pole and meets the equatorial hyperplane orthogonally.

\section{Analytic solutions at the pole}\label{sec:poles}

Near the pole $z=h$, we solve for the height $z=z_h(r)$ as a function of the radius. We will show that $z_h$ is analytic in $t=r^2$. Since $r^2=|x|^2$ for $x\in\R^n$, this gives analyticity in Cartesian coordinates at the pole.

Set $w=-z_r$ and seek a solution with $w>0$ for small $r>0$. Then
\[
p=-\frac1w,\qquad p_z=-\frac{w_r}{w^3},
\qquad
q=\frac{w}{\sqrt{1+w^2}},\qquad
r-zp=\frac{rw+z}{w}.
\]
The principal curvatures in \eqref{eq:curvatures} become
\[
a=\frac{w_r}{(1+w^2)^{3/2}},\qquad
b=\frac{w}{r\sqrt{1+w^2}}.
\]
Differentiating $rb$ gives $a=(rb)_r=b+rb_r$. Substituting into \eqref{eq:normalized}, we find
\[
\frac nk b^k+rb^{k-1}b_r=ab^{k-1}+db^k=du^s.
\]
Setting $V=b^k$, we obtain
\begin{equation}\label{eq:Vradial}
nV+rV_r=(n-k)u^s.
\end{equation}
Since $q=rb=rV^{1/k}$ and $p<0$, we have
\[
u=r^2V^{1/k}+z\sqrt{1-r^2V^{2/k}},
\qquad
z_r=-\frac{rV^{1/k}}{\sqrt{1-r^2V^{2/k}}}.
\]
Set $t=r^2$ and $Z(t)=z_h(\sqrt t)$, and regard $V$ as a function of $t$. Using $\partial_r=2r\partial_t$ in \eqref{eq:Vradial} and the equation for $z_r$, we obtain
\begin{equation}\label{eq:delta}
\begin{cases}
2tV_t+nV=(n-k)U(t,V,Z)^s,\\[3pt]
Z_t=-\dfrac{V^{1/k}}{2\sqrt{1-tV^{2/k}}},
\end{cases}
\end{equation}
where
\[
U(t,V,Z)=tV^{1/k}+Z\sqrt{1-tV^{2/k}}.
\]
The first equation is singular at $t=0$. Any $C^1$ solution with $Z(0)=h$ must satisfy
\[
V(0)=\frac{n-k}{n}h^s=:V_0(h,s).
\]

\begin{lemma}\label{lem:pole}
Fix $h_0,s_0>0$. The system \eqref{eq:delta} with initial data $(V,Z)(0)=(V_0(h,s),h)$ has a solution $(V(t;h,s),Z(t;h,s))$ that is jointly real analytic near $(t,h,s)=(0,h_0,s_0)$. This solution is unique among bounded continuous solution germs with these data. In a sufficiently small neighborhood, $V>0$ and $1-tV^{2/k}>0$. Writing $Z_h(t)=Z(t;h,s)$, we have
\begin{equation}\label{eq:pole-expansion-t}
Z_h(t)=h-\frac{b_h}{2}t+O(t^2),\qquad
b_h=\left(\frac{n-k}{n}h^s\right)^{1/k}>0.
\end{equation}
\end{lemma}

\begin{proof}
We remove the singularity by writing \eqref{eq:delta} as a system of integral equations and then apply the contraction mapping theorem in a space of holomorphic functions. Multiplying the first equation by $t^{n/2-1}/2$ gives
\[
(t^{n/2}V)_t=\frac{n-k}{2}t^{n/2-1}U^s.
\]
Set
\[
G(t,v,\zeta,s)=U(t,v,\zeta)^s,\qquad
J(t,v)=\frac{v^{1/k}}{\sqrt{1-tv^{2/k}}}.
\]
Since $t^{n/2}V(t)\to0$ for bounded $V$, we can integrate both equations from $0$ to $t$. Substituting $\tau=t\xi$ gives
\begin{equation}\label{eq:pole-integral}
\begin{cases}
V(t)=\dfrac{n-k}{2}\displaystyle\int_0^1\xi^{n/2-1}G(t\xi,V(t\xi),Z(t\xi),s)\dd\xi,\\[4pt]
Z(t)=h-\dfrac t2\displaystyle\int_0^1J(t\xi,V(t\xi))\dd\xi.
\end{cases}
\end{equation}

Let $v_0=V_0(h_0,s_0)>0$. Choose $T_0,\delta_v,\delta_\zeta,\delta_s>0$ small enough that $G$ and $J$ are holomorphic in a neighborhood of the closure of the polydisk
\[
\mathcal D=\mathbb D_{T_0}(0)\times \mathbb D_{\delta_v}(v_0)\times \mathbb D_{\delta_\zeta}(h_0)\times \mathbb D_{\delta_s}(s_0).
\]
Here $\mathbb D_R(\zeta)$ denotes the open complex disk of radius $R$ centered at $\zeta$. We define all powers using branches of the logarithm that are real on the positive real axis. On $\overline{\mathcal D}$ we have
\[
|G_v|\leq C_1|t|,\qquad |G_\zeta|\leq C_2,\qquad |J_v|\leq C_3.
\]
Indeed,
\[
U_v=t\left(\frac1k v^{1/k-1}-\frac{\zeta}{k}\frac{v^{2/k-1}}{\sqrt{1-tv^{2/k}}}\right),\qquad G_v=sU^{s-1}U_v,
\]
so $G_v=O(|t|)$ uniformly on $\overline{\mathcal D}$.

Choose sufficiently small $T,\varepsilon_h,\varepsilon_s>0$, with $T<T_0$, and set
\[
\Omega=\mathbb D_T(0)\times \mathbb D_{\varepsilon_h}(h_0)\times \mathbb D_{\varepsilon_s}(s_0),\qquad
\mathcal A=C(\overline\Omega)\cap\mathcal O(\Omega).
\]
For $Y=(V,Z)\in\mathcal X=\mathcal A\times\mathcal A$, define
\[
\norm{Y}_M=\max\{\norm V_\infty,M\norm Z_\infty\},
\]
where $M\geq1$. This weighted norm is equivalent to the supremum norm, so $\mathcal X$ is complete. Let $Y_0(t,h,s)=(V_0(h,s),h)$ and consider the closed ball
\[
\overline B_\rho=\{Y\in\mathcal X:\norm{Y-Y_0}_M\leq\rho\}.
\]
For $Y\in\overline B_\rho$, we have
\begin{align*}
|V(t,h,s)-v_0|&\leq\rho+|V_0(h,s)-v_0|,\\
|Z(t,h,s)-h_0|&\leq\rho/M+|h-h_0|.
\end{align*}
Take $0<\rho\leq\min\{\delta_v,\delta_\zeta\}/4$. Choose $\varepsilon_h\leq\delta_\zeta/4$ and $\varepsilon_s\leq\delta_s$ small enough that $|V_0(h,s)-v_0|\leq\delta_v/4$ on the closed parameter disks. Then the arguments of $G$ and $J$ in \eqref{eq:pole-integral} lie in $\overline{\mathcal D}$. Define
\begin{align*}
\mathcal T_1(Y)(t,h,s)&=\frac{n-k}{2}\int_0^1\xi^{n/2-1}G(t\xi,V(t\xi,h,s),Z(t\xi,h,s),s)\dd\xi,\\
\mathcal T_2(Y)(t,h,s)&=h-\frac t2\int_0^1J(t\xi,V(t\xi,h,s))\dd\xi.
\end{align*}
The integrands are holomorphic in $(t,h,s)$ on $\Omega$ and continuous up to the boundary, so $\mathcal T=(\mathcal T_1,\mathcal T_2)$ maps $\overline B_\rho$ into $\mathcal X$.

For $Y_i=(V_i,Z_i)\in\overline B_\rho$, the derivative bounds for $G$ and $J$ give
\begin{align*}
\norm{\mathcal T_1(Y_1)-\mathcal T_1(Y_2)}_\infty
&\leq\widetilde C_1 T\norm{V_1-V_2}_\infty+\widetilde C_2\norm{Z_1-Z_2}_\infty\\
&\leq\left(\widetilde C_1 T+\frac{\widetilde C_2}{M}\right)\norm{Y_1-Y_2}_M,\\
\norm{\mathcal T_2(Y_1)-\mathcal T_2(Y_2)}_\infty
&\leq\widetilde C_3T\norm{V_1-V_2}_\infty\\
&\leq\widetilde C_3T\norm{Y_1-Y_2}_M.
\end{align*}
Consequently,
\[
\norm{\mathcal T(Y_1)-\mathcal T(Y_2)}_M
\leq\max\left\{\widetilde C_1T+\frac{\widetilde C_2}{M},M\widetilde C_3T\right\}\norm{Y_1-Y_2}_M.
\]
The constants $\widetilde C_i$ are independent of $M$ and $T$. Choose $M>4\widetilde C_2+1$ and then take
\[
T<\min\{T_0,(4\widetilde C_1)^{-1},(4M\widetilde C_3)^{-1}\}.
\]
We obtain
\begin{equation}\label{eq:contraction}
\norm{\mathcal T(Y_1)-\mathcal T(Y_2)}_M\leq\tfrac12\norm{Y_1-Y_2}_M.
\end{equation}

To show that $\mathcal T$ preserves the ball, observe that
\[
V_0(h,s)=\frac{n-k}{2}\int_0^1\xi^{n/2-1}h^s\dd\xi,
\qquad G(0,V_0(h,s),h,s)=h^s.
\]
Since $G_t$ is bounded on $\overline{\mathcal D}$,
\begin{align*}
&|\mathcal T_1(Y_0)(t,h,s)-V_0(h,s)|\\
&\quad=\left|\frac{n-k}{2}\int_0^1\xi^{n/2-1}\bigl(G(t\xi,V_0(h,s),h,s)-h^s\bigr)\dd\xi\right|\leq C'T.
\end{align*}
Also,
\[
|\mathcal T_2(Y_0)(t,h,s)-h|\leq\frac T2\int_0^1|J(t\xi,V_0(h,s))|\dd\xi\leq C'T.
\]
Thus $\norm{\mathcal T(Y_0)-Y_0}_M\leq MC'T$. Decreasing $T$ so that $MC'T\leq\rho/2$, we obtain from \eqref{eq:contraction} that for every $Y\in\overline B_\rho$,
\begin{align*}
\norm{\mathcal T(Y)-Y_0}_M
&\leq\norm{\mathcal T(Y)-\mathcal T(Y_0)}_M+\norm{\mathcal T(Y_0)-Y_0}_M\\
&\leq\tfrac12\norm{Y-Y_0}_M+\tfrac\rho2\leq\rho.
\end{align*}
The contraction mapping theorem gives a unique fixed point $Y_*=(V_*,Z_*)\in\overline B_\rho$. Evaluating \eqref{eq:pole-integral} at $t=0$ gives the prescribed initial data. Reversing the substitution $\tau=t\xi$ and differentiating for $t>0$ recovers \eqref{eq:delta}. The iterates of $\mathcal T$ starting at $Y_0$ are real for real $(t,h,s)$, so their holomorphic limit restricts to a real-analytic solution. For fixed real $h,s$, the same contraction estimate holds in $C([0,T],\R^2)$ with the weighted norm. Every continuous solution with these initial data lies in the corresponding ball after restriction to a sufficiently short interval. For $t<0$, the integrating factor $|t|^{n/2}$ gives the same integral equations after the substitution $\tau=t\xi$. The same estimates on $[-T,0]$ therefore give uniqueness on that side as well.

Finally, the second equation of \eqref{eq:delta} gives $Z_t(0)=-b_h/2$, proving \eqref{eq:pole-expansion-t}. Returning to $r$, we have
\begin{equation}\label{eq:pole-expansion}
z_h(r)=h-\frac{b_h}{2}r^2+O(r^4).
\end{equation}
Since $z_h(r)=Z_h(r^2)$ is analytic and $b_h>0$, we have $z_h'(r)<0$ for small $r>0$. Inverting gives the desired solution $r_h(z)$ of \eqref{eq:ode} for $z<h$ close to $h$.
\end{proof}

\begin{remark}
The graph $z=Z_h(|x|^2)$ is real analytic at $x=0$. The expansion $w=b_hr+O(r^3)$ gives $a=b_h+O(r^2)$, $b=b_h+O(r^2)$, and $u=h+O(r^2)$. Thus \eqref{eq:normalized} and strict $k$-convexity extend to the pole.
\end{remark}

\section{Global extension and the shooting function}\label{sec:extension}

Throughout the rest of the paper we assume $\beta=k\alpha>1$, or equivalently $k-s>0$. Set
\[
\gamma=d(k-s)>0,\qquad c_0=\frac{\gamma}{\gamma+k+s}.
\]
For $r>0$ and $p\in\R$, define the energy
\begin{equation}\label{eq:energy}
E(r,p)=r^\gamma q^{k-s}-c_0r^{\gamma+k+s},
\qquad q=(1+p^2)^{-1/2}.
\end{equation}
For fixed $r$, the energy is largest at $p=0$. Since $\partial_r E(r,0)=\gamma r^{\gamma-1}(1-r^{k+s})$, its unique maximum occurs at $(1,0)$. The quadratic part of $E(1,0)-E(r,p)$ there is
\[
\frac{k-s}{2}\bigl[p^2+d(k+s)(r-1)^2\bigr].
\]
Along a solution of \eqref{eq:ode}, write $E(z)=E(r(z),p(z))$. We use the monotonicity of $E$ to bound $r$ and $p$ as the profile approaches the equator. A separate argument will keep $r-zp$ positive.

\begin{lemma}\label{lem:energy}
Along any solution of \eqref{eq:ode} with $z\geq0$, $r>0$, and $r-zp>0$, we have $E'(z)\leq0$.
\end{lemma}

\begin{proof}
Using $q_z=-pp_zq^3$ and \eqref{eq:ode}, we differentiate \eqref{eq:energy} to obtain
\begin{align*}
E'(z)&=\gamma r^{\gamma-1}pq^{k-s}-(k-s)r^\gamma pp_zq^{k-s+2}
 -\gamma r^{\gamma+k+s-1}p\\
&=\gamma r^{\gamma-1}pq^{k-s}-(k-s)r^\gamma pq^{k-s+2}d
\left(\frac1{rq^2}-r^{k-1}(r-zp)^sq^{s-k-2}\right)\\
&\qquad-\gamma r^{\gamma+k+s-1}p\\
&=\gamma r^{\gamma+k-1}p\bigl[(r-zp)^s-r^s\bigr].
\end{align*}
Since $s>0$, the difference $(r-zp)^s-r^s$ has the sign of $-zp$. Its product with $p$ is therefore nonpositive for $z\geq0$.
\end{proof}

\begin{proposition}\label{prop:extension}
For every $h>0$, the profile from Lemma~\ref{lem:pole} extends to a smooth function $r_h$ on $[0,h)$. With $p_h=r_h'$, we have $r_h>0$ and $r_h-zp_h>0$ throughout this interval. The corresponding cap is strictly $k$-convex. The shooting function
\begin{equation}\label{eq:shooting}
F_\beta(h):=p_h(0)=r_h'(0)
\end{equation}
is jointly real analytic in $(h,\beta)$ for $h>0$ and $\beta>1$.
\end{proposition}

\begin{proof}
By Lemma~\ref{lem:pole}, $q=b_hr+O(r^3)$ as $r\to0$. Since $s>0$, we have
\[
E=r^\gamma(q^{k-s}-c_0r^{k+s})>0
\]
for sufficiently small $r>0$. Also, $w=b_hr+O(r^3)$ gives
\[
S:=r-zp=r+\frac{z_h(r)}w=\frac{h}{b_hr}+O(r).
\]
Choose $z_0\in(0,h)$ such that $E(z)>0$, $S>0$, and $p<0$ on $[z_0,h)$. Let $(z_-,h)$ be the maximal subinterval of $(0,h)$ on which the solution of \eqref{eq:ode} extends from the pole with $r>0$ and $S>0$. Then $0\leq z_-<z_0$.

Put $e_0=E(z_0)>0$. By Lemma~\ref{lem:energy}, on $(z_-,z_0]$ we have
\[
r^\gamma q^{k-s}-c_0r^{\gamma+k+s}\geq e_0.
\]
Since $0<q\leq1$, this gives
\[
e_0^{1/\gamma}\leq r<R_0:=c_0^{-1/(k+s)},
\]
and
\[
q\geq q_0:=(e_0R_0^{-\gamma})^{1/(k-s)}>0,
\qquad |p|\leq\sqrt{q_0^{-2}-1}.
\]
With $r$ bounded away from zero and $p$ bounded, \eqref{eq:ode} bounds $r'$ and $p'$ as well. Thus $r$ and $p$ have finite limits at $z_-$, with $r(z_-)>0$ and $S(z_-)\geq0$.

Suppose $z_->0$. If $S(z_-)>0$, regular continuation would contradict maximality. Hence $S(z_-)=0$. As $z\downarrow z_-$, we have $S^s\to0$, so the right-hand side of \eqref{eq:ode} has a limit even for $s<1$. From $S'=-zp'$ we obtain the right derivative
\[
S'_+(z_-)=-z_-d\frac{1+p(z_-)^2}{r(z_-)}<0.
\]
This contradicts $S(z_-)=0$ and $S(z)>0$ for $z>z_-$. Thus $z_-=0$. Since $S(0)=r(0)>0$, the solution extends regularly across the equator. On the graph, $b=q/r>0$ and $\sigma_k=B(qS)^s>0$, which imply strict $k$-convexity by the remark following \eqref{eq:curvatures}. The same conclusion holds at the pole by Lemma~\ref{lem:pole} and the remark following it.

To prove analytic dependence, fix a parameter pair $(h,\beta)$. By Lemma~\ref{lem:pole}, we may choose a common small radius $r_*>0$ for all nearby pairs. At $r=r_*$ the height and slope are
\[
 z_*=Z(r_*^2;h,k/\beta),\qquad
 p_*=\frac{1}{2r_*Z_t(r_*^2;h,k/\beta)}.
\]
Both depend analytically on $(h,\beta)$ since $Z_t<0$ there. For the fixed pair, the solution arc from $z_*$ to a point just below $z=0$ lies in a compact subset of the region $r>0$, $r-zp>0$. Analytic dependence for regular ODEs, including dependence on the initial height $z_*$, gives joint analyticity of the profile in $(z,h,\beta)$ along this arc. In particular, $F_\beta(h)=p_h(0)$ is jointly analytic.
\end{proof}

We call $h>0$ a \emph{closing height} if $F_\beta(h)=0$. For fixed $\beta$, we write $F(h)=F_\beta(h)$ and suppress the dependence of $r_h$ and $p_h$ on $\beta$.

\begin{lemma}\label{lem:closed}
For fixed $k$ and $s$, each closing height $h$ gives a closed, embedded, rotationally symmetric, strictly $k$-convex solution of \eqref{eq:normalized} by reflection across $z=0$. The hypersurface is diffeomorphic to $S^n$. It is round if and only if $h=R_s$.
\end{lemma}

\begin{proof}
At $z=0$ the reflected graph has the same Cauchy data $(r_h(0),0)$ as the original graph. Uniqueness for the analytic system \eqref{eq:ode} gives an even analytic extension across the equator. The profile is analytic for $-h<z<h$, and the graphs $z=\pm Z_h(|x|^2)$, $x\in\R^n$, are analytic at the poles by Lemma~\ref{lem:pole}. Since $r_h>0$ between the poles, rotation gives a closed embedded hypersurface.

Proposition~\ref{prop:extension} and the pole expansion give strict $k$-convexity and $u>0$ everywhere. Thus radial projection onto $S^n$ is a local diffeomorphism. By compactness it is a covering, hence a diffeomorphism since the hypersurface is connected and $S^n$ is simply connected for $n\geq2$. On a round solution, \eqref{eq:normalized} makes $u$ constant, so the center is the origin and the radius is $R_s$. Conversely, uniqueness in Lemma~\ref{lem:pole} identifies the solution for $h=R_s$ with this sphere.
\end{proof}

\section{The shooting function near the sphere and zero counting}\label{sec:shooting}

For $\beta>1$, we count the critical points of the radius strictly between the equator and the upper pole by setting
\begin{equation}\label{eq:zero-count}
\mathcal N_\beta(h):=\#\{z\in(0,h):p_h(z)=0\}.
\end{equation}
For fixed $\beta$, write $\mathcal N(h)=\mathcal N_\beta(h)$. We first compute the count just above the spherical radius. We then show that it can change only at a closing height and by at most one at a time.

\begin{lemma}\label{lem:sphere}
We have $F(R_s)=0$ and $F'(R_s)>0$. For some $\varepsilon>0$, every $h\in(R_s,R_s+\varepsilon)$ satisfies $F(h)>0$ and $\mathcal N(h)=1$.
\end{lemma}

\begin{proof}
The sphere has $F(R_s)=0$ and $\mathcal N(R_s)=0$. To compute $F'(R_s)$, we vary the pole height and linearize \eqref{eq:normalized} at the sphere. For $h$ near $R_s$, write the cap in polar coordinates as
\[
r=\rho_h(\theta)\sin\theta,\qquad z=\rho_h(\theta)\cos\theta,
\qquad \rho_h(0)=h.
\]
Here $0\leq\theta\leq\pi/2$ and $\rho_{R_s}\equiv R_s$. This parametrization is valid since $\theta_z=-(r-zp)/(r^2+z^2)<0$ for $0<z<h$ by Proposition~\ref{prop:extension}. Set
\[
f(\theta)=\left.\partial_h\rho_h(\theta)\right|_{h=R_s}.
\]
On the sphere, the radial direction is normal, so $f$ is the normal speed of this variation and $f(0)=1$. By \eqref{eq:pole-expansion}, the function $\theta=\arctan(r/z_h(r))=r/h+O(r^3)$ is odd and analytic near $r=0$. Its inverse is odd as well. Thus $\rho_h(\theta)=(r(\theta)^2+z_h(r(\theta))^2)^{1/2}$ is even near $\theta=0$, and $\rho_h'(0)=f'(0)=0$.

Dots denote derivatives at $h=R_s$. Since $\dot X=f\nu$, the standard variation formulas (see \cite[Theorem~3.2, p.~52]{huiskenpolden1999}) give
\[
\dot \sigma_1=-\Delta f-f|A|^2,
\qquad \dot\nu=-\nabla f.
\]
Differentiating $u=\ip{X}{\nu}$ gives $\dot u=f-\ip{X}{\nabla f}=f$, since $X^\top=0$ on the sphere. By \eqref{eq:normalized}, $\Phi=(\sigma_k/B)^\alpha=u$ along the family, so $\dot\Phi=f$. As $\Phi$ is homogeneous of degree $\beta$,
\[
\sum_{i=1}^n\lambda_i\frac{\partial\Phi}{\partial\lambda_i}=\beta\Phi.
\]
On the sphere all principal curvatures equal $R_s^{-1}$, so symmetry makes the derivatives $\partial\Phi/\partial\lambda_i$ equal. Using $\Phi=R_s$, we obtain
\[
\frac{\partial\Phi}{\partial\lambda_i}=\frac{\beta\Phi}{nR_s^{-1}}=\frac\beta n R_s^2.
\]
It follows that
\[
\dot\Phi=\frac{\beta R_s^2}{n}\dot \sigma_1=\frac{\beta R_s^2}{n}(-\Delta f-f|A|^2).
\]
Using $|A|^2=n/R_s^2$ and $\dot\Phi=f$, we obtain
\[
\Delta_{S^n(R_s)}f+\frac{n(\beta+1)}{\beta R_s^2}f=0.
\]
For the spherical metric $R_s^2(\dd\theta^2+\sin^2\theta\,g_{S^{n-1}})$ we have
\begin{align*}
\Delta_{S^n(R_s)}f
&=\frac{1}{R_s^2\sin^{n-1}\theta}(\sin^{n-1}\theta f')'\\
&=\frac1{R_s^2}\bigl(f''+(n-1)\cot\theta\,f'\bigr).
\end{align*}
Therefore $f$ solves
\begin{equation}\label{eq:spherical-jacobi}
f''+(n-1)\cot\theta\,f'+\mu_\beta f=0,
\qquad \mu_\beta=\frac{n(\beta+1)}\beta.
\end{equation}
Multiplying by $\sin^{n-1}\theta$ and integrating from $0$ to $\theta$ gives
\[
\sin^{n-1}\theta f'(\theta)=-\mu_\beta\int_0^\theta\sin^{n-1}(t)f(t)\dd t
=-\frac{\mu_\beta}{n}\theta^n+O(\theta^{n+2}).
\]
Consequently,
\[
f'(\theta)=-\frac{\mu_\beta}{n}\theta+O(\theta^3),\qquad
f(\theta)=1-\frac{\mu_\beta}{2n}\theta^2+O(\theta^4).
\]
At the equator the slope is
\[
F(h)=\frac{r_\theta(\pi/2)}{z_\theta(\pi/2)}
=-\frac{\rho_h'(\pi/2)}{\rho_h(\pi/2)}.
\]
Differentiating at $h=R_s$ gives
\begin{equation}\label{eq:F-sphere-derivative}
F'(R_s)=-\frac{f'(\pi/2)}{R_s}.
\end{equation}
To determine the sign of $f'(\pi/2)$, we compare $-f'$ with
$\sin\theta\cos\theta$, which is positive on $(0,\pi/2)$ and vanishes at both endpoints.

Let $g=-f'$. Differentiating \eqref{eq:spherical-jacobi} gives
\[
\mathcal Lg:=-(\sin^{n-1}\theta g')'+(n-1)\sin^{n-3}\theta\,g
=\mu_\beta\sin^{n-1}\theta\,g.
\]
The degree-two spherical harmonic $Y_2(\theta)=(n+1)\cos^2\theta-1$
is the restriction of $nx_{n+1}^2-\sum_{i=1}^n x_i^2$ to the unit sphere. Direct calculation gives
\[
 Y_2''+(n-1)\cot\theta\,Y_2'=-\Lambda_2Y_2,\qquad \Lambda_2=2(n+1).
\]
Since $\beta>1$, we have $\mu_\beta=n(1+1/\beta)<2n<\Lambda_2$.
Differentiating the equation for $Y_2$ gives
\[
 v=-Y_2'/\Lambda_2=\sin\theta\cos\theta,\qquad
 \mathcal Lv=\Lambda_2\sin^{n-1}\theta\,v.
\]
Subtracting $v\mathcal Lg$ from $g\mathcal Lv$ yields
\[
J'=(\Lambda_2-\mu_\beta)\sin^{n-1}\theta\,gv,
\qquad J(\theta)=\sin^{n-1}\theta(g'v-gv').
\]

At the pole $g$ and $v$ vanish linearly and their derivatives are bounded, so $J(0)=0$ even when $n=2$. The expansion of $f'$ gives $g>0$ for small $\theta>0$. If $\theta_0\in(0,\pi/2]$ were the first positive zero of $g$, then $J'>0$ on $(0,\theta_0)$, so $J(\theta_0)>0$. Yet $g'(\theta_0)\leq0$ and $v(\theta_0)\geq0$ imply $J(\theta_0)\leq0$, including when $\theta_0=\pi/2$. Thus $g(\pi/2)>0$, and \eqref{eq:F-sphere-derivative} gives $F'(R_s)>0$. In particular, $F(h)>0$ for $R_s<h<R_s+\varepsilon$ if $\varepsilon>0$ is small enough.

It remains to show that $\mathcal N(h)=1$ in this interval. At $h=R_s$,
\[
p_{R_s}(z)=-\frac z{\sqrt{R_s^2-z^2}},\qquad p_{R_s}'(0)=-R_s^{-1}<0.
\]
By continuity, we can choose $z_0>0$ and decrease $\varepsilon$ so that $p_h'<0$ on $[0,z_0]$ and $p_h(z_0)<0$ for $R_s\leq h\leq R_s+\varepsilon$. Since $p_h(0)=F(h)>0$ for $R_s<h<R_s+\varepsilon$, the slope has exactly one zero in $(0,z_0)$ for each such $h$.

To exclude further zeros near the pole, use Lemma~\ref{lem:pole}. The expansion \eqref{eq:pole-expansion} holds uniformly near $h=R_s$, with $b_h$ bounded away from zero. Thus we can choose $r_*>0$ such that $z_h'(r)<0$ for $0<r\leq r_*$ and all nearby $h$. Choose $z_1$ with $\max\{z_0,z_{R_s}(r_*)\}<z_1<R_s$. After decreasing $\varepsilon$, we have $z_h(r_*)<z_1<h$, so $p_h<0$ on $[z_1,h)$. On the remaining compact interval $[z_0,z_1]$, the spherical slope is strictly negative and stays so under small changes in $h$. Hence $\mathcal N(h)=1$.
\end{proof}

\begin{lemma}\label{lem:finite}
For every $h>0$, $\mathcal N(h)$ is finite, and every zero of $p_h$ in $[0,h)$ is simple.
\end{lemma}

\begin{proof}
If $p_h(z_0)=0$, then by \eqref{eq:ode},
\[
p_h'(z_0)=\frac{n-k}{kr_h(z_0)}\bigl(1-r_h(z_0)^{k+s}\bigr).
\]
If $r_h(z_0)=1$, uniqueness for \eqref{eq:ode} would give $r_h\equiv1$, contradicting $r_h(z)\to0$ as $z\uparrow h$. Thus $p_h'(z_0)\ne0$. By Lemma~\ref{lem:pole}, the zeros lie in a compact interval $[0,z_*]\subset[0,h)$. They are isolated and form a closed set there, so there are only finitely many.
\end{proof}

The slope $p_h$ is negative near the pole and changes sign at each interior zero. Following the profile from the pole to the equator gives
\begin{equation}\label{eq:parity}
 \sgn F_\beta(h)=(-1)^{\mathcal N_\beta(h)+1}
 \qquad\text{whenever } F_\beta(h)\ne0 .
\end{equation}

\needspace{9\baselineskip}
\begin{lemma}\label{lem:lsc}
Let $h_0>0$. If $F(h_0)\neq0$, then $\mathcal N$ is constant near $h_0$.
If $F(h_0)=0$, then for $h$ near $h_0$ the analytic extension of $p_h$
across $z=0$ has a unique zero near the equator. This zero $z=\zeta(h)$
depends real-analytically on $h$, with $\zeta(h_0)=0$, and
\[
\mathcal N(h)=\mathcal N(h_0)+\ind_{\{\zeta(h)>0\}}.
\]
In particular, $\mathcal N$ is lower semicontinuous. The same conclusions hold when $h$ and $\beta$ vary jointly.
\end{lemma}

\begin{proof}
By Lemma~\ref{lem:pole}, there is a common $r_*>0$ such that $z_h'(r)<0$ for $0<r\leq r_*$ and $h$ near $h_0$. Choose $z_*$ with $z_{h_0}(r_*)<z_*<h_0$. By continuity, $z_h(r_*)<z_*<h$ for all sufficiently close $h$, so $p_h<0$ on $[z_*,h)$. Let $z_1,\ldots,z_m$ be the interior zeros of $p_{h_0}$, where $m=\mathcal N(h_0)$. By Lemma~\ref{lem:finite} and the analytic implicit function theorem, each $z_i$ continues uniquely to a zero $z_i(h)$ in a small open interval $I_i\subset(0,z_*)$. We take these intervals to have pairwise disjoint closures in $(0,z_*)$.

If $F(h_0)\neq0$, then $|p_{h_0}|$ has a positive minimum on $[0,z_*]\setminus\bigcup_i I_i$. By continuous dependence, $p_h$ has no zeros there for $h$ near $h_0$. Thus $\mathcal N(h)=m$.

If $F(h_0)=0$, then $p_{h_0}'(0)\neq0$ by Lemma~\ref{lem:finite}. Apply the analytic implicit function theorem to the extension across $z=0$ to obtain a unique zero $z=\zeta(h)$ in a small interval $(-\delta,\delta)$ disjoint from the $I_i$. The same compactness argument excludes additional zeros on $[\delta,z_*]\setminus\bigcup_i I_i$. Hence
\[
\mathcal N(h)=\begin{cases}
\mathcal N(h_0),&\zeta(h)\leq0,\\
\mathcal N(h_0)+1,&\zeta(h)>0.
\end{cases}
\]
The joint analyticity established in the proof of Proposition~\ref{prop:extension} allows the same argument with both $h$ and $\beta$ varying.
\end{proof}

\begin{lemma}\label{lem:height}
For fixed $n,k,\beta$, distinct closing heights other than $R_s$ yield pairwise noncongruent hypersurfaces.
\end{lemma}
\begin{proof}
Rotational and reflection symmetry place the surface centroid at the origin. Thus any Euclidean congruence between two such hypersurfaces fixes the origin. By \eqref{eq:pole-expansion}, near either pole we have
\[
 |X|^2=h^2+(1-hb_h)r^2+O(r^4),\qquad
 hb_h=(h/R_s)^{(k+s)/k}.
\]
Since $h\neq R_s$, both poles are isolated, nondegenerate critical points of $|X|^2$ on the hypersurface. Every other critical point lies on a positive-dimensional rotational orbit of critical points. A congruence must therefore preserve the pair of poles and their distance $2h$.
\end{proof}

\begin{lemma}\label{lem:shoot}
Fix $\beta>1$. Suppose $R_s<a<b$ and $j\geq1$ is an integer such that $F(a)\neq0$ and $\mathcal N(a)\leq j<\mathcal N(b)$. Then there is a closing height $h_*\in(a,b)$ with $\mathcal N(h_*)=j$. After reflection, the radius has exactly $j$ local minima between the poles. For fixed $n,k,\alpha$, distinct values of $j$ yield noncongruent nonspherical solutions.
\end{lemma}

\begin{proof}
Define
\[
K=\{h\in[a,b]:\mathcal N(h)\leq j\}.
\]
By Lemma~\ref{lem:lsc}, $K$ is compact. Since $F(a)\ne0$, local constancy gives $[a,a+\eta]\subset K$ for some $\eta>0$. Since $b\notin K$, we have $h_*=\max K\in(a,b)$. If $F(h_*)\neq0$, local constancy would put an interval to the right of $h_*$ in $K$, contradicting maximality. Thus $F(h_*)=0$. Set $m=\mathcal N(h_*)\leq j$. For $h>h_*$ sufficiently close to $h_*$, Lemma~\ref{lem:lsc} gives $\mathcal N(h)\in\{m,m+1\}$. Since $h\notin K$, we have $\mathcal N(h)>j$, forcing $m=j$.

By Lemma~\ref{lem:closed}, reflection gives a closed solution. Its slope has $j$ zeros in $(-h_*,0)$, another $j$ in $(0,h_*)$, and one at the equator. All $2j+1$ zeros are simple by Lemma~\ref{lem:finite} and reflection. The slope is positive near $-h_*$ and negative near $h_*$. Thus the interior critical points of the radius alternate between local maxima and local minima, starting and ending with a local maximum. Exactly $j$ are local minima.

Distinct values of $j$ give distinct heights $h_*>R_s$, so the claim follows from Lemma~\ref{lem:height}.
\end{proof}

\section{Polar caps at large pole heights}\label{sec:caps}

To count the zeros of $p_h$ as $h\to\infty$, we compare the cap with the unit cylinder. We first identify the linearized equation and then estimate the height and slope at which the cap enters a fixed neighborhood of the cylinder. Set $y=r-1$ and $p=y_z$. Then \eqref{eq:ode} becomes
\begin{equation}\label{eq:y-equation}
y_{zz}=d\left[\frac{1+p^2}{1+y}-(1+y)^{k-1}(1+y-zp)^s(1+p^2)^{(k+2-s)/2}\right].
\end{equation}
Expanding the right-hand side near $(y,p,zp)=(0,0,0)$, we obtain
\begin{align*}
\frac{y_{zz}}d
&=(1+p^2)(1-y+O(y^2))\\
&\quad-(1+(k-1)y+O(y^2))\\
&\qquad\times(1+s(y-zp)+O((y-zp)^2))(1+O(p^2))\\
&=-(k+s)y+szp+O(|y|^2+|p|^2+|zp|^2).
\end{align*}
Since $ds=D$ and $d(k+s)=DN$ by \eqref{eq:parameters}, we obtain
\begin{equation}\label{eq:linearization}
y_{zz}-Dzy_z+DNy=O(|y|^2+|y_z|^2+|zy_z|^2).
\end{equation}
Setting $x=\sqrt D\,z$ and $y(z)=H(x)$ transforms the homogeneous linear equation into the Hermite equation $H''-xH'+NH=0$. To justify the linearization, we need to control $zp$ as well as $y$ and $p$. We begin with the inverse graph near the pole.

\begin{lemma}\label{lem:convex}
Along the initial inverse graph $z=z_h(r)$, the function $w=w_h(r)=-z_h'(r)$ satisfies $w_r>0$ as long as $z\geq0$ and $0<w<\infty$.
\end{lemma}

\begin{proof}
By the analytic expansion \eqref{eq:pole-expansion}, $w_r=b_h+O(r^2)>0$ for all sufficiently small $r>0$. Substituting $p=-1/w$ into \eqref{eq:ode}, we find
\begin{equation}\label{eq:inverse-ode}
w_r=d\frac{1+w^2}{r}\mathcal G,
\qquad \mathcal G=-w+r^k(rw+z)^sw^{1-s}(1+w^{-2})^{(k-s)/2}.
\end{equation}
Suppose that $r_*>0$ is the first zero of $w_r$ in this interval. Then $\mathcal G(r_*)=0$ and $\mathcal G>0$ on $(0,r_*)$. Since $(rw+z)_r=rw_r$, differentiating $\mathcal G$ at $r_*$ gives
\begin{align*}
\mathcal G_r(r_*)&=kr_*^{k-1}(r_*w(r_*)+z(r_*))^s w(r_*)^{1-s}
 (1+w(r_*)^{-2})^{(k-s)/2}\\
&=\frac{k}{r_*}\bigl(\mathcal G(r_*)+w(r_*)\bigr)=\frac{kw(r_*)}{r_*}>0.
\end{align*}
At a first zero approached from positive values, we must have $\mathcal G_r(r_*)\leq0$. This contradiction proves the claim.
\end{proof}

\begin{proposition}\label{prop:inverse}
Fix $b_*\in(0,1)$. For all sufficiently large $h$, the initial inverse graph $z_h(r)$ extends to $r=b_*$ and satisfies
\[
ch\leq z_h(r)\leq h,\qquad 0\leq r\leq b_*,
\]
where $c>0$ is independent of $h$. Moreover,
\begin{equation}\label{eq:entry-limit}
\lim_{h\to\infty}\frac{w_h(b_*)}{z_h(b_*)}=\mathcal A(b_*),
\qquad \mathcal A(r)=\frac{r^{N-1}}{1-r^N}.
\end{equation}
\end{proposition}

\begin{proof}
\noindent\textbf{Step 1.} We first bound the height from below. Let $[0,r_{\max})$ be the maximal interval on which the initial inverse graph satisfies $z>0$ and $0<w<\infty$ for $r>0$. By Lemma~\ref{lem:convex}, $w_r>0$. Thus for $0<r<\min\{b_*,r_{\max}\}$, \eqref{eq:inverse-ode} implies
\[
w^s<r^k(rw+z)^s(1+w^{-2})^{(k-s)/2}.
\]
Raising both sides to the power $1/s$ and using $N=k/s+1$, we obtain
\begin{equation}\label{eq:entry-inequality}
w(1-r^N\Psi(w))<r^{N-1}z\Psi(w),
\qquad \Psi(w)=(1+w^{-2})^{(\beta-1)/2}.
\end{equation}
Write $\Delta(r)=1-r^N$. For any $\delta>0$, set
\[
\varepsilon_\delta=\frac{\delta(1-b_*^N)}{1+\delta b_*^N}.
\]
Choose $W_\delta>0$ so large that, whenever $w\geq W_\delta$,
\[
\Psi(w)<1+\varepsilon_\delta=\frac{1+\delta}{1+\delta b_*^N}
\leq\frac{1+\delta}{1+\delta r^N}.
\]
In this case, $r^N\Psi(w)<1$, and
\[
\frac{\Psi(w)}{1-r^N\Psi(w)}\leq\frac{1+\delta}{1-r^N}.
\]
It follows from \eqref{eq:entry-inequality} that $w\leq(1+\delta)\mathcal A(r)z$ when $w\geq W_\delta$. Including the case $w<W_\delta$, we obtain
\begin{equation}\label{eq:entry-upper}
w\leq W_\delta+(1+\delta)\mathcal A(r)z,
\qquad z_r+(1+\delta)\mathcal A(r)z\geq-W_\delta.
\end{equation}
Since $\mathcal A(r)=-N^{-1}(\log\Delta(r))'$, the integrating factor $\mu(r)=\Delta(r)^{-(1+\delta)/N}$ satisfies
\[
(\mu z)'=\mu\bigl(z_r+(1+\delta)\mathcal A(r)z\bigr)\geq-W_\delta\mu.
\]
Using $\mu(0)=1$ and $z(0)=h$, we find
\[
z(r)\geq\Delta(r)^{(1+\delta)/N}
\left(h-W_\delta\int_0^r\Delta(t)^{-(1+\delta)/N}\dd t\right).
\]
For $h\geq2W_\delta\int_0^{b_*}\Delta(t)^{-(1+\delta)/N}\dd t$, this gives
\begin{equation}\label{eq:entry-height}
C_\delta h\leq z(r)\leq h,\qquad C_\delta=\tfrac12\Delta(b_*)^{(1+\delta)/N}.
\end{equation}
If $r_{\max}\leq b_*$, then $w(r)\geq w(r_{\max}/2)>0$ for $r_{\max}/2\leq r<r_{\max}$. By \eqref{eq:entry-upper} and \eqref{eq:entry-height}, $w$ is bounded above and $z$ stays bounded away from zero. For fixed $h$, the trajectory on this interval therefore lies in a compact subset of the regular domain of \eqref{eq:inverse-ode}. We could then continue the inverse graph past $r_{\max}$, a contradiction. Hence $r_{\max}>b_*$.

\medskip\noindent\textbf{Step 2.} To prove \eqref{eq:entry-limit}, set $T_h=w_h/z_h$. For each $\lambda=1+\delta>1$, the estimates above yield
\[
T_h(b_*)\leq\lambda \mathcal A(b_*)+\frac{W_\delta}{C_\delta h}.
\]
Taking $h\to\infty$ and then $\lambda\downarrow1$ gives $\limsup_{h\to\infty}T_h(b_*)\leq \mathcal A(b_*)$.
For the reverse inequality, suppose that there exist $h_j\to\infty$ and $\varepsilon>0$ such that
\[
T_{h_j}(b_*)\leq \mathcal A(b_*)-\varepsilon.
\]
Since
\[
T_h'=\frac{w_h'}{z_h}+T_h^2>0,
\]
$T_h$ is strictly increasing. We will show that the assumed gap forces an unbounded change in $\arctan w_{h_j}$ on a fixed interval. Write $T=w/z$ and
\[
\Xi(w)=(1+w^{-2})^{(k-s)/2}.
\]
The expression $\mathcal G$ in \eqref{eq:inverse-ode} can be written as
\begin{align*}
\mathcal G&=-w+r^kw\left(r+\frac1T\right)^s\Xi(w)\\
&=z^sw^{1-s}\bigl(r^k(1+rT)^s\Xi(w)-T^s\bigr).
\end{align*}
Furthermore,
\begin{equation}\label{eq:angle-derivative}
(\arctan w)_r=\frac{d}{r}\mathcal G.
\end{equation}
Define $g(r,T)=r^k(1+rT)^s-T^s$. For $0<r<1$, we have $g(r,T)>0$ when $0\leq T<\mathcal A(r)$ and $g(r,\mathcal A(r))=0$. Decrease $\varepsilon$ if necessary so that $0<\varepsilon<\mathcal A(b_*)/2$. Choose $r_0\in(0,b_*)$ with $\mathcal A(r_0)>\mathcal A(b_*)-\varepsilon/2$. Since $T_h$ and $\mathcal A$ are increasing, for $r\in[r_0,b_*]$ we have
\[
T_{h_j}(r)\leq \mathcal A(b_*)-\varepsilon\leq \mathcal A(r)-\varepsilon/2.
\]
By compactness, $g(r,T_{h_j}(r))\geq C_0>0$ on $[r_0,b_*]$, uniformly in $j$. Since $k>s$ and thus $\Xi(w)\geq1$, we obtain
\begin{align*}
r^k(1+rT)^s\Xi(w)-T^s
&=g(r,T)\Xi(w)+(\Xi(w)-1)T^s\\
&\geq C_0 \Xi(w).
\end{align*}
Consequently,
\begin{equation}\label{eq:G-lower}
\mathcal G\geq C_0z^sw^{1-s}(1+w^{-2})^{(k-s)/2}
\end{equation}
on $[r_0,b_*]$ along this sequence.

If $0<w\leq1$, then $w^{1-s}(1+w^{-2})^{(k-s)/2}\geq w^{1-k}\geq1$, so $\mathcal G\geq C_0z^s$. If $w\geq1$ and $0<s\leq1$, the same bound follows from $w^{1-s}\geq1$. Finally, if $w\geq1$ and $s>1$, then \eqref{eq:entry-upper} and \eqref{eq:entry-height} give $w\leq\widetilde C z$ for a constant $\widetilde C$ independent of $j$. Hence
\[
\mathcal G\geq C_0 z^s(\widetilde C z)^{1-s}\geq\widetilde C_0 z.
\]
Using \eqref{eq:entry-height}, we obtain $\mathcal G\geq C'\min\{h_j,h_j^s\}$ on $[r_0,b_*]$. Integrating \eqref{eq:angle-derivative} now yields
\[
\arctan w_{h_j}(b_*)-\arctan w_{h_j}(r_0)
\geq C''\min\{h_j,h_j^s\}\longrightarrow+\infty.
\]
This contradicts the boundedness of $\arctan w$ and proves \eqref{eq:entry-limit}.
\end{proof}

\section{Hermite functions and power estimates}\label{sec:hermite}

\subsection{Hermite polynomials and generalized Hermite functions}\label{sec:functions}

We use the probabilists' Hermite polynomials. Our $H_m$ is denoted by $\mathrm{He}_m$ in \cite[Table~18.3.1]{dlmf}. For each integer $m\geq0$, define
\[
H_m(x)=\left.\frac{\partial^m}{\partial t^m}\right|_{t=0}e^{tx-t^2/2}.
\]
Equivalently,
\begin{align*}
H_m(x)&=(-1)^me^{x^2/2}\frac{\dd^m}{\dd x^m}e^{-x^2/2},\\
H_m(x)&=m!\sum_{j=0}^{\floor{m/2}}\frac{(-1)^jx^{m-2j}}{2^j j!(m-2j)!}.
\end{align*}
These are the monic orthogonal polynomials for the Gaussian inner product
\[
\ip{f}{g}=\frac1{\sqrt{2\pi}}\int_{-\infty}^{\infty}f(x)g(x)e^{-x^2/2}\dd x.
\]
They satisfy $\ip{H_i}{H_j}=j!\ind_{\{i=j\}}$. The generating function gives the identities
\begin{enumerate}
\item $H_m(-x)=(-1)^mH_m(x)$.
\item $H_m'(x)=mH_{m-1}(x)$ for $m\geq1$.
\item $H_{m+1}(x)=xH_m(x)-mH_{m-1}(x)$ for $m\geq1$.
\item $H_m''(x)-xH_m'(x)+mH_m(x)=0$.
\end{enumerate}
By orthogonality, $H_m$ has $m$ simple real zeros. By parity, exactly $\floor{m/2}$ of them are positive.

Since $N=\beta+1$ need not be an integer, we also need Hermite functions of real order. For $a>0$, set
\[
H_{-a}(x)=\frac1{\Gamma(a)}\int_0^\infty t^{a-1}e^{-xt-t^2/2}\dd t.
\]
Let $R_+=x-\frac{\dd}{\dd x}$. For $b\in\R$, choose an integer $m\geq0$ such that $b-m<0$, and set
\[
H_b(x)=(R_+)^m H_{b-m}(x).
\]
The integral representation and recurrence relations for the parabolic cylinder function $U$ in \cite[(12.5.1), (12.8.1)--(12.8.3)]{dlmf} give
\[
H_b(x)=e^{x^2/4}U(-b-\tfrac12,x).
\]
Thus the definition is independent of $m$. The integral and the raising operator $R_+$ give smooth dependence on $(b,x)$, since we may choose $m$ locally constant in $b$. At nonnegative integer orders this definition agrees with the polynomials above by \cite[(12.7.2)]{dlmf}. For every real $b$, the same recurrences yield
\[
H_{b+1}=xH_b-bH_{b-1},\qquad H_b'=bH_{b-1},\qquad
H_b''-xH_b'+bH_b=0.
\]
As $x\to+\infty$, the expansion in \cite[(12.9.1)]{dlmf} gives
\begin{equation}\label{eq:hermite-growth}
H_b(x)=x^b\left(1-\frac{b(b-1)}{2x^2}+O(x^{-4})\right).
\end{equation}
For $b>0$, we claim that
\begin{equation}\label{eq:hermite-zeros}
\#\{x>0:H_b(x)=0\}=\ceil{\frac{b-1}{2}}.
\end{equation}
To locate the orders at which the count can change, we first evaluate $H_b(0)$. For $b<0$, the integral formula and the duplication formula for the gamma function give
\[
 H_b(0)=\frac{2^{b/2}\sqrt\pi}{\Gamma((1-b)/2)}.
\]
The relation $H_{b+1}(0)=-bH_{b-1}(0)$ extends this identity to all real $b$, with $1/\Gamma$ interpreted as an entire function. Hence $H_b(0)=0$ precisely when $b$ is a positive odd integer.

We next rule out zeros escaping to $+\infty$ as $b$ varies in a compact interval. The remainder inside the parentheses in \eqref{eq:hermite-growth} is uniform on every such interval. Indeed, for $b=-a<0$, substitute $t=u/x$ in the integral and apply $0\leq e^{-v}-1+v\leq v^2/2$ with $v=u^2/(2x^2)$. The absolute value of the remainder is at most $\Gamma(a+4)/(8\Gamma(a)x^4)$. For a general compact interval of orders, shift the interval down by a fixed integer until it lies in $(-\infty,0)$, then apply the three-term recurrence successively.

Thus $H_b$ is positive for all sufficiently large $x$, locally uniformly in $b$. Every real zero is simple by uniqueness for the Hermite equation. Compactness and the implicit function theorem now show that the positive zero count is locally constant wherever $H_b(0)\ne0$. On $2j-1<b<2j+1$ with $j\geq0$ an integer, the count equals that at $2j$, namely $j$. At $b=2j+1$ the polynomial has $j$ positive zeros and a zero at the origin. This proves \eqref{eq:hermite-zeros}.

\begin{remark}
The Hermite equation also admits an exponentially growing solution. Choose $R>0$ so that $H_b>0$ on $[R,\infty)$. Reduction of order gives a solution linearly independent of $H_b$ on this interval,
\[
y(x)=H_b(x)\int_R^x\frac{e^{t^2/2}}{H_b(t)^2}\dd t,
\qquad y(x)\sim e^{x^2/2}x^{-b-1}\quad(x\to+\infty).
\]
\end{remark}

\subsection{Power estimates near the cylinder}\label{sec:powers}

Set $V_h(z)=1-r_h(z)$ for $0\le z<h$. Where $r_h<1$, this is the radial distance to the unit cylinder. This quantity is distinct from the pole variable $V$ in Section~\ref{sec:poles}. Since $H_N(\sqrt D\,z)\sim D^{N/2}z^N$ as $z\to\infty$, we seek bounds on $V_h(z)/V_h(Z)$ by powers of $z/Z$. We therefore consider the logarithmic derivative
\[
\eta_h(z)=\frac{zV_h'(z)}{V_h(z)}=-\frac{zp_h(z)}{V_h(z)}
\]
on intervals where $V_h>0$.

\begin{lemma}\label{lem:power}
There exist $\delta\in(0,1)$, $Z_0>1$, $C_\delta>0$, and $H>0$ such that for every $h\geq H$, the cap reaches $r=1-\delta$ at a height $z_h^{\mathrm{in}}>Z_0$ satisfying
\[
C_\delta h\leq z_h^{\mathrm{in}}<h,\qquad r_h(z_h^{\mathrm{in}})=1-\delta.
\]
On $[Z_0,z_h^{\mathrm{in}}]$ we have $0<V_h\leq\delta$ and
\begin{equation}\label{eq:strip-eta}
(N-1)V_h\leq zV_h'\leq(N+1)V_h.
\end{equation}
In particular, on the same interval,
\begin{equation}\label{eq:power-bound}
\delta\left(\frac z{z_h^{\mathrm{in}}}\right)^{N+1}
\leq V_h(z)\leq\delta\left(\frac z{z_h^{\mathrm{in}}}\right)^{N-1}.
\end{equation}
\end{lemma}

\begin{proof}
We will choose $\delta\in(0,1)$ small, then $Z_0>1$ large, and finally $h$ sufficiently large. Set $b_*=1-\delta$. By Proposition~\ref{prop:inverse}, the inverse graph reaches $r=b_*$ at the height $z_h^{\mathrm{in}}=z_h(b_*)$ with $C_\delta h\leq z_h^{\mathrm{in}}<h$. In particular, $z_h^{\mathrm{in}}>Z_0$ for large $h$. By \eqref{eq:entry-limit},
\[
\eta_h(z_h^{\mathrm{in}})=\frac{z_h^{\mathrm{in}}}{\delta w_h(b_*)}
\longrightarrow\frac{1-b_*^N}{(1-b_*)b_*^{N-1}}
\quad(h\to\infty).
\]
The limit on the right tends to $N$ as $\delta\downarrow0$. Thus for small $\delta$ and sufficiently large $h$,
\[
N-1<\eta_h(z_h^{\mathrm{in}})<N+1.
\]
Since $V_h(z_h^{\mathrm{in}})=\delta$ and $V_h'(z_h^{\mathrm{in}})>0$, we have $0<V_h<\delta$ and $N-1<\eta_h<N+1$ immediately to the left of $z_h^{\mathrm{in}}$.

To show that these inequalities persist as $z$ decreases to $Z_0$, let
\begin{align*}
a=\inf\{t\in[Z_0,z_h^{\mathrm{in}}]:\;&0<V_h(z)<\delta,\ N-1<\eta_h(z)<N+1\\
&\text{for all }z\in(t,z_h^{\mathrm{in}})\}.
\end{align*}
Suppress the subscript $h$ and write $\ell=(k+2-s)/2$. Using
\[
(r-zp)^s-r^s=-szp\int_0^1(r-tzp)^{s-1}\dd t,
\]
we may express the second equation of \eqref{eq:ode} as $p_z=a_0+b_1zp$, where
\begin{align*}
a_0&=d\left(\frac{1+p^2}{r}-r^{k+s-1}(1+p^2)^\ell\right),\\
b_1&=D r^{k-1}(1+p^2)^\ell\int_0^1(r-tzp)^{s-1}\dd t.
\end{align*}
It follows that $V''=-a_0+b_1zV'$. Differentiating $\eta=zV'/V$ gives
\begin{equation}\label{eq:eta-equation}
\eta'=\frac{\eta-\eta^2}{z}+z\left(b_1\eta-\frac{a_0}{V}\right).
\end{equation}

On $(a,z_h^{\mathrm{in}})$, the defining inequalities imply
\[
|zp|\leq(N+1)V\leq(N+1)\delta,\qquad
\frac{p^2}{V}\leq\frac{(N+1)^2\delta}{z^2}\leq(N+1)^2\delta.
\]
With $r=1-V$, expand $a_0$ and $b_1$ at $(V,p^2,zp)=(0,0,0)$. Since $a_0=DNV+O(V^2+p^2)$, the preceding bounds give, uniformly on this interval,
\begin{equation}\label{eq:strip-coefficients}
\frac{a_0}{V}=DN+O(\delta),\qquad b_1=D+O(\delta).
\end{equation}
There exists a constant $C>0$, depending only on the fixed parameters, such that
\[
\left|b_1\eta-\frac{a_0}{V}-D(\eta-N)\right|\leq C\delta.
\]

For $a<z<z_h^{\mathrm{in}}$, integration of $(\log V)'=\eta/z$ from $z$ to $z_h^{\mathrm{in}}$ gives
\[
 V(z)\geq\delta(z/z_h^{\mathrm{in}})^{N+1}.
\]
Since $a\geq Z_0>0$, we have $V(a)>0$. Moreover, $\eta>N-1>0$ implies $V'>0$ on the open interval, so $V(a)<\delta$. Thus $\eta$ extends continuously to $a$. If $a>Z_0$, the definition of $a$ forces $\eta(a)\in\{N-1,N+1\}$.

Let $C_0=\max_{\eta\in[N-1,N+1]}|\eta-\eta^2|$. Choose $\delta>0$ sufficiently small that $C\delta\leq D/4$, and then choose $Z_0>1$ sufficiently large that $C_0\leq DZ_0^2/4$. We now rule out both endpoint values. If $\eta(a)=N-1$, then \eqref{eq:eta-equation} gives
\[
\eta'(a)\leq\frac{DZ_0^2}{4a}+a(-D+C\delta)
\leq-\frac{Da}{2}<0.
\]
It follows that $\eta(z)<N-1$ immediately to the right of $a$, a contradiction. If $\eta(a)=N+1$, then similarly
\[
\eta'(a)\geq-\frac{DZ_0^2}{4a}+a(D-C\delta)
\geq\frac{Da}{2}>0,
\]
which contradicts $\eta(z)<N+1$ immediately to the right of $a$. Hence $a=Z_0$, and \eqref{eq:strip-eta} follows, including its endpoint values by continuity. Integrating
\[
\frac{N-1}{z}\leq(\log V_h)'\leq\frac{N+1}{z}
\]
from $z$ to $z_h^{\mathrm{in}}$ and using $V_h(z_h^{\mathrm{in}})=\delta$ proves \eqref{eq:power-bound}.
\end{proof}

\begin{remark}
The same proof yields estimates with $N\pm\varepsilon$ in place of $N\pm1$ for any fixed sufficiently small $\varepsilon>0$.
\end{remark}

We now normalize the perturbation at the fixed height $Z_0$. With $N=\beta+1$, set
\begin{equation}\label{eq:Pbeta}
P_\beta(z)=H_N(\sqrt D\,z).
\end{equation}
It satisfies
\begin{equation}\label{eq:Hermite-z}
P_\beta''-DzP_\beta'+DNP_\beta=0.
\end{equation}
In Lemma~\ref{lem:power} first take $\delta$ small enough for the Taylor
estimates in Section~\ref{sec:asymptotics} to hold when $|r-1|\le\delta$ and
$|p|\le|zp|\le(N+1)\delta$. Then fix $Z_0$ large enough that
$P_\beta(z)>0$ for $z\ge Z_0$, using \eqref{eq:hermite-growth}.
For sufficiently large $h$, define the amplitude
\begin{equation}\label{eq:amplitude}
A_h=\frac{r_h(Z_0)-1}{P_\beta(Z_0)}<0.
\end{equation}
By \eqref{eq:power-bound} and $C_\delta h\leq z_h^{\mathrm{in}}<h$, there exist $c,C>0$, independent of $h$, such that
\begin{equation}\label{eq:amplitude-bound}
ch^{-(N+1)}\leq|A_h|\leq Ch^{-(N-1)}.
\end{equation}
In particular, $A_h\to0$ as $h\to\infty$. To estimate the perturbation in terms of $A_h$ on $[Z_0,z_h^{\mathrm{in}}]$, observe that
\[
\log\frac{V_h(z)}{V_h(Z_0)}=\int_{Z_0}^z\frac{\eta_h(t)}{t}\dd t
\leq(N+1)\log\frac{z}{Z_0}.
\]
Together with $p_h=-\eta_hV_h/z$, this gives
\begin{equation}\label{eq:strip-growth}
V_h(z)\leq C|A_h|z^{N+1},\qquad |p_h(z)|\leq C|A_h|z^N
\quad (Z_0\leq z\leq z_h^{\mathrm{in}}).
\end{equation}

\section{Hermite asymptotics and proofs of the main theorems}\label{sec:asymptotics}

The power bounds in Section~\ref{sec:hermite} control the size of the perturbation. To identify its leading term, we use a Gaussian-weighted Wronskian to estimate the contribution of the exponentially growing solution. This yields an expansion in the amplitude $A_h$ defined in \eqref{eq:amplitude}.

\begin{theorem}\label{thm:asym}
Fix $\beta=k\alpha>1$. For every $T>0$, there exist constants $C_T,h_T>0$ such that, for $h\geq h_T$,
\begin{equation}\label{eq:main-asymptotic}
\norm{r_h-1-A_hP_\beta}_{C^2([0,T])}\leq C_T A_h^2.
\end{equation}
In particular, $p_h/A_h\to P_\beta'$ in $C^1_{\mathrm{loc}}([0,\infty))$ as $h\to\infty$.
\end{theorem}

\begin{proof}
\noindent\textbf{Step 1. Compact intervals.}
Write $y_h=r_h-1$, $P=P_\beta$, and
$\mathcal L_\beta=\partial_{zz}-Dz\partial_z+DN$. By \eqref{eq:linearization},
$\mathcal L_\beta y_h=R_h$ with
\begin{equation}\label{eq:remainder}
 |R_h|\le C\bigl(|y_h|^2+|p_h|^2+|zp_h|^2\bigr)
\end{equation}
near $(y_h,p_h,zp_h)=(0,0,0)$. For fixed $T_0=\max\{T,Z_0\}$ we claim
\begin{equation}\label{eq:compact-R}
 \sup_{[0,T_0]}|R_h|\le C_{T_0}A_h^2 .
\end{equation}
Indeed, at $Z_0$ we have $y_h=A_hP$ and
$|p_h|\le(N+1)|y_h|/Z_0$ by \eqref{eq:strip-eta}. On $[0,T_0]$ the
system for $(y_h,p_h)$ is uniformly Lipschitz near the zero solution.
Thus, as long as the pair stays in this neighborhood, Gronwall's
inequality in either direction from $Z_0$ gives
\[
 |y_h(z)|+|p_h(z)|\le C|A_h|\exp(C_{T_0}|z-Z_0|).
\]
Since $A_h\to0$, this excludes a first exit for large $h$. Hence
\begin{equation}\label{eq:compact-yp}
 \sup_{[0,T_0]}(|y_h|+|p_h|)\le C_{T_0}|A_h|,
\end{equation}
and \eqref{eq:remainder} proves \eqref{eq:compact-R}.

\medskip\noindent\textbf{Step 2. The weighted Wronskian.}
Set $\rho(z)=e^{-Dz^2/2}$ and $b=z_h^{\mathrm{in}}$. Define
\begin{equation}\label{eq:Wronskian}
 W_h=\rho(P y_h'-P'y_h).
\end{equation}
Since $\mathcal L_\beta P=0$ and $\rho'=-Dz\rho$,
\begin{equation}\label{eq:Wronskian-derivative}
 W_h'=\rho P R_h .
\end{equation}
At $b$ we have $y_h(b)=-\delta$ and $|p_h(b)|\le(N+1)\delta/b$.
On $[Z_0,\infty)$, $P$ is bounded above and below by positive
multiples of $z^N$ and $P'=O(z^{N-1})$. Thus
$|W_h(b)|\le C\rho(b)b^{N-1}$. Since $C_\delta h\le b<h$,
\eqref{eq:amplitude-bound} gives $|A_h|\ge c b^{-N-1}$ and
\begin{equation}\label{eq:entry-W}
 W_h(b)=o(|A_h|^j)\qquad\text{for every }j>0.
\end{equation}

We retain the error estimate on the whole interval $[Z_0,b]$ for
use at the critical dimension. By \eqref{eq:strip-eta} and
\eqref{eq:strip-growth}, $|p_h|\le|zp_h|\le(N+1)V_h$ there, so
\begin{equation}\label{eq:strip-R}
 |R_h|\le CV_h^2\le C A_h^2 z^{2N+2},\qquad Z_0\le z\le b .
\end{equation}
Integrating \eqref{eq:Wronskian-derivative} backwards gives
\[
 |W_h(z)|\le C A_h^2\left(\rho(b)b^{3N+1}
       +\int_z^\infty \rho(t)t^{3N+2}\dd t\right)
 \le C A_h^2\rho(z)z^{3N+1}.
\]
The last inequality follows by setting $v=t^2-z^2$ in the integral
and using the boundedness of $e^{-Dv/2}(1+v)^{(3N+1)/2}$ for
$v=b^2-z^2\ge0$ in the first term.

\medskip\noindent\textbf{Step 3. The error.}
Let $e_h=y_h-A_hP$. Then $e_h(Z_0)=0$ and
\[
 \left|\left(\frac{e_h}{P}\right)'\right|
 =\frac{|W_h|}{\rho P^2}\le C A_h^2 z^{N+1}
 \qquad(Z_0\le z\le b).
\]
Integration and the bounds on $P,P'$ yield
\begin{equation*}\tag{7.8a}\label{eq:strip-error}
 |e_h(z)|+z|e_h'(z)|\le C A_h^2 z^{2N+2}\qquad(Z_0\le z\le b).
\end{equation*}
In particular $e_h'(Z_0)=O(A_h^2)$. Applying Gronwall's inequality
to $\mathcal L_\beta e_h=R_h$ on $[0,T_0]$ with these initial data
and \eqref{eq:compact-R} gives $\|e_h\|_{C^1([0,T_0])}\le C_{T_0}A_h^2$.
The equation $e_h''=Dze_h'-DNe_h+R_h$ gives the same bound for
$e_h''$, proving \eqref{eq:main-asymptotic}. Division by $A_h$ gives
the asserted convergence of the slopes.
\end{proof}

By the Hermite derivative formula,
\begin{equation}\label{eq:P-derivative}
P_\beta'(z)=\sqrt D(\beta+1)H_\beta(\sqrt D\,z).
\end{equation}
By \eqref{eq:hermite-zeros}, $P_\beta'$ has exactly $\ceil{(\beta-1)/2}$ positive zeros, all simple. Each gives rise to an interior zero of $p_h$ for large $h$. If $P_\beta'(0)=0$, we must also decide whether an additional zero of $p_h$ lies just above the equator.

\begin{lemma}\label{lem:largezeros}
Fix $\beta=k\alpha>1$. For all sufficiently large $h$, the following hold.
\begin{enumerate}
\item If $P_\beta'(0)\neq0$, then
\[
\mathcal N(h)=\ceil{\frac{\beta-1}{2}},\qquad \sgn F(h)=-\sgn P_\beta'(0).
\]
\item If $P_\beta'(0)=0$, then $P_\beta(0)\neq0$ and
\[
\mathcal N(h)=\ceil{\frac{\beta-1}{2}}+\ind_{\{F(h)P_\beta(0)<0\}}.
\]
\end{enumerate}
In particular, $\mathcal N(h)\geq\ceil{(\beta-1)/2}$ for all sufficiently large $h$.
\end{lemma}

\begin{proof}
Choose $T>Z_0$ and $0<a<T$ so that all positive zeros of $P_\beta'$ lie in $(a,T)$. If $P_\beta'(0)=0$, take $a$ small enough that $P_\beta''$ has no zero on $[0,a]$, since $P_\beta''(0)=-DNP_\beta(0)\ne0$ by uniqueness. By Theorem~\ref{thm:asym}, $p_h/A_h\to P_\beta'$ in $C^1([0,T])$. Since these zeros are simple, each has a small neighborhood in which $p_h/A_h$ is strictly monotone and changes sign for large $h$. On the rest of $[a,T]$, $|P_\beta'|$ is bounded away from zero. Thus for large $h$,
\[
\#\{z\in[a,T]:p_h(z)=0\}=\ceil{\frac{\beta-1}{2}}.
\]

For large $h$ we have $z_h^{\mathrm{in}}>T$. Lemma~\ref{lem:power} gives $p_h=-\eta_hV_h/z<0$ on $[T,z_h^{\mathrm{in}}]$, and Proposition~\ref{prop:inverse} gives $p_h=-1/w_h<0$ on $[z_h^{\mathrm{in}},h)$.

It remains to consider $[0,a]$. If $P_\beta'(0)\neq0$, then $P_\beta'$ has no zeros on $[0,a]$, and neither does $p_h$ for large $h$. Since $A_h<0$, Theorem~\ref{thm:asym} gives $\sgn F(h)=-\sgn P_\beta'(0)$. This proves part (1).

If $P_\beta'(0)=0$, our choice of $a$ gives
$\sgn P_\beta''(z)=-\sgn P_\beta(0)$ throughout $[0,a]$.
Integration gives the same sign for $P_\beta'(a)$. Theorem~\ref{thm:asym} and $A_h<0$ therefore give, for sufficiently large $h$,
\[
\sgn p_h'(z)=\sgn P_\beta(0)\quad(0\leq z\leq a),
\qquad \sgn p_h(a)=\sgn P_\beta(0).
\]
By strict monotonicity, $p_h$ has exactly one zero in $(0,a)$ if $F(h)P_\beta(0)<0$ and none otherwise. In particular, a zero at the equator does not contribute to $\mathcal N(h)$.
\end{proof}

\subsection{Proof of Theorem~\ref{thm:main}(1)}\label{sec:counts}

\begin{proof}
Fix $\beta=k\alpha>3$ and put $J=\ceil{(\beta-1)/2}\ge2$.
By Lemma~\ref{lem:sphere} there is an $h_0>R_s$ with
$F(h_0)>0$ and $\mathcal N(h_0)=1$. Lemma~\ref{lem:largezeros}
gives $H>h_0$ with $\mathcal N(H)\ge J$. For every $1\le j<J$,
Lemma~\ref{lem:shoot} gives a closing height in $(h_0,H)$ with
exactly $j$ necks after reflection. Only the lower endpoint
$h_0$ must have nonzero slope. The distinct counts give distinct
heights, hence $J-1=\ceil{(\beta-3)/2}$ pairwise noncongruent
nonspherical solutions by Lemmas~\ref{lem:closed} and~\ref{lem:height}.
The common dilation by $B^{1/(k+s)}$ returns them to
\eqref{eq:shrinker} and preserves noncongruence.
\end{proof}

\subsection{The equatorial slope at odd integer values of \texorpdfstring{$\beta$}{beta}}\label{sec:odd}

For each fixed $\beta>1$, Theorem~\ref{thm:asym} gives
$F_\beta(h)=A_hP_\beta'(0)+O(A_h^2)$. By \eqref{eq:P-derivative}
the linear coefficient vanishes precisely at odd integers $\beta\ge3$.
The sign of the first nonzero term then determines whether an
additional turn occurs near the equator.

\medskip\noindent\textbf{The quadratic term.}
Write $M=k+s=sN$, $\ell=(k+2-s)/2$, and $t=zp$. In
\eqref{eq:y-equation} the product subtracted from $(1+p^2)/(1+y)$ is
$(1+y)^{M-1}(1-t/(1+y))^s(1+p^2)^\ell$.
Its quadratic part in $(y,p,t)$ is
\[
 \tbinom{M-1}{2}y^2-s(M-2)yt+\tbinom{s}{2}t^2+\ell p^2 .
\]
Subtracting this from $y^2+p^2$ and multiplying by $d=D/s$
gives the quadratic part of $R_h$,
\begin{equation}\label{eq:Qbeta}
\begin{split}
Q_\beta(y,p,z)=D\bigg[&-\frac{N(k+s-3)}2y^2-\frac{\beta-1}{2}p^2\\
&+(k+s-2)zyp-\frac{s-1}{2}(zp)^2\bigg].
\end{split}
\end{equation}
In a fixed sufficiently small neighborhood of $(y,p,zp)=(0,0,0)$, Taylor's theorem yields
\begin{equation}\label{eq:cubic-remainder}
|R_h-Q_\beta(y_h,p_h,z)|\leq C(|y_h|+|p_h|+|zp_h|)^3.
\end{equation}

\begin{lemma}\label{lem:quadratic}
Fix $\beta>1$ and let $\rho(z)=e^{-Dz^2/2}$. If $P_\beta'(0)=0$, then
\begin{equation}\label{eq:quadratic-limit}
\lim_{h\to\infty}\frac{F_\beta(h)}{A_h^2}
=-\frac1{P_\beta(0)}\int_0^\infty\rho(z)P_\beta(z)Q_\beta(P_\beta(z),P_\beta'(z),z)\dd z.
\end{equation}
\end{lemma}

\begin{proof}
Write $P=P_\beta$ and $b=z_h^{\mathrm{in}}$. Since $P'(0)=0$,
$P(0)\ne0$ and \eqref{eq:Wronskian-derivative} gives
\[
 P(0)F_\beta(h)=W_h(b)-\int_0^b\rho P R_h\dd z .
\]
The entry term is $o(A_h^2)$ by \eqref{eq:entry-W}.
On each fixed compact interval, \eqref{eq:main-asymptotic}
and \eqref{eq:cubic-remainder} give
$R_h/A_h^2\to Q_\beta(P,P',z)$ uniformly. Extend the integrand
by zero beyond $b$. By \eqref{eq:compact-R} and \eqref{eq:strip-R},
\[
 |\rho P R_h/A_h^2|\le C\rho(z)(1+z)^{3N+2}.
\]
As $b\to\infty$, dominated convergence proves the claim.
\end{proof}

We now evaluate the integral in \eqref{eq:quadratic-limit} for an odd integer $\beta\geq3$. Then $N=\beta+1$ is even and $P_\beta(z)=H_N(\sqrt D\,z)$. Define
\[
K_N=\frac{(N!)^3}{[(N/2)!]^3}
\]
and
\begin{equation}\label{eq:Ckn}
C_{k,n}(\beta)=\frac{(\beta+1)(\beta-1)}{4\beta}
\left[\frac12\left(k+\frac{\beta(9\beta^2+14\beta-7)}{(\beta-1)(\beta+3)}\right)-n\right].
\end{equation}
Let $X$ be a standard normal random variable. For integers $a,b,c\geq0$, set
$T_{a,b,c}=\mathbb E[H_a(X)H_b(X)H_c(X)]$. We multiply the three generating functions and take expectations to obtain
\[
 \sum_{a,b,c\geq0}\frac{T_{a,b,c}}{a!\,b!\,c!}u^av^bw^c
 =e^{uv+vw+wu}.
\]
Set $j=(a+b+c)/2$. To obtain $u^av^bw^c$ on the right, the exponents of $uv$, $vw$, and $wu$ must be $j-c$, $j-a$, and $j-b$, respectively. Thus
\[
 T_{a,b,c}=\frac{a!\,b!\,c!}{(j-a)!(j-b)!(j-c)!}
\]
if all three arguments of the factorials in the denominator are nonnegative integers. Otherwise $T_{a,b,c}=0$. In particular, $T_{N,N,N}=K_N$ and
\begin{align*}
 \frac{T_{N,N-1,N-1}}{K_N}&=\frac1{2N},&
 \frac{T_{N,N,N-2}}{K_N}&=\frac N{2(N-1)(N+2)},\\
 \frac{T_{N,N-2,N-2}}{K_N}&=\frac{N-2}{4N(N-1)^2}.
\end{align*}
Denote these ratios, in order, by $r_1,r_2,r_3$. Put $U=H_N$ and
$w=xU'=N(U+(N-1)H_{N-2})$. In the Gaussian inner product of Section~6,
$U'=NH_{N-1}$ and the preceding ratios give
\begin{align*}
 \ip{U}{(U')^2}/K_N &= N^2r_1=N/2,\\
 \ip{U}{Uw}/K_N &= N[1+(N-1)r_2]=\frac{N(3N+4)}{2(N+2)},\\
 \ip{U}{w^2}/K_N &= N^2[1+2(N-1)r_2+(N-1)^2r_3]\\
 &=\frac{N(9N^2+8N-4)}{4(N+2)}.
\end{align*}
Set $x=\sqrt D\,z$. Then $P_\beta'(z)=\sqrt D\,H_N'(x)$ and $zP_\beta'(z)=xH_N'(x)$. Each of the four terms in \eqref{eq:quadratic-limit} is even. For any even polynomial $f$ we have
\[
 D\int_0^\infty \rho(z)P_\beta(z) f(\sqrt D\,z)\dd z
 =\sqrt{\frac{\pi D}{2}}\,\ip{U}{f}.
\]
After factoring out $\sqrt{\pi D/2}\,K_N$, the terms in \eqref{eq:Qbeta} give
\begin{align*}
 &-\frac{N(k+s-3)}2-\frac{DN(\beta-1)}4\\
 &\qquad+\frac{(k+s-2)N(3N+4)}{2(N+2)}
       -\frac{(s-1)N(9N^2+8N-4)}{8(N+2)}\\
 &=\frac{\beta+1}{8\beta(\beta+3)}
 \big[(k-2n)(\beta-1)(\beta+3)+\beta(9\beta^2+14\beta-7)\big]\\
 &=C_{k,n}(\beta),
\end{align*}
where $s=k/\beta$, $D=(n-k)/\beta$, and $N=\beta+1$.
Only the $p^2$ term contributes a further factor of $D$, since
$zP_\beta'=xU'$. Thus
\begin{equation}\label{eq:projection}
\int_0^\infty e^{-Dz^2/2}P_\beta Q_\beta(P_\beta,P_\beta',z)\dd z
=\sqrt{\frac{\pi D}{2}}K_N C_{k,n}(\beta).
\end{equation}
Lemma~\ref{lem:quadratic} now gives
\begin{equation}\label{eq:shooting-quadratic}
\lim_{h\to\infty}\frac{F_\beta(h)}{A_h^2}
=-\frac{K_N}{P_\beta(0)}\sqrt{\frac{\pi D}{2}}C_{k,n}(\beta).
\end{equation}

\begin{proof}[Proof of Theorem~\ref{thm:main}(2)]
Let $\beta_0=2m+1$. The prefactor in \eqref{eq:Ckn} is positive,
so \eqref{eq:dimension-condition} is equivalent to
$C_{k,n}(\beta_0)>0$. By \eqref{eq:shooting-quadratic},
$F_{\beta_0}(h)P_{\beta_0}(0)<0$ for all sufficiently large $h$.
Since $P_{\beta_0}'$ has $m$ positive zeros, Lemma~\ref{lem:largezeros}(2)
gives $m+1$ turns at all such heights.

Choose $a>R_{k/\beta_0}$ as in Lemma~\ref{lem:sphere}, and $H>a$
large enough for the preceding sign and count to hold throughout
$[H,\infty)$. Neither $a$ nor $H$ is a closing height. By
Proposition~\ref{prop:extension}, Lemma~\ref{lem:lsc} and continuity
of the spherical radius, some $\varepsilon\in(0,1)$ satisfies
\[
 R_{k/\beta}<a,\qquad F_\beta(a)F_\beta(H)\ne0,\qquad
 \mathcal N_\beta(a)=1,\quad\mathcal N_\beta(H)=m+1
\]
for every $\beta\in(\beta_0-\varepsilon,\beta_0]$. For each such
$\beta$, Lemma~\ref{lem:shoot} gives $m$ distinct closing heights
$h_j\in(a,H)$ with $\mathcal N_\beta(h_j)=j$, $1\le j\le m$.

Now fix $\beta\in(\beta_0-\varepsilon,\beta_0)$. Since $2m<\beta<2m+1$,
$P_\beta'(0)\ne0$ and $\ceil{(\beta-1)/2}=m$. By
Lemma~\ref{lem:largezeros}(1) there exists $L=L(\beta)>H$ with
$F_\beta(L)\ne0$ and $\mathcal N_\beta(L)=m$. Set
\[
 h_*=\min\{h\in[H,L]:\mathcal N_\beta(h)\le m\}.
\]
The set is nonempty and closed by Lemma~\ref{lem:lsc}. Local constancy
at the endpoints gives $H<h_*<L$. Immediately to its left the count
is at least $m+1$, so the same lemma forces $F_\beta(h_*)=0$ and
$\mathcal N_\beta(h_*)=m$. In fact $h_*\to\infty$ as
$\beta\uparrow\beta_0$, since on each compact interval $[H,R]$,
$F_{\beta_0}$ is bounded away from zero and $F_\beta\to F_{\beta_0}$
uniformly. No uniform choice of $L$ is required.

For $\beta$ in this left neighborhood, the closing heights $h_m$
and $h_*$ both give $m$ necks. Indeed, as in Lemma~\ref{lem:shoot},
the $2m+1$ simple critical points of the reflected radius alternate
between maxima and minima, starting with a maximum. The two heights
satisfy $h_m<H<h_*$. All selected heights exceed the spherical
radius and are distinct. Lemmas~\ref{lem:closed} and~\ref{lem:height}
therefore give the asserted multiplicities, which are preserved by
the common dilation by $B^{1/(k+s)}$.
\end{proof}

\medskip\noindent\textbf{The critical dimension.}
For $\beta=3$, \eqref{eq:shooting-quadratic} reduces to
\begin{equation}\label{eq:beta3}
\lim_{h\to\infty}\frac{F_3(h)}{A_h^2}
=-96\sqrt{2\pi\left(\frac{n-k}{3}\right)}(k+29-2n).
\end{equation}
The quadratic term determines the large-height count on either side
of the dimension threshold. At equality we need one more term.

\medskip\noindent\emph{Claim.} For $\beta=2m+1$, $m\ge1$ an integer,
put
\[
 \Theta_m=\frac{\beta(9\beta^2+14\beta-7)}{(\beta-1)(\beta+3)}
 =18m+5+\frac{14m+4}{m(m+2)}.
\]
For all sufficiently large $h$,
\[
 \mathcal N_\beta(h)=m+\ind_{\{2n-k<\Theta_m\}} .
\]

\begin{proof}
If $2n-k\ne\Theta_m$, then for all sufficiently large $h$ the sign of
$P_\beta(0)F_\beta(h)$ is that of $2n-k-\Theta_m$ by
\eqref{eq:shooting-quadratic}. Thus
Lemma~\ref{lem:largezeros}(2) proves the claim. If $2n-k=\Theta_m$,
then $m$ divides $4$. Since $\Theta_4=159/2$, the only possibilities are
\[
 (\beta,2n-k)=(3,29)\quad\text{or}\quad(5,45).
\]
In both cases $k$ is odd and $1\le k<2n-k$.

\smallskip\noindent\emph{The second-order profile.}
Write $x=\sqrt D\,z$, $U=H_N$ and $P(z)=U(x)$. For $v=v(x)$
put $w=xv'$. With $M=k+s$ and $\ell=(k+2-s)/2$, let $q[v]$ and
$c[v]$ be the coefficients of $\lambda^2$ and $\lambda^3$ in
\[
 \frac1s\left[\frac{1+D\lambda^2(v')^2}{1+\lambda v}
 -(1+\lambda v)^{k-1}(1+\lambda(v-w))^s
 (1+D\lambda^2(v')^2)^\ell\right].
\]
These are the quadratic and cubic terms of $R_h/D$ in the scaled
variables by \eqref{eq:y-equation}. Expanding gives
\[
 q[v]=-\frac{N(M-3)}2v^2-\frac{D(\beta-1)}2(v')^2
       +(M-2)vw-\frac{s-1}2 w^2,
\]
\[
\begin{aligned}
 c[v]={}&-\frac{N(M^2-6M+11)}6v^3
 +\frac{(M-2)(M-3)}2v^2w
 -\frac{(s-1)(M-3)}2vw^2\\
 &+\frac{(s-1)(s-2)}6 w^3
 +D(v')^2\left[\ell w-
 \left(N+\frac{(\beta-1)(M-1)}2\right)v\right].
\end{aligned}
\]
Since $Dq[U]=Q_\beta(P,P',z)$, \eqref{eq:projection}
and parity give $\ip{U}{q[U]}=0$. As
$(\partial_{xx}-x\partial_x+N)H_j=(N-j)H_j$, the even polynomial
\[
 S=\sum_{\substack{0\le j\le2N\\j\ne N}}
 \frac{\ip{H_j}{q[U]}}{(N-j)j!}\,H_j
\]
solves $(\partial_{xx}-x\partial_x+N)S=q[U]$.

Set $E_h(x)=e_h(z)/A_h^2$ with $e_h$ as in Theorem~\ref{thm:asym}.
On fixed compact intervals,
\[
 (\partial_{xx}-x\partial_x+N)(E_h-S)
 =R_h/(DA_h^2)-q[U]\longrightarrow0
\]
uniformly. Also $E_h'(0)=F_\beta(h)/(\sqrt D A_h^2)\to0$ by
\eqref{eq:shooting-quadratic}. Subtracting $(E_h-S)(0)U/U(0)$
from $E_h-S$ gives zero initial value and vanishing initial slope
in the limit. Continuous dependence and $E_h(x_0)=0$ at
$x_0=\sqrt D\,Z_0$, where $U(x_0)>0$, therefore give
\[
 E_h\longrightarrow S-\frac{S(x_0)}{U(x_0)}U\qquad\text{in }C^2_{\rm loc}.
\]

\smallskip\noindent\emph{The cubic projection.}
Write $q'_U[v]=q[U+v]-q[U]-q[v]$.
On each compact interval $[0,T]$, Taylor expansion gives
\[
\begin{aligned}
 \frac{R_h-DA_h^2q[U]}{DA_h^3}
 &=c[U]+q'_U[E_h]+O_T(|A_h|)\\
 &\longrightarrow c[U]+q'_U[S]-2\frac{S(x_0)}{U(x_0)}q[U].
\end{aligned}
\]
The term involving $x_0$ is orthogonal to $U$. To justify integration
up to $b=z_h^{\mathrm{in}}$, subtract $DA_h^2q[U]$ in the Wronskian
identity and use its vanishing projection on the half-line. This gives
\[
 \frac{P(0)F_\beta(h)}{A_h^3}=\frac{W_h(b)}{A_h^3}
 -\int_0^b\rho P\,\frac{R_h-DA_h^2q[U]}{A_h^3}\dd z
 +\frac D{A_h}\int_b^\infty\rho P q[U]\dd z .
\]
The first term tends to zero by \eqref{eq:entry-W}. Since $Pq[U]$
has degree at most $3N$, the last term is
$O(\rho(b)b^{3N-1}/|A_h|)=o(1)$ by \eqref{eq:amplitude-bound}.

Combining \eqref{eq:main-asymptotic} on $[0,Z_0]$ with
\eqref{eq:strip-growth} and \eqref{eq:strip-error} on $[Z_0,b]$ gives, for $0\le z\le b$,
\[
 |y_h|+(1+z)|p_h|\le C|A_h|(1+z)^{N+1},\qquad
 |e_h|+(1+z)|e_h'|\le CA_h^2(1+z)^{2N+2}.
\]
The difference of the quadratic terms is bilinear in the difference
and the sum of the triples $(y_h,p_h,zp_h)$ and $A_h(P,P',zP')$.
The product is bounded by $C|A_h|^3(1+z)^{(2N+2)+(N+1)}$, as is the
cubic remainder in \eqref{eq:cubic-remainder}. Since $P$ has degree $N$, we obtain
\[
 \rho |P|\frac{|R_h-DA_h^2q[U]|}{|A_h|^3}
 \le C\rho(z)(1+z)^{4N+3}.
\]
Extending the integrand by zero beyond $b$, we obtain by dominated
convergence and parity
\[
 \lim_{h\to\infty}\frac{P(0)F_\beta(h)}{A_h^3}
 =-\sqrt{\frac{\pi D}{2}}\,J_\beta,\qquad
 J_\beta=\ip{U}{c[U]+q'_U[S]} .
\]

\smallskip\noindent\emph{Sign of the cubic term.}
Writing $S=\sum_{j=0}^N s_jH_{2j}$, we determine $s_j$ by
$\sum_j(N-2j)s_jH_{2j}=q[U]$ and $s_{N/2}=0$.
The coefficients $(s_0,\ldots,s_N)$ are
\[
\begin{aligned}
 \beta=3:\quad&(-44-8k,\,-120-24k,\,0,\,-(64+4k)/3,\,-3/2),\\
 \beta=5:\quad&(-2880-216k,\,-10800-1080k,\,-11700-1080k,\,0,\\
 &\hspace{30mm}-990-45k,\,-84-9k/5,\,-5/2).
\end{aligned}
\]
For a polynomial $f$ of degree at most $3N$, Gaussian integration
by parts $N$ times gives
\[
 \ip{U}{f}=\ip{1}{f^{(N)}}
 =\sum_{j=0}^N\frac{(N+2j)!}{2^j j!}[x^{N+2j}]f .
\]
Both $c[U]$ and $q'_U[S]$ have degree at most $3N$ in $x$ and
at most two in $k$. Applying the formula to each gives
\[
\begin{array}{c|r|r|r}
 \beta & d_\beta & \ip{U}{c[U]}/d_\beta & \ip{U}{q'_U[S]}/d_\beta\\ \hline
 3 &384&23919-872k-56k^2&-7131+1112k+44k^2\\
 5 &311040&6226570-115531k-6204k^2&-2112520+136741k+5064k^2
\end{array}
\]
Adding the two contributions and using $k<2n-k$ gives
\[
\begin{aligned}
 J_3&=4608\big[1138+(29-k)(k+9)\big]>0,\\
 J_5&=9331200\big[92000+(45-k)(38k+1003)\big]>0.
\end{aligned}
\]
Since $A_h<0$, we have $P(0)F_\beta(h)>0$ for all sufficiently large
$h$. Thus the slope at the equator has the same sign as the slope
at the fixed small height $a$ in the proof of Lemma~\ref{lem:largezeros}.
There is no extra turn near the equator, so the count is $m$.
\end{proof}

At equality the argument of Section~\ref{sec:counts} therefore gives only the
lower bound $m-1$, which is zero for $\beta=3$ and one for $\beta=5$.
For the classical flow $\alpha=1$, these cases correspond to
$(n,k)=(16,3)$ and $(25,5)$, respectively. Additional closing heights
at finite $h$ remain possible.

\needspace{18\baselineskip}
\subsection{Direct shooting for the \texorpdfstring{$H^2$-flow and the $\sigma_2$-flow}{two flows of homogeneity two}}\label{sec:low}
Fix $k\in\{1,2\}$, $n=k+1$, and $\alpha=2/k$, so that $B=1$ and $\beta=2$.
We write $F^{(k)}(h)=r_h'(0)$, where the superscript labels the flow. Since $P_2'(z)=3(z^2/2-1)/\sqrt2$, Lemmas~\ref{lem:sphere}
and~\ref{lem:largezeros} give $\mathcal N(h)=1$ both just above $R_s$ and for large $h$.
We will prove the following counts and signs at three intermediate heights.
\begin{equation}\label{eq:direct-goal}
 \begin{gathered}
 \mathcal N(4)=\mathcal N(8)=1,\qquad \mathcal N(6)=2,\\
 F^{(k)}(4)>0,\qquad F^{(k)}(6)<0,\qquad F^{(k)}(8)>0 .
 \end{gathered}
\end{equation}

\begin{proof}[Proof of Theorem~\ref{thm:low} assuming \eqref{eq:direct-goal}]
\emph{Existence.}
We first use only the bound $\mathcal N(6)\ge2$.
Since $R_s=(k+1)^{2/(3k)}<4$, Lemma~\ref{lem:lsc} gives an open
component $(h_-,h_+)$ of $\{h>R_s:\mathcal N(h)\ge2\}$ containing $6$.
The counts near $R_s$ and at large heights give $R_s<h_-<6<h_+<\infty$.
Both endpoints lie outside the open set, so the count there is at most one.
The jump formula in Lemma~\ref{lem:lsc} forces
\[
 F^{(k)}(h_\pm)=0,\qquad \mathcal N(h_\pm)=1.
\]
By Lemma~\ref{lem:closed} and its proof, reflection gives two
real-analytic solutions. Since the distances $2h_-$ and $2h_+$ between
the poles differ, the solutions are noncongruent by Lemma~\ref{lem:height}. All interior critical
points are nondegenerate by Lemma~\ref{lem:finite}. The unique turn
of the upper cap is a local maximum, as is its reflection. Thus the
equator is the only neck.

\emph{Location.}
At $4$ and $8$ the count is one and the slopes are nonzero. By
Lemma~\ref{lem:lsc} the count remains one near both heights, so
$4<h_-<6<h_+<8$. Since $B=1$, no rescaling is needed.
\end{proof}

To prove \eqref{eq:direct-goal} we follow each cap downward from its pole.
For $h=4,6$ we control the rotational curvature up to the first
crossing of $r=1$. For $h=8$ we switch earlier to the ratio
$Q=(r-1)/p$, the axial distance from the point of tangency to the
intersection of the tangent line with the cylinder.
For $h=6$, a weighted Wronskian determines the sign of the equatorial slope (Proposition~\ref{prop:two6}).
For $h=4,8$, we rule out a second turn by bounding the distance it would require (Proposition~\ref{prop:one48}).
All terminating decimals here and in Appendix~\ref{app:checks} are exact
rational numbers. The appendix collects the endpoint calculations for
the barriers, the energy bounds and the distances between turns.

\begin{lemma}\label{lem:cap6}
For $h=4$ and $h=6$, the cap reaches $r=1$ while $p<0$.

The height $Z$ of the first crossing and the slope there satisfy the following bounds.
\[
\begin{array}{cc|cc@{\qquad}cc|cc}
 h & k & Z & -p(Z)& h & k & Z & -p(Z)\\ \hline
 4&1&(3.28,3.375)&<0.554&6&1&(4.75,5.05)&<0.225\\
 4&2&(2.98,3.25)&<0.381&6&2&(4.05,4.35)&<0.06
\end{array}
\]
\end{lemma}
\begin{proof}
We bound the rotational curvature between two barriers and integrate
the resulting bounds on the height derivative.
On the initial arc where $p<0$, set $y=r^2$ and write $b=q/r$,
where $q=(1+p^2)^{-1/2}$.
In this construction, primes denote differentiation with respect to $y$.
With $g(b)=b/\sqrt{1-yb^2}$, system \eqref{eq:delta} becomes
\[
 z'=-g(b)/2,\qquad
 2kyb'+(k+1)b=b^{1-k}(yb+z\sqrt{1-yb^2})^{k/2}.
\]
For any height $h$, the initial data are
\[
 b_0:=b(0)=\sqrt h/(k+1)^{1/k},\qquad b'(0)=\frac{(k+1)b_0^2(1-hb_0)}{4h(k+3)} .
\]

For a positive trial curvature $B=B(y)$ with $yB^2<1$, set
\[
 T=1-yB^2,\qquad M=
 \begin{cases}(2yB'+2B)^2-yB,&k=1,\\ B(4yB'+3B-y),&k=2,\end{cases}
 \qquad \zeta=M/\sqrt T.
\]
The curvature equation holds with $B,\zeta$ in place of $b,z$,
provided that $B+yB'>0$ when $k=1$. For fixed $y$ and $b$, its right-hand
side is strictly increasing in $z$ wherever the support function is positive.
For two barriers $B_-\le B_+$, set $D=B_+-B_-$ and write $R=T(2M'+B)-T'M$
for each barrier. If $B_\pm(0)=b_0$ and $B_-'(0)<b'(0)<B_+'(0)$,
it suffices to verify
\[
 0<T_+\le T_-<4T_+,\qquad R_+>D,\qquad R_-<-3D .
\]
For $\rho=\sqrt{T_-/T_+}\in[1,2)$,
\[
 T_-^{3/2}(g(B_+)-g(B_-))
 =D\rho^2\,\frac{B_++B_-}{\rho B_++B_-}
 \le \frac{2D\rho^2}{\rho+1}\le3D,
\]
and $T_+^{3/2}(g(B_+)-g(B_-))\le D$ by the mean value theorem.
Since $2\zeta'+g(B)=R/T^{3/2}$, we obtain
\[
 \zeta_+' > -g(B_-)/2,\qquad \zeta_-' < -g(B_+)/2 .
\]
The initial slopes give $B_-<b<B_+$ for small $y>0$.
Since $\zeta_\pm(0)=h$, integration gives $\zeta_-<z<\zeta_+$
as long as the curvature lies between the barriers, including at a first contact.
At an upper contact, $z<\zeta_+$ would imply $b'<B_+'$.
At a lower contact, $z>\zeta_-$ would imply $b'>B_-'$.
Each inequality contradicts first contact. The comparison therefore
extends to $y=1$, since $T_+>0$ and the integral bounds below keep $z$ positive.

At the first crossing, let $\chi_Z$ be the angle between the outward
normal $\nu$ and the unit cylinder normal $(\omega,0)$. This is also
the acute angle between the meridian and the axis of rotation.
Since $r(Z)=1$, we have
\[
 \cos\chi_Z=q(Z)=b(1)>B_-(1),\qquad
 0<-p(Z)=\tan\chi_Z<\frac{\sqrt{T_-(1)}}{B_-(1)} .
\]

\needspace{10\baselineskip}
\emph{Height four.}
Take $B_\pm=b_0-a_\pm y$ with $b_0=2/(k+1)^{1/k}$ and
\[
 (a_-,a_+)=
 \begin{cases}
 (1/8,93/1000),&k=1,\\
 (11/50,9/50),&k=2 .
 \end{cases}
\]
The initial slopes straddle $b'(0)$. For either choice $a=a_\pm$, we have $b_0>5a$,
so $B>4ay$ and
\[
 T'=-B(B-2ay)<-B^2/2,\qquad T''=2a(2b_0-3ay)>0 .
\]
Since $T_--T_+=(a_--a_+)y^2(B_++B_-)$ increases, the endpoint
bounds $0<T_+(1)<T_-(1)<4T_+(1)$ suffice on the whole interval.

We use linear interpolation to prove that $P_-=-R_--3D$ and
$P_+=R_+-D$ are positive. Set
\[
 S=M+yB=
 \begin{cases}
 4(B-ay)^2,& k=1,\\
 B(3B-4ay),& k=2 .
 \end{cases}
 \qquad R=2TS'-T'S-(B-2ay).
\]
Then $S''=2e_ka^2$ with $e_1=16$ and $e_2=7$. Since
$S\le(5-k)B^2$ and $T'''=-6a^2$, we obtain
\[
 R''=3T'S''-T'''S=6a^2(S+e_kT')<0 .
\]
Thus $P_-$ is convex and $P_+$ is concave. Substitution in $R$ and
$R'=2TS''+T'S'-T''S+3a$ gives
\[
 P_-(1)>0>P_-'(1),\qquad P_+(1)>P_+(0)>0 .
\]
Appendix~\ref{app:cap} gives the endpoint comparisons.
The tangent at $1$ and the chord on $[0,1]$ now give
\[
 P_-(y)\ge P_-(1)+(y-1)P_-'(1)>0,\qquad
 P_+(y)\ge (1-y)P_+(0)+yP_+(1)>0 .
\]

To estimate the height, use the chord of $T_-$ and the tangent to $T_+$ at $1$,
\[
 U_-(y)=(1-y)T_-(0)+yT_-(1),\qquad
 U_+(y)=T_+(1)+(y-1)T_+'(1).
\]
For affine functions $B$ and $U$ with $U>0$, put $x_i=\sqrt{U(i)}$. Direct integration gives
\[
 \mathcal I(B,U):=\frac12\int_0^1\frac{B(y)}{\sqrt{U(y)}}\dd y
 =\frac{(x_0+2x_1)B(0)+(2x_0+x_1)B(1)}{3(x_0+x_1)^2}.
\]
By convexity, $T_-\le U_-$ and $T_+\ge U_+$, so
\[
 \mathcal I(B_-,U_-)<4-Z<\mathcal I(B_+,U_+).
\]
Here $U_-(0)=1$, $U_+(0)=1-2a_+B_+(1)$, and
$U_\pm(1)=1-B_\pm(1)^2$. Evaluating the endpoint expressions gives
\[
\begin{array}{c|ccc}
 k&\mathcal I(B_-,U_-)&\mathcal I(B_+,U_+)&\sqrt{T_-(1)}/B_-(1)\\ \hline
 1&>5/8&<18/25&<0.554\\
 2&>3/4&<51/50&<0.381
\end{array}
\]
The rational bounds in Appendix~\ref{app:cap} thus give the stated
estimates for $Z$ and $-p(Z)$.

\needspace{9\baselineskip}
\emph{A derivative test.}
For $(h,k)=(6,1)$ and for both flows at $h=8$ in Lemma~\ref{lem:cap8},
we use barriers of the form
\[
 Y=ct-dt^2,\qquad B(Y(t))=B(0)-at,\qquad
 0\le t\le1,\quad c>2d>0,\quad a>0 .
\]
Dots denote differentiation with respect to $t$. Set $K=\dot Y$ and $m=5-k$.
For constants $\lambda_\pm$ specified below for each pair of barriers, define
\[
 P_\pm=K_\pm^m\big(\pm R_\pm(Y_\pm)-\lambda_\pm t\big),
 \qquad V_\pm=P_\pm/K_\pm^2 .
\]
For each sign, suppress the subscript and evaluate $B,T,M$ and their
$y$-derivatives at $y=Y(t)$. Put $x=K/K(0)=1-2dt/c$, $X=x(1)$,
and $s_1=B(Y(1))/B(0)$. Completing the square gives
\[
 Y=A(1-x^2),\quad B=\gamma(x+\mu),\quad A=\frac{c^2}{4d},\quad
 \gamma=\frac{ac}{2d},\quad \mu=\frac{B(0)}{\gamma}-1=\frac{s_1-X}{1-s_1}.
\]
With $\nu=A\gamma^2$ and $\sigma=1-s_1=a/B(0)$, we have $T=1-\nu(1-x^2)(x+\mu)^2$ and
\[
 \frac{T_x}{2AxB}=B+2YB'=B(0)E,\qquad
 E(t):=\frac{2x^2+\mu x-1}{x(1+\mu)}=1-\sigma t(2+1/x).
\]
Since $\dot E=-\sigma(2+x^{-2})<0$, the condition $E(1)>0$ implies
$T'<0$ throughout and also gives $B+yB'>0$. Write
\[
 S=\frac{M+YB}{\gamma^2}=
 \begin{cases}
  (3x+2\mu-1/x)^2,& k=1,\\
  (x+\mu)(5x+3\mu-2/x),& k=2 .
 \end{cases}
\]
Since $KR=\gamma^2(2T\dot S-\dot T S)-KB(0)E$ and $Y_x=-2Ax$,
\[
 \pm V_\pm=\frac{\gamma^2 c^{m-2}}{A}\,W(x)+\Pi_\pm(t),\qquad
 W(x)=\frac{x^{m-3}}2(T_x S-2T S_x),
\]
where $\Pi_\pm=-K^{m-2}(B(0)E\pm\lambda_\pm t)$ is a polynomial
of degree less than $m$ because $K/x=c$.

Only the terms of $W$ in $x^{-2},x^{-1},x^m,x^{m+1}$ survive $m$
differentiations. For the four barriers with $k=1$ and for the intercept
range used at height eight with $k=2$, the endpoint ratios $X,s_1$ give
$E(1)>0$ and $(-1)^m\mathrm d^m W/\mathrm d x^m>0$
(Appendix~\ref{app:cap}). Since $x$ decreases affinely with $t$, we obtain
\begin{equation*}
 \frac{\mathrm d^m V_-}{\mathrm d t^m}<0<
 \frac{\mathrm d^m V_+}{\mathrm d t^m},\qquad m=5-k .
 \tag{7.17a}\label{eq:cap-derivative}
\end{equation*}

For $k=1$, we also construct rational lower bounds for $V_\pm$.
Take $B(0)=b_0$ and $\lambda_\pm=\delta_B+b_0e_\pm$ with
$c,d,\sigma,\delta_B,e_\pm$ rational. As $x\ge X>1/2$, we have $E>1-4\sigma$.
If $4\sigma+|e_\pm|\le1$, then $E>|e_\pm|$ in
$\Pi_\pm=-K^2\big(\pm\delta_B t+b_0(E\pm e_\pm t)\big)$.
Since $b_0^2=h/4$, we need only replace $b_0$ in this cubic.
For rational numbers $b_{0,-}<b_0<b_{0,+}$, set
\[
 F_\pm=V_\pm\mp K_\pm^2(b_{0,\pm}-b_0)(E_\pm\pm e_\pm t),
\]
where each $E_\pm$ uses the parameters of the corresponding barrier.
Then $F_\pm\le V_\pm$, and the fourth derivatives with respect to $t$ are unchanged.

\emph{Height six, $k=1$.}
For $0\le t\le1$, take
\[
 Y=t+\tfrac15 t(1-t),\qquad B_\pm(Y)=b_0(1-a_\pm t),\qquad
 (a_-,a_+)=(\tfrac15,\tfrac{19}{100}).
\]
Here $b_0=\sqrt{3/2}$, and the initial slopes straddle $b'(0)$.
In the derivative test, $a=b_0a_\pm$, so $\sigma=a_\pm$.
Both $T_\pm$ decrease, and $T_+(1)=1-b_0^2(1-a_+)^2>b_0/100$.
Since $yB_\pm\le\sqrt y\le1$, we have
\[
T_--T_+=yD(B_++B_-)\le2D\le b_0/50<2T_+.
\]
Since $D=b_0t/100$, take $\delta_B=0$ and $(e_-,e_+)=(3,1)/100$.
Let $H_-$ and $H_+$ be the cubic Hermite interpolants of $V_-$ and $V_+$
at $0,1$ with multiplicities $(3,1)$ and $(2,2)$, respectively.
By \eqref{eq:cap-derivative} and the signs of the remainder factors
$t^3(t-1)$ and $t^2(t-1)^2$, we have $V_\pm\ge H_\pm$.

For $w=1-t$ and $V=V_\pm$,
\[
 \begin{aligned}
 H_\pm(t)&=w^3V(0)+tw^2\big(3V(0)+\dot V(0)\big)+t^2w C_\pm+t^3V(1),\\
 C_-&=3V_-(0)+2\dot V_-(0)+\tfrac12\ddot V_-(0),\qquad
 C_+=3V_+(1)-\dot V_+(1).
 \end{aligned}
\]
Since $V_\pm-F_\pm$ are nonnegative cubics, the interpolants of $F_\pm$
are bounded above by $H_\pm$. Choose
\[
 b_{0,-}=K(0)=b_0B_-(1)<b_0<b_0/B_-(1)=1/K(1)=b_{0,+}.
\]
The interpolants of $F_\pm$ have positive coefficients in the basis
$(w^3,tw^2,t^2w,t^3)$ by Appendix~\ref{app:cap}. Hence $P_\pm>0$.

\emph{Height six, $k=2$.}
Here we bound the square of the curvature. With
$u=B^2$ and $S=3u+2yu'$, we have $M=S-yB$. The terms containing
$-yB$ combine with $TB$ to give $T'/B$, so
\[
 \begin{aligned}
 R&=2TS'-T'S+T'/B\\
  &=10u'+4yTu''+(u-yu')(3u-2yu')-(u+yu')/B .
 \end{aligned}
\]
Take $B_\pm=\sqrt{N_\pm/L}$, where
\[
 L=1-\frac{73}{200}y,\quad
 N_-=2-\frac{1789}{1000}y+\frac{1687}{4000}y^2,\quad
 N_+=2-\frac{447}{250}y+\frac{21111}{50000}y^2 .
\]
The initial derivatives $(B_\pm^2)'(0)=N_\pm'(0)-2L'(0)$ straddle
$(b^2)'(0)=(\sqrt2-12)/10$. For either numerator, put
\[
 A=L-yN,\quad C=LN'-L'N,\quad E=LC'-2L'C,\quad G=LN+yC.
\]
Thus $T=A/L$, $u'=C/L^2$, $u''=E/L^3$ and $T'=-G/L^2$.
Here $C<0<G$ since $C'=LN''>0$, $G'=L(2N'+yN'')<0$,
and $C(1)<0<G(1)$. Thus both $B_\pm$ and $T_\pm$ decrease, while
$T_--T_+=y(N_+-N_-)/L$ increases. At $y=1$ we have
$0<T_+(1)<T_-(1)<3T_+(1)$, so $0<T_+\le T_-<3T_+$ throughout.
Since $B_\pm(1)<1$,
\[
 L^4D=\frac{(N_+-N_-)L^3}{B_++B_-}
 \le W:=\frac{(N_+-N_-)L^3}{B_+^2(1)+B_-^2(1)} .
\]

The identity above gives $L^4R=\mathcal R(L/B)$ with
\[
 \mathcal R(J)=10L^2C+4yAE+(LN-yC)(3LN-2yC)-GLJ .
\]
For affine $J$, this polynomial has degree at most five since $E$ is constant
and $LN-yC$ is at most quadratic.

Since $L/B_+\le L/B_-$ and the coefficient of $J$ is negative,
it suffices to bound $f=L/B_+$ from above and below.
To see that $f$ is concave, set $s=L$, $c=-L'$ and write
\[
 V(s)=c^2 N_+/L=as+d/s-e,\qquad
 (a,d,e)=\big(N_+''/2,c^2N_+(1/c),cN_+'(1/c)\big).
\]
Then $f=c\,s/\sqrt V$. Differentiating with respect to $s$ gives
\[
 \begin{aligned}
 \Psi(s)&:=4V^{5/2}\frac{\mathrm d^2}{\mathrm d s^2}
 \left(\frac{s}{\sqrt V}\right)=3s\left(\frac{\mathrm d V}{\mathrm d s}\right)^2-4aV,\\
 \frac{\mathrm d\Psi}{\mathrm d s}&=(a-d/s^2)(9d/s^2-a).
 \end{aligned}
\]
Since $s\ge L(1)>\sqrt{d/a}$ and $81e^2<196ad$, we obtain
$\Psi(s)\le\Psi(3\sqrt{d/a})=4a(e-14\sqrt{ad}/9)<0$.
Normalize the tangent at zero by setting
\[
 \theta(y)=1+\frac{f'(0)}{f(0)}y
 =1+\left(\frac32L'-\frac14N_+'(0)\right)y=1-\frac{201}{2000}y,\qquad
 \kappa=\frac{L(1)}{\theta(1)} .
\]
Since $L(1)<f(1)\le f(0)\theta(1)$, we have
$1/2<\kappa<f(0)=1/\sqrt2<1/(2\kappa)$. Thus the chord and tangent give
\[
 J_-:=\kappa\theta(y)\le(1-y)f(0)+yf(1)\le f(y)
 \le f(0)+yf'(0)\le\frac{\theta(y)}{2\kappa}=:J_+ .
\]
Since $-GL<0$, it remains to prove
$P_-=-\mathcal R_-(J_-)-3W>0$ and $P_+=\mathcal R_+(J_+)-W>0$.

Set $V_\pm=P_\pm/L^2$ and $y_*=1/c$. For $\deg P\le5$, we have
\[
 \frac{L^6}{24c^4}\left(\frac P{L^2}\right)^{(4)}
 =5P(y_*)-\frac{L}{c}P'(y_*),
\]
since subtracting the tangent at $y_*$ from $P$ leaves $L^2$ times
a polynomial of degree at most three.

The endpoint data $P_\pm(y_*),P_\pm'(y_*)$ in Appendix~\ref{app:cap}
and $L\ge L(1)$ now give
$\mathrm d^4V_-/\mathrm d y^4<0<\mathrm d^4V_+/\mathrm d y^4$.

Let $\ell_\pm$ be the tangents to $V_\pm$ at $y=\eta_\pm$,
where $(\eta_-,\eta_+)=(1/3,11/12)$.
The same appendix gives
\[
 0<\ell_-(i)<V_-(i)\quad(i=0,1),\qquad
 0<\ell_+(1)<\ell_+(0)<V_+(0),\qquad V_+'(0)>0 .
\]
Let $H_\pm$ be the cubic Hermite interpolants of $V_\pm$ at the nodes
$(\eta_-,\eta_-,0,1)$ and $(\eta_+,\eta_+,0,0)$, respectively.
The remainder factors $y(y-1)(y-\eta_-)^2$ and $y^2(y-\eta_+)^2$
have the signs of the respective fourth derivatives away from the nodes,
so $V_\pm\ge H_\pm$.
Write $H_\pm=\ell_\pm+(y-\eta_\pm)^2\Lambda_\pm$ with $\Lambda_\pm$ affine.
The endpoint comparisons give $\Lambda_-(0),\Lambda_-(1),\Lambda_+(0)>0$ and
\[
 \eta_+^2\Lambda_+'=V_+'(0)-\ell_+'+2\eta_+\Lambda_+(0)>0 .
\]
Hence $H_\pm\ge\ell_\pm>0$, proving $P_\pm>0$.

\emph{Height and slope bounds at six.}
In both cases, integration of $2z'=-g(b)$ gives
\[
 I_-<2(6-Z)<I_+,\qquad I_\pm=\int_0^1 g(B_\pm)\dd y .
\]
At the cylinder, the angle bound gives
\[
 0<-p(Z)<\tan\big(\arccos B_-(1)\big)=
 \begin{cases}
 1/(5B_-(1))<9/40,&k=1,\\
 \sqrt{A_-(1)/N_-(1)}<3/50,&k=2 .
 \end{cases}
\]
Indeed, $T_-(1)=1/25$ for $k=1$, while $A_-(1)=9/4000$ and
$N_-(1)>5/8$ for $k=2$.

For $k=1$, we have $b_0=\sqrt{3/2}$. Keeping $y$ as the integration variable, set
\[
 \phi_\pm(y)=b_0^2\big(B_\pm(y)^{-2}-y\big),\qquad
 \frac{I_\pm}{b_0}=\int_0^1\frac{\dd y}{\sqrt{\phi_\pm(y)}} .
\]
Both functions $\phi_\pm$ are strictly convex since
\[
 \phi_\pm'(Y(t))=\frac{5a_\pm}{(3-t)(1-a_\pm t)^3}-\frac32
\]
increases with $t$. For a positive affine function $\ell$, we have
\[
 \int_u^v\frac{\dd y}{\sqrt{\ell(y)}}
 =\frac{2(v-u)}{\sqrt{\ell(u)}+\sqrt{\ell(v)}} .
\]
Using the chord of $\phi_-$ on $[0,1]$ therefore gives
\[
 \frac{I_-}{b_0}>
 \frac{2}{\sqrt{\phi_-(0)}+\sqrt{\phi_-(1)}}=\frac{2}{1+1/4}=\frac85 .
\]
For $j=0,1$, let $\ell_j(y)=\phi_+(j)+(y-j)\phi_+'(j)$ be the tangent
to $\phi_+$ at $j$. Use $\ell_0$ on $[0,1/2]$ and $\ell_1$ on $[1/2,1]$. Since
\[
 \ell_0(1/2)=\frac{49}{120}>\left(\frac58\right)^2,\qquad
 \phi_+(1)>\frac1{42},\qquad -\phi_+'(1)>\frac35 ,
\]
both tangents are positive on their respective halves. Thus
\[
 \frac{I_+}{b_0}<
 \sum_{j=0}^1\frac{1}{\sqrt{\phi_+(j)}+\sqrt{\ell_j(1/2)}}
 <\frac8{13}+\frac{18}{13}=2 ,
\]
where $\phi_+(0)=1$ and $1/\sqrt{42}+\sqrt{1/42+3/10}>13/18$.
This yields the stronger bounds
\[
 \frac{19}{20}<B_-(1)=\frac45 b_0<6-Z<b_0=B_-(0)<\frac54 .
\]

\needspace{10\baselineskip}
For $k=2$, put $w=1-y$. Suppressing the subscripts $\pm$, divide
the numerator and denominator of $g(B)^2=N/A$ by $1+w$ to obtain
\[
 \nu(w)=\frac{N(1-w)}{1+w},\qquad
 \tau(w)=\frac{A(1-w)}{1+w},\qquad
 I=\int_0^1\sqrt{\frac{\nu(w)}{\tau(w)}}\dd w .
\]
Write $\tau(w)=\tau(0)+w\sigma(w)$, with $\sigma(0)=\tau_w(0)$.
This division makes $\nu$ convex and $\sigma$ concave. Indeed, the
remainders after subtracting their affine parts are $N(2)/(1+w)$ and
$-A(2)/(1+w)$, respectively, so
\[
 \nu_{ww}=\frac{2N(2)}{(1+w)^3}>0,\qquad
 \sigma_{ww}=-\frac{2A(2)}{(1+w)^3}<0 .
\]
Use the tangents to $\nu_-,\sigma_-$ at zero and the chords of
$\nu_+,\sigma_+$ on $[0,1]$. With $\eta_\pm=\nu_\pm(0)=N_\pm(1)$ and
$\xi=\nu_-(0)+\nu_{-,w}(0)=-N_-'(1)$, this gives
\[
 \begin{aligned}
 \nu_-(w)&\ge(1-w)\eta_-+w\xi, & \tau_-(w)&\le Q_-(w),\\
 \nu_+(w)&\le(1-w)\eta_++w,    & \tau_+(w)&\ge Q_+(w).
 \end{aligned}
\]
Here $\nu_+(1)=1$. For either sign, $Q(w)=a+bw+cw^2$ with $0<a<b<c$ given by
\[
 a=\tau(0),\qquad b=\sigma(0),\qquad
 c_-=\sigma_{-,w}(0),\qquad c_+=\sigma_+(1)-\sigma_+(0).
\]
We need only the zeroth and first moments of $\dd w/\sqrt Q$.
\[
 \begin{aligned}
 m&=\int_0^1\frac{\dd w}{\sqrt Q}=\frac{\log\Lambda}{\sqrt c},
 &\Lambda&=\frac{2\sqrt{cQ(1)}+2c+b}{2\sqrt{ca}+b},\\
 v(m)&=\int_0^1\frac{w\dd w}{\sqrt Q},
 &v(t)&=\frac{\sqrt{Q(1)}-\sqrt a-bt/2}{c}.
 \end{aligned}
\]
Concavity of the square root gives the lower bound, and the
Cauchy--Schwarz inequality gives the upper bound.
\[
 \begin{aligned}
 I_-&\ge \sqrt{\eta_-}\,m_-+(\sqrt{\xi}-\sqrt{\eta_-})v_-(m_-),\\
 I_+^2&\le m_+\big[\eta_+m_++(1-\eta_+)v_+(m_+)\big].
 \end{aligned}
\]
Each right-hand side increases with its respective $m>0$, since
$-1/2<\mathrm d v/\mathrm d m=-b/(2c)<0$ and $1/2<\eta_\pm<\xi<1$.
For the endpoint comparisons in Appendix~\ref{app:cap}, we use
\[
 4000 Q_-=9+200w+1895w^2,\qquad
 50000 Q_+=39+2744w+22217w^2 .
\]
We have
\[
 \frac{56}{81}<\log 2=2\sum_{j\ge0}\frac{3^{-2j-1}}{2j+1}<\frac{25}{36}.
\]
The first two terms give the lower bound. For the upper bound, use
$2j+1\ge3$ for $j\ge1$. The endpoint bounds give $\Lambda_->16$ and
$\sqrt{c_-}<56/81$, so $m_->4$.
Also, $\Lambda_+<41/2=16\cdot41/32$ and
$41/32=1+1/4+(1/4)^2/2<e^{1/4}$, so
\[
 m_+<\frac{4\log2+1/4}{\sqrt{c_+}}
 <\frac{109}{36\sqrt{c_+}}<\frac{50}{11}.
\]
Using $v_-(4)>1$ and $v_+(50/11)<5/4$ now gives
\[
 \frac{33}{10}<3\sqrt{\eta_-}+\sqrt{\xi}<2(6-Z)
 <\sqrt{\frac{50}{11}\left[\left(\frac{50}{11}-\frac54\right)\eta_++\frac54\right]}
 <\frac{39}{10}.
\]
\end{proof}

\needspace{12\baselineskip}
\medskip

\noindent\textbf{The phase equation.}
Return to the height variable $z$, with $r=r_h(z)$, $p=r'(z)$,
and $S=r-zp$. We use two measures of the displacement from the cylinder,
$\delta=r-1$ and $U=r^2-1$. For $\gamma>1$, put
$J_\gamma(p)=((1+p^2)^\gamma-1)/p^2$ for $p\ne0$ and $J_\gamma(0)=\gamma$.
Convexity gives $\gamma\le J_\gamma(p)\le\gamma(1+p^2)^{\gamma-1}$.
For all three heights, \eqref{eq:ode} takes the exact form
\begin{equation}\label{eq:phase6}
 p'=-a_0\delta+\lambda p,\qquad \lambda=b_1z+c p,
\end{equation}
where the restoring coefficient $a_0=a_0(r)$ and the coefficients
$b_1,c$ are given by
\[
\begin{array}{c|ccc}
 k&a_0&b_1&c\\ \hline \noalign{\vskip 5pt}
 1&\dfrac1r+\dfrac1{1+\sqrt r}&
 \dfrac1{\sqrt r+\sqrt S}&\dfrac1r-\sqrt S\,J_{5/4}(p)\\[6pt]
 2&\dfrac{r+1+1/r}{2}&\dfrac{r(1+p^2)^{3/2}}2&
 \dfrac1{2r}-\dfrac{r^2}2 J_{3/2}(p)
\end{array}
\]
At a turn, $p'=-a_0\delta$, so local maxima lie outside the cylinder
and local minima inside it. Since $U'=2rp$, we also have
\[
 U''=-\widetilde a U+\widetilde\lambda U',\qquad
 \widetilde a=\frac{2ra_0}{r+1},\qquad
 \widetilde\lambda=\lambda+p/r=b_1z+(c+1/r)p .
\]

\begin{lemma}\label{lem:max6}
For $h=4,6$, the first turn is a local maximum at a height $m>m_0$.
The bounds on $r$ and $|p|$ in the following table hold for $0\le z\le m$.
\begin{equation}\label{eq:band6}
\begin{array}{cc|c|cc}
 h&k&m_0&r& |p|\\ \hline
 4&1&2.1&(0.70,1.31)&<0.40\\
 4&2&1.8&(0.78,1.20)&<0.27\\
 6&1&3.7&(0.89,1.10)&<0.13\\
 6&2&3.1&(0.97,1.025)&<0.032
\end{array}
\end{equation}
\end{lemma}
\begin{proof}
Let $Z_-$ and $Z_+$ be the bounds for $Z$ in Lemma~\ref{lem:cap6}.
In each row of \eqref{eq:band6}, write $(r_-,R)$ for the radius
interval and $p_0$ for the slope bound. In downward time $\tau=Z-z$,
the displacement $\delta(\tau)=r(Z-\tau)-1$ satisfies
\[
 \ddot\delta+\lambda\dot\delta+a_0\delta=0,\quad
 \delta(0)=0,\quad \dot\delta(0)=s_Z=-p(Z)=\tan\chi_Z<\tan\chi_*,
 \quad \chi_*=\arccos B_-(1).
\]

\emph{Oscillator comparison.}
On $[1,R]$, $a_0$ decreases for $k=1$ and increases for $k=2$. Set
\[
 A=\min\{a_0(1),a_0(R)\},\qquad L=\ell(s_Z),\qquad
 \ell(t)=
 \begin{cases}
 \displaystyle\frac{m_0}{1+R+m_0t/2}+\frac t4,&k=1,\\[5pt]
 m_0/2,&k=2 .
 \end{cases}
\]
While $z\ge m_0$, $1\le r\le R$ and $0\le t=\dot\delta=-p\le s_Z$,
we have $a_0\ge A$ and $\lambda\ge L$. For $k=1$,
$2\sqrt r\le1+r$, $S=r+zt$ and $-c\ge1/4$ give
\[
 \lambda\ge\frac{z}{1+r+zt/2}+\frac t4\ge\ell(t)\ge\ell(s_Z).
\]
Here $\ell$ decreases up to $\tan\chi_*$ since $1+R+m_0\tan\chi_*/2<\sqrt2\,m_0$.
For $k=2$ use $b_1\ge1/2$ and $c<0$.
Thus $\dot\delta$ decreases until the first turn or until the cap leaves this region. Since $0<L\le\ell(0)<2\sqrt A$, take
\[
 v(\tau)=\tan\chi_Z\,e^{-L\tau/2}\frac{\sin(\omega\tau)}{\omega},
 \qquad \omega=\sqrt{A-L^2/4}.
\]
While $v>0$, $\ddot\delta+L\dot\delta+A\delta\le0$ implies
$\frac{\dd}{\dd\tau}(e^{L\tau}(\dot\delta v-\delta\dot v))\le0$.
Thus $\delta/v$ is nonincreasing, with limit one as $\tau\downarrow0$. The first maximum of $v$ occurs at time $T$ with
\[
 T=\frac{\arccos(L/(2\sqrt A))}{\omega},\qquad
 v(T)=\frac{\tan\chi_Z}{\sqrt A}\,e^{-LT/2}.
\]

\emph{Time and radius of the first turn.}
For $C>-2\sqrt A$ set $x=C/(2\sqrt A)$. Substituting
$t=\sqrt A(1+w)/(1-w)$ gives
\[
 I_A(C):=\int_0^\infty\frac{\dd t}{t^2+Ct+A}
 =\frac2{\sqrt A}\int_0^1\frac{\dd w}{1+x+(1-x)w^2}.
\]
The integrand on the right is convex in $w^2$. Jensen's inequality
and the chord between $0$ and $1$, using $\int_0^1w^2\dd w=1/3$, yield
\[
 \frac3{2+x}\le\sqrt A\,I_A(C)\le\frac{5+x}{3(1+x)}.
\]
Direct integration gives $T=I_A(L)$ and, with $D_C=\sqrt{|4A-C^2|}$,
\[
 I_A(C)=
 \begin{cases}
 2\arccos x/D_C,&-1<x<1,\\
 1/\sqrt A,&x=1,\\
 \log\big((C+D_C)/(C-D_C)\big)/D_C,&x>1 .
 \end{cases}
\]
Put $x_*=\ell(\tan\chi_*)/(2\sqrt A)\le L/(2\sqrt A)<1$.
Then $LT\ge6x_* /(2+x_*)$. On $[0,1]$ the ratio
$e^{6x/(2+x)}/(1+3x+3x^2)$ increases from one since its logarithmic
derivative has the sign of $x^2(3-2x)$. Hence
\[
 T\le\frac{5+x_*}{3\sqrt A(1+x_*)}<Z_--m_0,\qquad
 Ae^{LT}\ge A(1+3x_*+3x_*^2)>\frac{\tan^2\chi_*}{(R-1)^2}.
\]
Appendix~\ref{app:peaks} verifies the two strict inequalities using
the monotonicity of the bounds in $\sqrt A$ and $\ell(\tan\chi_*)$.
Thus $v(T)<R-1$. The comparison cannot stop at $r=R$ or $z=m_0$
before the turn, and $\dot\delta\le0$ at $T$ if no earlier turn occurs.
Consequently
\[
 m\ge Z-T>m_0,\qquad 1<r(m)\le1+v(T)<R .
\]

\emph{Damping before the turn.}
We record a bound that we will also use for $h=8$. On $[m,Z]$ we have
$r\ge1$ and $p'<0$, so $0\le t=-p\le s_Z$. For either flow we claim that
\begin{equation*}\tag{7.19a}\label{eq:outer-damping}
 2\widetilde\lambda\le Z\sec^{3(k-1)}\chi_Z
 < Z_+\sec^{3(k-1)}\chi_*=:2C .
\end{equation*}
Only the bounds on this arc, $Z<Z_+$, and the angle bounds below
enter the proof.
For $k=1$, $\chi_*<\pi/6$. Put $w=b_1z$, $J=J_{5/4}(t)$. Since $\sqrt S=\sqrt r+tw$,
\[
 2\widetilde\lambda-z=2(1-\sqrt r)w+
 t\big(2\sqrt r J+t^2J^2-4/r-(w-tJ)^2\big)\le 3t(r-1)\le Z-z .
\]
Here $2\sqrt r J\le r+J^2$,
$3+(1+t^2)J^2\le3+\tfrac{25}{16}(\tfrac43)^{3/2}<4\sqrt2\le2r+4/r$
and $r-1\le s_Z(Z-z)$.

For $k=2$, $\tan^2\chi_*<1/5$ gives $J=J_{3/2}(t)<5/3$. Since $r^2/3+3/r\ge2$,
$2\widetilde\lambda=rz/q^3+t(r^2J-3/r)\le M:=rz/q^3+2tU$.
Now $U'=-2rt$ and \eqref{eq:ode} gives $2q^2t'=rS/q-1/r\ge zt$, so
\[
 q^3M'\ge r\big(1-zt+\tfrac32(zt)^2-4t^2\big)
 \ge r(\tfrac56-4s_Z^2)>0,\qquad M(Z)=Z\sec^3\chi_Z .
\]

\emph{Energy and inclination.}
Let $\chi=\arctan|p|$, so $q=\cos\chi$. We measure the energy
relative to the unit cylinder by
\[
 E(r,p)=\sqrt r\,q^{k/2}-\frac{r^{(1+3k)/2}}{1+3k},\qquad
 \Delta(r,p)=\frac4k\big(E(1,0)-E(r,p)\big),\qquad
 \Delta_0(r)=\Delta(r,0).
\]
For fixed $p$ the energy is maximal at $r=q^{1/3}$. Hence by concavity
\[
 \frac{E(r,p)}{E(1,0)}
 \le (1-\sin^2\chi)^{(1+3k)/12}
 \le 1-\frac{1+3k}{12}\sin^2\chi .
\]
Since $E(1,0)=3k/(1+3k)$, we obtain
\begin{equation*}\tag{7.19b}\label{eq:energy-deficit}
 \max\{\Delta_0(r),\sin^2\chi\}\le\Delta(r,p)
 \le\Delta_0(r)+\sqrt r\,p^2 ,
\end{equation*}
where the upper bound uses $(1+p^2)^{-k/4}\ge1-kp^2/4$.
The function $\Delta_0$ decreases up to $r=1$ and increases thereafter.
By Lemma~\ref{lem:energy}, for $0\le z\le m$,
\[
 \Delta(r,p)\le\Delta_0(r(m))
 \le\Delta_0\!\left(1+\frac{e^{-LT/2}}{\sqrt A}\tan\chi_Z\right)
 <\Delta_0(R).
\]

\needspace{12\baselineskip}
To test both the radius and the inclination, write $\Delta_0(x)=a(x)-b(x)\sqrt x$ with
\[
 (a(x),b(x))=
 \begin{cases}
 (3+x^2,4),&k=1,\\
 (12/7,2(7-x^3)/7),&k=2.
 \end{cases}
\]
Put $e=p_0^2/(1+p_0^2)$, $d=a(R)-a(r_-)\ge0$ and
$M=Rb(R)^2-r_-b(r_-)^2-d^2$.
Since $a(R)>e$ and $b$ is positive at both endpoints, we have
\[
 \Delta_0(R)<\min\{\Delta_0(r_-),e\}
 \quad\Longleftrightarrow\quad
 \begin{cases}
 M>0,\quad M^2>4d^2r_-b(r_-)^2,\\
 Rb(R)^2>(a(R)-e)^2 .
 \end{cases}
\]
Indeed, squaring $b(R)\sqrt R>d+b(r_-)\sqrt{r_-}$ once gives
$M>2d b(r_-)\sqrt{r_-}$, which reduces to $M>0$ for $k=2$.
The rational tests hold in all four rows by Appendix~\ref{app:peaks}.
Thus $r_-<r<R$ and $|p|=\tan\chi<p_0$, as required.
\end{proof}

For $h=6$ on $[0,m]$, $S=r$ at the endpoints, while $S'=-zp'=0$
at an interior extremum gives $S=q/r^2$ by \eqref{eq:ode}. Thus
$q_0/R^2\le S\le1/r_-^2$ with $q_0=(1+p_0^2)^{-1/2}$.
By \eqref{eq:phase6} and Appendix~\ref{app:six},
$r_-\le2b_1\le1/r_-$ and $-1/r<c<0$.

\needspace{9\baselineskip}
\medskip
\noindent\textbf{Comparison with the cylinder at height six.}
For a solution $w$ of $w''-xw'/2+3w/2=0$, put $g(z)=w(x)$,
$x=\sigma z+\tau$, $\sigma>0$ and $\rho=e^{-x^2/4}$. For any $C^2$ test function $y=y(z)$, the
weighted Wronskian satisfies
\begin{equation}\label{eq:wronsk6}
 W=\rho(gy'-g'y),\qquad W'=\rho g\big(y''-\tfrac12\sigma x y'+\tfrac32\sigma^2 y\big).
\end{equation}
Here primes on $g,y,W$ denote $z$-derivatives. Differentiating the
equation for $w$ three times in $x$ gives $(\rho w^{(4)})'=0$ in
that variable. We use the odd solution $\mathcal H(x)=x^3-6x$ and
the even solution $v$ with $v(0)=1$, for which $v^{(4)}=3/(4\rho)$.

\begin{lemma}\label{lem:min6}
For $h=6$, the profile crosses the cylinder a second time at a height $\xi>\sqrt6/2>1.21$ with $p(\xi)>0$.
\end{lemma}
\begin{proof}
Let $d=\sqrt6/2$ be the midpoint between the two nonnegative zeros of $\mathcal H$. If $\delta\ge0$ on
$[d,m]$, then $p>0$ on $[d,m_0]$ since $p'=-a_0\delta$ at a turn. On this interval we have $2a_0\ge3\sigma^2$
and $2\lambda\le Rz$. For $k=1$ take $3\sigma^2/2=1/R+2/(3+R)\le a_0(R)$
and use $c<0$, $R(\sqrt r+\sqrt S)\ge R+\sqrt{q_0}>2$. For $k=2$ take $\sigma=1$ and use
$2\lambda=rz+(1/r-rS J_{3/2}(p))p\le rz$ since $S\ge1-m_0p_0>2/3$.

Take $x=b+\sigma(z-m_0)$ with $b=Rm_0/\sigma$. Then
$\sigma x-Rz=(R-\sigma^2)(m_0-z)\ge0$,
so $W'\le0$ for $y=\delta$ where $g\ge0$. At $\ell=x(d)$ the solution
$w=\mathcal H(\ell)v-v(\ell)\mathcal H$ has $w(\ell)=0$, $w'(\ell)=6e^{\ell^2/4}$.
Set $D=b-\ell$, $s=\ell D/2$, $\eta=D^2/4$ and $f(t)=e^{st+\eta t^2}$.
Integrating $w^{(4)}(\ell+Dt)=\mathcal H(\ell)w'(\ell)f(t)/8$ gives
\begin{equation}\label{eq:tests6}
 \frac{2w'(b)}{w'(\ell)}=2+2s+s^2-4\eta-s(6\eta-s^2)I,\qquad
 I=\int_0^1(1-t)^2 f(t)\dd t .
\end{equation}
Set $K=6\eta-s^2$ and write
\[
 A=s^2+6s+6,\qquad B=s^2+12s+40,\qquad 8sP(s,K)=20A/K-B .
\]
For the two rows of \eqref{eq:band6} at $h=6$, we obtain $s_1>s_2>0$ and $K_1>K_2>0$
from $D=\sigma(m_0-d)$ and $s+2\eta=Rm_0(m_0-d)/2$ (Appendix~\ref{app:six}).

Since $f^{(4)}>0$, $(f(t)-1-st)/t^2=\int_0^1(1-u)f''(ut)\dd u$ is convex.
Jensen's inequality with weight $t^2(1-t)^2$ gives $60I\ge12+s+8e^\theta$,
where $\theta=\log f(1/2)=s/2+(s^2+K)/24$.
Then \eqref{eq:tests6} gives $120w'(b)/w'(\ell)\le8sK(P-e^\theta)$.
Since $e^\theta-P$ increases in $K$, it suffices to prove $P<e^\theta$
for $K=K_2$ and $s\ge s_2$.

Fix $K=K_2$ and differentiate with respect to $s$. Put
$\mathcal D=BA'/A-B'=6+(32s+132)/A$.
At $s=s_2$, set $X=2\theta/(6-\theta)$. Appendix~\ref{app:six} gives
$0<X<1$ and the strict inequalities in
\[
 \frac{A'}A<\theta_s=\frac{s+6}{12},\qquad
 \mathcal D<8P<8(1+3X+3X^2)\le8e^\theta .
\]
The last bound follows from $\theta=6X/(2+X)$ as in Lemma~\ref{lem:max6}.
Both $A'/A$ and $\mathcal D$ decrease for $s\ge0$ since
$A^2(A'/A)'=-2(s^2+6s+12)$ and $A^2\mathcal D'=-32s^2-264s-600$.
As $\theta_s$ and $8e^\theta$ increase, at a first contact $P=e^\theta$
to the right of $s_2$ we could substitute $20A/K_2=B+8se^\theta$ to obtain
\[
 8sP_s=8se^\theta A'/A+\mathcal D-8e^\theta<8s\theta_s e^\theta,
\]
contrary to $P_s\ge\theta_s e^\theta$ there. Hence $w'(b)<0$.
Since $g(d)=0$ and $g'(d)>0$, the function $g$ has a first local
maximum in $(d,m_0)$. There $g>0$ and
$W=\rho gp>0$, contradicting $W(d)\le0$ and $W'\le0$ up to that point.
Hence the second crossing occurs at $\xi>d$, with $p(\xi)>0$ by uniqueness.
\end{proof}

\needspace{11\baselineskip}
\begin{proposition}\label{prop:two6}
For both flows, $\mathcal N(6)=2$ and $F^{(k)}(6)<0$.
\end{proposition}
\begin{proof}
\emph{Separation of turns.}
For $k=1$, $\widetilde a\ge(2+r)/(1+r)\ge3/2$ on $r\le1$, with both
inequalities reversed on $r\ge1$. For $k=2$, $\widetilde a=r+1/(1+r)$.
Take $A=\max\{a_0(r_-),\widetilde a(R)\}$ and join $f=\delta$ inside the cylinder
to $f=U/2$ outside. Then $f$ is $C^1$ and $f(f''-b_1zf'+Af)\ge0$
on either side by $-1/r<c<0$ and the monotonicity of $a_0$ on $[r_-,1]$.
Between turns set $T=z/4-Af/f'$, which equals $(\log|e^{-z^2/8}f'|)'$
for $f''-zf'/2+Af=0$. Completing the square gives
\begin{align*}
 T'&\ge\tfrac14-A-T^2+(\tfrac12-b_1)zT+(b_1-\tfrac14)z^2/4\\
 &\ge\tfrac14-A-\frac{4b_1^2}{4b_1-1}T^2
 \ge\tfrac14-A-DT^2,\qquad D=\frac{r_-^2}{2r_--1},
\end{align*}
since $x=2b_1\in[r_-,1/r_-]$ gives $(x-r_-)((2r_--1)x-r_-)\le0$.
Between successive turns $T$ is continuous and piecewise $C^1$,
including at the crossing of the cylinder. Since $p'=-a_0\delta$ at
each turn, $T$ tends to $+\infty$ at the left endpoint and $-\infty$
at the right. With $c_*=A-1/4>0$, the inequality above gives
\[
 \frac{\dd}{\dd z}\arctan\!\big(T\sqrt{D/c_*}\big)\ge-\sqrt{c_*D}
\]
on each piece. Integrating and adding gives a separation of at least
\[
 \int_{-\infty}^\infty\frac{\dd t}{A-1/4+Dt^2}
 =\frac{\pi}{\sqrt{(A-1/4)D}}>\frac{Z_+}{2},
\]
by Appendix~\ref{app:six}. Since $m<Z_+$, at most one zero of $p$ lies in $[0,m)$.

\emph{The equatorial slope.}
Suppose $F^{(k)}(6)=p(0)\ge0$. By Lemma~\ref{lem:min6}, $p(\xi)>0$.
A last zero $t\in(0,\xi)$ would be simple, so $p<0$ just to its left.
This forces a second zero in $[0,t)$ (at $0$ if $p(0)=0$), a contradiction.
Thus $p>0$ on $(0,\xi]$. Take $y=1-r^2$, $g=v(\sigma z)$ with $\sigma^2=r_-^{k-1}$.
On $[0,\xi)$, $y>0$, $y'\le0$ and $S\le r\le1$ give $2b_1\ge r^{k-1}\ge\sigma^2$.
Hence $2\widetilde a\ge3\sigma^2$, $2\widetilde\lambda\ge\sigma^2z$
and again $W'\le0$ where $g\ge0$.
At $x=\sigma\sqrt6/2$ use $e^{x^2t^2/4}\le1+x^2t^2/(4-x^2)$ on $[0,1]$ to get
\[
 v(x)=1-\tfrac34x^2+\frac{x^4}8\int_0^1(1-t)^3e^{x^2t^2/4}\dd t
 \le1-\tfrac34 x^2+\frac{x^4}{32-x^2}<0 .
\]
Thus $g$ has a first positive zero $z_1<\sqrt6/2<\xi$, whence
\[
 -2r(0)F^{(k)}(6)=W(0)\ge W(z_1)=-\rho(z_1)g'(z_1)y(z_1)>0 ,
\]
a contradiction. Thus $p(0)<0$ and the second turn is a local minimum above the equator.
\end{proof}

\needspace{15\baselineskip}

\begin{lemma}\label{lem:cap8}
For $h=8$, the cap remains inside the cylinder $r=1$ down to $z=\ell=7/2$.
At $z=\ell$, we have
\begin{equation}\label{eq:q8}
 0<1-r<0.015,\qquad 0<-p<0.05,\qquad 0.22<Q<0.72,\qquad
 Q=\frac{1-r}{-p}.
\end{equation}
\end{lemma}
\begin{proof}
We apply the barrier argument from the proof of Lemma~\ref{lem:cap6}
on a shorter polar arc and then bound $Q$ down to $z=\ell$.
Appendix~\ref{app:eight} gives the endpoint calculations for this arc.
On the polar arc, we again use $y=r^2$, with primes denoting $y$-derivatives
and dots denoting $t$-derivatives. The arc ends at $y_0=Y_-(1)$.
Write $z_0=z(y_0)$ and $d_0=1-\sqrt{y_0}$.

To obtain rational bounds $b_{0,-}<b_0<b_{0,+}$, start with $(b_0^2/2,2)$
and twice replace the current pair by its harmonic and arithmetic means.
Each step preserves the product $b_0^2$. The resulting pairs are
$(24/17,17/12)$ for $k=1$ and $(80/49,49/30)$ for $k=2$.

\emph{Polar arc for $k=1$.}
Parametrize both barriers by the curvature itself. For $0\le t\le1$, put
\[
 s=1-t/4,\quad B_\pm(Y_\pm(t))=\sqrt2\,s,\quad
 Y_-=\frac{t(548-107t)}{500},\quad Y_+=Y_-+\delta_B t,\quad \delta_B=1/300 .
\]
Here $y_0=441/500<Y_+(1)$. The initial slopes straddle $b'(0)$ since
$\dot Y_-(0)<-\sqrt2/(4b'(0))<\dot Y_+(0)$. For $0<y\le y_0$, let
$t_\pm=Y_\pm^{-1}(y)$. Since $\dot Y_\pm\ge\dot Y_-(1)$, the mean value
theorem gives, for either choice of sign,
\[
 0<D=B_+(y)-B_-(y)=\frac{\sqrt2}{4}(t_--t_+)
 \le\frac{\sqrt2}{4\dot Y_-(1)}\,\delta_B t_\pm<\frac{11}{20}\delta_B t_\pm .
\]

Since $X>1/2$ and $\sigma=1/4$, we have $E(1)>0$ for both barriers.
Hence $T_+\ge T_+(Y_+(1))=1/250$, while $T_-(y_0)=31/4000$.
On the common interval, $T_--T_+\le2\sqrt y\,D<1/250$, so
$\rho=\sqrt{T_-/T_+}<3/2$. The comparison in Lemma~\ref{lem:cap6}
uses the factor $2\rho^2/(\rho+1)$, which is now less than $9/5$.
Since $(9/5)(11/20)<1$, we may take $\lambda_\pm=\delta_B$.
Thus $P_\pm=K_\pm^4(\pm R_\pm(Y_\pm)-\delta_B t)$.

\emph{Polar arc for $k=2$.}
Take
\[
 Y_\pm=Y=\frac{t(17-t)}{25},\qquad B_\pm(Y)=\sqrt{8/3}-a_\pm t,\qquad
 (a_-,a_+)=(\tfrac{21}{50},\tfrac{81}{200}).
\]
The initial slopes straddle $b'(0)=(1-8\sqrt{8/3})/20$, and $D=3t/200$.
For either $a=a_\pm$, consider $B(Y(t))=b_*-at$ with
$b_{0,-}\le b_*\le b_{0,+}$. Then $X=15/17$ and $s_1=1-a/b_*$.
Since $b_{0,-}/a_-\le b_*/a\le b_{0,+}/a_+$, we have
$1<-3\mu=3(1-2b_*/(17a))<2X$.
Hence $E(1)>0$ throughout this family. For $b_*=b_0$ and $y_0=Y(1)=16/25$,
\[
 T_--T_+\le 2b_0 y_0\,\frac3{200}<T_+(y_0)\le T_+ .
\]
Here $T_\pm(y_0)=1-y_0(b_0-a_\pm)^2$. Taking
$(\lambda_-,\lambda_+)=(9,3)/200$ gives $P_-=-K^3(R_-+3D)$
and $P_+=K^3(R_+-D)$.

\emph{Curvature comparison for both arcs.}
For $k=1$, use the cubic comparison in the proof of
Lemma~\ref{lem:cap6} with $e_\pm=0$. To obtain $F_\pm$, replace
$b_0$ by $b_{0,\pm}$ only in $\Pi_\pm$.
For $k=2$, vary the intercept $b_*$ only in the term $R$ of $V_\pm$.
Write $v=-B'=a/K$ and $w=-YB''=2Yv/(25K^2)$. Then
\[
 \partial_{b_*}R=12B^3-1-20v-8w+3YB^2(10v+8w)>0 .
\]
Indeed, $12B^3-1-20v-8w$ attains its positive minimum at
$(t,b_*,a)=(1,b_{0,-},a_-)$. We therefore use the opposite endpoints
in this case, setting $F_\pm:=V_\pm|_{b_*=b_{0,\mp}}\le V_\pm$.

For both flows, \eqref{eq:cap-derivative} gives
$\mathrm d^m F_-/\mathrm d t^m<0<\mathrm d^m F_+/\mathrm d t^m$,
where $m=5-k$. Set
\[
 U_-=F_-,\qquad U_+(t)=\frac{F_+(t)-F_+(1)}{1-t}
   =-\int_0^1\dot F_+\big(t+s(1-t)\big)\dd s .
\]
The integral gives $U_+(1)=-\dot F_+(1)$ by continuity.
It follows that $\mathrm d^m U_-/\mathrm d t^m<0$ and
$\mathrm d^{m-1}U_+/\mathrm d t^{m-1}<0$.
In both cases $F_+(1)>0$. For $k=2$ we also have
$U_+(0),U_+(1)>0$, so $U_+>0$ by concavity.

\needspace{7\baselineskip}
For $(k,U)=(1,U_-),(1,U_+),(2,U_-)$, take the tangent $L$ to $U$ at
$t_*=7/10,1/5,1/2$, respectively. Evaluating $L(i)=U(t_*)+(i-t_*)\dot U(t_*)$
gives $L(0)>0$ and $0<L(1)<U(1)$ in all three cases, as well as $L(0)<U(0)$
in the first. The second divided difference
\[
 \frac{U(t)-L(t)}{(t-t_*)^2}
 =\int_0^1(1-s)\ddot U\big(t_*+s(t-t_*)\big)\dd s
\]
is concave in the first case and decreasing in the other two.
The endpoint inequalities therefore give $U\ge L>0$.
Since $F_+(t)=F_+(1)+(1-t)U_+(t)$, both $F_\pm$ are positive.
Hence $P_\pm>0$ for both flows.

\needspace{12\baselineskip}
\emph{Height bounds by two tangents.}
Write $Y=Y_+(t)$, $K=\dot Y$, and $\mathcal B(t)=B_+(Y_+(t))$.
Set $\phi(y)=B_+(y)^{-2}-y=g(B_+(y))^{-2}$.
Since $0<-2\dot{\mathcal B}<K(1)\mathcal B(1)^3$,
$\phi'(Y)=-2\dot{\mathcal B}/(K\mathcal B^3)-1$ is negative and strictly
increasing in $t$.

For $0\le u<v\le y_0$, put $N(y)=(y-u)(v-y)$ and let
$\ell_t(y)=\phi(Y)+(y-Y)\phi'(Y)$ be the tangent at $Y$.
Whenever $\ell_t>0$ on $[u,v]$, we have
\[
 J_t(u,v)=\int_u^v\frac{\dd y}{\sqrt{\ell_t(y)}}=
 \frac{2(v-u)}{\sqrt{\ell_t(u)}+\sqrt{\ell_t(v)}}=
 2\sqrt{\max_{[u,v]}(N/\ell_t)} .
\]
Put $S=\max_{[u,v]}(N/\phi)$. The strictly convex function $S\phi-N$
has a double zero at the unique maximizer $Y\in(u,v)$.
For the tangent at this $Y$, we have $S\ell_t(y)=N(y)+(y-Y)^2$.
Since every tangent lies below $\phi$, it follows that
\[
 J_*(u,v):=\min_t J_t(u,v)=2\sqrt S .
\]
Differentiating $S=N(Y)/\phi(Y)$ at the maximizer gives
$\partial_v J_*=\ell_t(v)^{-1/2}$ and $\partial_u J_*=-\ell_t(u)^{-1/2}$
for the minimizing tangent.

Thus $J_*(0,\eta)+J_*(\eta,y_0)$ is stationary in $\eta$ exactly when
the two optimal tangents meet at $\eta$.
To choose a common splitting point for both flows, we use the trial
tangents at $t=1/2$ and $t=1$. Let $\xi_k$ be the abscissa of their intersection.
With $q=K(1)/Y(1)$ and $s=\mathcal B(1)/\mathcal B(1/2)$, equating their values gives
\[
 \frac67\le s<\frac{4(Y(1)-\xi_k)}{K(1)}
 =1-\frac{(1-s)(1-s^2)}{1-qs^3}<1 .
\]
Since $q<4/5$ for $k=1$ and $q=15/16$ for $k=2$, the two ratios
$\xi_k/y_0$ straddle $4/5$ and both exceed $3/4$.
We choose $\eta/y_0=4/5$, the fraction with the smallest denominator
between these ratios. We do not need this choice to be optimal.

To bound both integrals at once, take $C_1=31/10$, $C_2=19/10$ and
$\widehat B=\mathcal B$ for $k=1$, $\widehat B=b_{0,+}-a_+t$ for $k=2$.
On each subinterval put
\[
 F_\lambda(t)=\frac{\lambda C_k^2}{8}\big(\widehat B(t)^{-2}-Y(t)\big)-N(Y(t))
 \le\frac{\lambda C_k^2}{8}\phi(Y(t))-N(Y(t)),\qquad 0\le\lambda\le1 .
\]
Write $F=F_\lambda$. Since $\dddot F<0<\ddot F$ by Appendix~\ref{app:det},
the second divided difference satisfies
\[
 F[x,x,t]=\frac{F(t)-F(x)-\dot F(x)(t-x)}{(t-x)^2}
 \ge F[x,x,1]>0,\qquad F[x,x,x]=\ddot F(x)/2 .
\]

\needspace{10\baselineskip}
Take $x=1/2$ on the left and $x=1$ on the right. Completing the square
in $F(x)+\dot F(x)(t-x)+F[x,x,1](t-x)^2$ shows that this lower bound
for $F$ is nonnegative on $\mathbb R$ precisely when
\[
 \Delta(\lambda):=F(x)F[x,x,1]-\dot F(x)^2/4
 =H\big[(1+b-a)\lambda^2+a\lambda-1\big]\ge0 .
\]
Here $H=-\Delta(0)$, $a=\Delta'(0)/H$ and $b=\Delta(1)/H$ are positive,
with the prime denoting differentiation in $\lambda$. The choice
\[
 w=\frac{1+b}{1+b+ab}\in(0,1)
 \quad\text{gives}\quad
 \Delta(w)=\frac{Hb(1+b-a)^2}{(1+b+ab)^2}\ge0 .
\]
Thus $F_w\ge0$, so $N/\phi\le wC_k^2/8$ on $[u,v]$ and $J_*(u,v)\le C_k\sqrt{w/2}$.
Appendix~\ref{app:det} gives the componentwise bounds
\[
 800(w_L,w_R)<(i_L,i_R)=
 \begin{cases}(454,349),&k=1,\\(686,184),&k=2.\end{cases}
\]
Since $i_L+i_R<1600$, squaring twice gives
\[
 \sqrt{i_L}+\sqrt{i_R}<40
 \ \Longleftrightarrow\
 (i_L-i_R)^2-3200(i_L+i_R-800)>0 .
\]
The two differences are $1425$ and $28004$, respectively. Hence
\[
 I_+:=\int_0^{y_0}\frac{\dd y}{\sqrt{\phi(y)}}<
 J_*(0,\eta)+J_*(\eta,y_0)\le\frac{C_k}{\sqrt2}(\sqrt{w_L}+\sqrt{w_R})<C_k .
\]

The estimate $2(8-z(y))\le I_+$ for $y\le y_0$ keeps $z$ positive.
Since $T_+>0$, the polar comparison extends to $y_0$.
The strict curvature bounds give $z_0>8-I_+/2>L$, where
$L=129/20$ for $k=1$ and $L=141/20$ for $k=2$.

\emph{Upper bound for $Q$.}
We now return to $z$ as the independent variable, with primes denoting
$z$-derivatives. While $r<1$, the slope $p$ remains negative on descent
since $p'>0$ at $p=0$. The tangent to the meridian meets the cylinder
at height $z-Q$, an axial distance $Q$ below the point of tangency.
With $d=1-r$, equation~\eqref{eq:phase6} gives
\begin{equation}\label{eq:qphase}
 d'=d/Q,\qquad Q'=1+\frac{Q^2}d p'=1+a_0Q^2-b_1zQ+cd=1+a_0Q^2-\lambda Q .
\end{equation}
For the linearized displacement $d\propto\mathcal H=z^3-6z$ at the cylinder,
the corresponding distance is $G=\mathcal H/\mathcal H'$.
Since $T_+$ decreases, the polar comparison gives
\[
 \Phi(T_-(y_0))<Q(z_0)=\Phi(1-y_0b(y_0)^2)<\Phi(T_+(Y_+(1)))<G(L),
\]
where $\Phi(T)=d_0\sqrt{T^{-1}-1}$. Appendix~\ref{app:slope}
gives the endpoint bounds for both barriers.

\needspace{8\baselineskip}
The function $G$ is increasing on $[\ell,z_0]$, with $G(\ell)=175/246>1/\sqrt2$.
At a contact $Q=G$, we have $p=-d/G$ and
$v:=S-1-2d=(z/G-3)d>0$. Since $d\le d_0\le1/5$,
\[
 q=(1+p^2)^{-1/2}\ge1-p^2/2>1-d^2>r^2(1+2d),\qquad q^3>1-3d^2>r .
\]
Using $G'=1+3G^2/2-zG/2$ and completing the square in \eqref{eq:ode}, we find
\[
 \frac{2rq^3d}{G^2}(Q'-G')=rq^3(2p'+v)
 =q-r^2(1+2d)+r(q^3-r)v+(2-k)(\sqrt q-r\sqrt S)^2>0 .
\]
This excludes a first contact on descent. Integrating
$d'/d>\mathcal H'/\mathcal H$ yields
\[
 Q<G,\qquad d\le d_0\frac{\mathcal H(z)}{\mathcal H(z_0)}
 < W(z):=\omega\mathcal H(z),\qquad \omega=\frac{d_0}{\mathcal H(L)} .
\]

\emph{Lower bound for $Q$.}
For $0<Q\le\min(1,z/5)$, we have $S\ge1+4d\ge r^{-2}$ and
\[
 Q'\le 1+\tfrac32Q^2-\tfrac z2Q+d\,D_k(z,Q),\qquad
 D_1=z^2/8,\qquad D_2=zQ/2 .
\]
Indeed, for $k=1$, equation~\eqref{eq:ode} gives $p'\le1/r-\sqrt S$.
Here $d\le d_0=1-\sqrt{441/500}<1/9$, so $1/r\le1+d+9d^2/8$.
Use $\sqrt{1+x}\ge1+x/2-x^2/8$ for $x\ge0$ and $9Q^2+(z-Q)^2\le z^2$.
For $k=2$, we have $1-q\ge(1-q^2)/2\ge d^2/(2+2d^2)>d^3$, so
$2rp'\le q-r^2S<1-d^3-r^2S=3rd-r^2zd/Q$.

Put $z_*=\ell+1$ and $t=z-z_*$. On $[\ell,L]$, take $f=g/z$ with
\[
 \begin{array}{c|cc}
 k&15g& f(\ell)\\ \hline
 1&47+25t-8t^2&4/15\\
 2&50+27t-6t^2&34/105
 \end{array}
 \qquad 0<f(L)<\Phi(T_-(y_0)),\qquad f'(L)<0 .
\]
Both quadratics are positive by concavity. The second dominates the
first, and its tangents at $t=0,1$ lie below $3z^2$ and $15z$, respectively.
Thus $0<f<\min(1,z/5)$. At a contact $Q=f$, we obtain
\[
 z^2(f'-Q')\ge P:=zg'-g-z^2+\tfrac12g(z^2-3g)-Wz^2D_k(z,f).
\]
In both cases $P^{(4)}<0$ and the tangent $T(z)=P(z_*)+tP'(z_*)$
satisfies $0<T(i)<P(i)$ at $i=\ell,L$ (Appendix~\ref{app:slope}).
As in the divided difference argument above,
$(P-T)/t^2$ is concave and positive at both endpoints, so $P\ge T>0$.

Extend $f$ by the constant $f(L)$ on $[L,z_0]$.
At a contact on this interval, replace $d$ by $d_0=W(L)$ in the upper
bound for $Q'$. The resulting bound decreases as $z$ increases from $L$,
starting at $f'(L^-)-P(L)/L^2<0$. For $k=1$, use $4d_0<f(L)$.

Since $Q(z_0)>\Phi(T_-(y_0))>f(L)$, these inequalities exclude
a first contact on descent. Thus $Q>f$ keeps $d'/d$ bounded, so $r<1$
down to $z=\ell$. In particular, we have the sharper bounds
\begin{equation*}
 f(\ell)<Q(\ell)<G(\ell),\qquad 1-r(\ell)<W(\ell),\qquad
 -p(\ell)<\frac{W(\ell)}{f(\ell)} .
 \tag{7.23a}\label{eq:cap8-sharp}
\end{equation*}
The values at $\ell=7/2$ give \eqref{eq:q8} by Appendix~\ref{app:slope}.
\end{proof}

\needspace{9\baselineskip}

\begin{lemma}\label{lem:max8}
For $h=8$, both caps first cross $r=1$ at a height $Z\in(2,13/4)$.
Each has a first local maximum at a height $m\in(0,Z)$.
On $[0,7/2]$ we have $|r-1|<1/20$ and $|p|<1/20$.
\end{lemma}
\begin{proof}
Put $\ell=7/2$ and $w=W(\ell)$, with $W$ as in Lemma~\ref{lem:cap8}.
We use the sharper bounds \eqref{eq:cap8-sharp} and the estimates
$w<1/160$ for $k=1$, $w<1/70$ for $k=2$ from Appendix~\ref{app:slope}.
For $k=1,2$, respectively, the second derivatives of $\Delta_0$ are
$2+r^{-3/2}$ and $(r^{-3/2}+5r^{3/2})/2$. Both exceed $2$ for $r>0$
and are less than $4$ on $[1-w,1]$. Since $\Delta_0(1)=\Delta_0'(1)=0$,
the energy monotonicity in Lemma~\ref{lem:energy} and the bounds
\eqref{eq:energy-deficit} and \eqref{eq:cap8-sharp} give, for $0\le z\le \ell$,
\[
 \max\{(1-r)^2,1-q^2\}\le\Delta(r,p)
 <\Delta_0(1-w)+\frac{w^2}{f(\ell)^2}
 \le w^2(2+f(\ell)^{-2})<\frac1{1+20^2}.
\]
This proves the asserted bounds on the radius and slope.
As we descend from $\ell$ inside the cylinder, $0<d=1-r<w$. Using
$2rq^3p'\ge q-r^2S$, $q\ge1-p^2/2$ and $1-r^3\ge3rd$ in \eqref{eq:qphase} gives
\[
 q^3Q'\ge q^3+\frac{3Q^2-rzQ}{2}-\frac d{4r}
 >1-\frac{3}{2\cdot20^2}-\frac{\ell^2}{24}-\frac{w}{4(1-w)}>\frac{G(\ell)}{\ell-2}.
\]
Here we used $w<1/70$ (Appendix~\ref{app:distance}).
Since $Q(\ell)<G(\ell)$ and $q^3\le1$, integration gives
$Q(z)<G(\ell)(z-2)/(\ell-2)<z/4$ while $r<1$. The strict initial gap
persists at the endpoint, so even a crossing at $2$ is impossible.
The first crossing is transverse by uniqueness and occurs at $Z>2$.
Before it, $S>1+3d>r^{-2}$, so $q<r^2S$ gives $p'<0$ and $Q'<1$.
Thus $Z<\ell-Q(\ell)<\ell-f(\ell)<13/4$.
After the crossing, $\lambda\ge0$ while $p<0$.
The oscillator comparison in the proof of Lemma~\ref{lem:max6} with
$R=21/20$, $L=0$ gives a first maximum after a descent of at most $\pi/(2\sqrt A)<Z$.
\end{proof}

\needspace{9\baselineskip}
\begin{proposition}\label{prop:one48}
For both flows and $h\in\{4,8\}$, $\mathcal N(h)=1$ and $F^{(k)}(h)>0$.
\end{proposition}
\begin{proof}
Lemmas~\ref{lem:max6} and~\ref{lem:max8} give a first maximum at $m>0$.
A second turn would be a minimum at $d\ge0$ with a crossing at $d<\xi<m$.
For both heights use the radius and slope bounds $r_-,R,p_0$ in
the $h=4$ rows of \eqref{eq:band6}, together with the corresponding
$Z_+$ and $\chi_*$. Lemma~\ref{lem:max8} gives stronger radius and slope
bounds for $h=8$. We collect the coefficient bounds for both arcs
in Appendix~\ref{app:distance}.

\emph{Inside the cylinder.}
Suppose $\xi<1$. On $[d,\xi]$ we have $r>7/10$, $0\le p<2/5$ and
$S=1-\int_z^\xi p(s)\dd s-zp>3/5$.
Thus the table after \eqref{eq:phase6} gives $a_0<2$, $2b_1<r+S$ and $2c<1$.
Tangencies to the parabolas $1-r=\eta(1-z^2)$ are precisely the zeros of
\[
 W=(1-z^2)p-2z(1-r)=-(1-z^2)^2\left(\frac{1-r}{1-z^2}\right)' .
\]
At any such zero, $p=z(2-r-S)$, so $2\lambda\le z(r+S)+p=2z$ and
$W'=(1-r)((1-z^2)a_0+2z\lambda-2)<0$, even at $z=0$.
This contradicts $W(d)\le0<W(\xi)$, proving $\xi\ge1$.

\emph{Outside the cylinder.}
Take $(A,B)=(3/2,1/(2\sqrt R))$ for $k=1$ and
$(R+1/(1+R),1/2)$ for $k=2$. Then $\widetilde a\le A$.
On $[m,Z]$, we have $r\ge1$ and $p'<0$, so $0\le-p\le-p(Z)<\tan\chi_*$.
The damping estimate \eqref{eq:outer-damping} applies at both heights.
Indeed, for $h=8$, Lemma~\ref{lem:max8} gives $Z<13/4\le Z_+$ and
$-p(Z)<1/20<\tan\chi_*$. Thus, for $\omega=\sqrt A$,
\[
 \widetilde\lambda<C\le Z_+(6/5)^{3/2}/2<2\omega.
\]
The ratio $t=-U'/U$ goes from $0$ to $\infty$ with $t'\le A+Ct+t^2$,
so comparison with the critically damped oscillator gives $Z-m\ge I_A(C)\ge I_A(2\omega)=1/\omega$.

On $[\xi,m]$, $S\le r$ and $|p|\le p_0$ give $c+1/r\ge0$, so $\widetilde\lambda\ge Bz$.
In downward time $\tau=m-z$, the ratio $t=U'/U$ runs from $0$ to $\infty$ with $\dot t\le A+t^2-Bzt$.
Integrating $\dot t/(A+t^2)\le1$ to the crossing gives $z\ge\xi+P(t)$,
where $P(t)=\int_t^\infty(A+s^2)^{-1}\dd s=(\pi/2-\arctan(t/\omega))/\omega$. Thus
\begin{equation}\label{eq:outer48}
 m-\xi\ge\int_0^\infty\frac{\dd t}{A+t^2-B(1+P(t))t}
 \ge I_A(-Y),\qquad Y=B\left(1+\frac{\pi}{4\omega}\right).
\end{equation}
For the first inequality, $B(1+P(0))<2\omega$ ensures that the denominator
is positive. Set
\[
 \Psi(t)=\int_0^t\frac{\dd s}{A+s^2-B(1+P(s))s}.
\]
Since $z\ge\xi+P(t)\ge1+P(t)$, we have
$\frac{\dd}{\dd\tau}\Psi(t(\tau))\le1$.
Integration up to the crossing gives the first inequality without
assuming that $t$ is monotone.

For the second inequality, write
\[
 X(t)=\frac{Bt(1+P(t))}{A+t^2},\qquad
 \mathrm d\nu(t)=\frac{\dd t}{A+t^2}.
\]
The substitution $t\mapsto A/t$ preserves $\nu$, and
$P(t)+P(A/t)=\pi/(2\omega)$ gives
\[
 \frac{X(t)+X(A/t)}2=\frac{Yt}{A+t^2}.
\]
Averaging the two integrands and using the convexity of
$x\mapsto(1-x)^{-1}$ on $(-\infty,1)$, we obtain
\[
 \int_0^\infty\frac{\dd\nu(t)}{1-X(t)}
 \ge\int_0^\infty\frac{\dd\nu(t)}{1-Yt/(A+t^2)}
 =I_A(-Y).
\]
Put $\mu=Y/(2\omega)\in(0,1)$ and $w=(3A+1)/(A+3)$.
Since $\omega(A+3)-(3A+1)=(\omega-1)^3$, we have $w<\omega<A/w$.
With $B_0=1/(1+R)$ for $k=1$ and $B_0=1/2$ for $k=2$, both flows satisfy
\[
 \mu=\frac{B(4\omega+\pi)}{8A}>
 \frac{B_0(4w+25/8)}{8A}>\frac27,\qquad
 \omega(Z_+-1)<\frac A w(Z_+-1)\le\frac{513}{176}
\]
by Appendix~\ref{app:distance}. Adding the two distances and using
$\xi\ge1$, $\arcsin\mu\ge\mu$ and $(1-\mu^2)^{-1/2}\ge1+\mu^2/2$ gives
\[
 \begin{aligned}
 \omega(Z-1)&\ge 1+\omega I_A(-Y)=1+\frac{\arccos(-\mu)}{\sqrt{1-\mu^2}}\\
 &>1+\left(\frac{25}{16}+\frac27\right)\!\left(1+\frac2{49}\right)
 =\frac{513}{176}+\frac{67}{7546}>\omega(Z_+-1).
 \end{aligned}
\]
This contradicts $Z<Z_+$ even when $d=0$. Hence no second turn is
possible, and $p(0)>0$.
\end{proof}

Propositions~\ref{prop:two6} and~\ref{prop:one48} establish
\eqref{eq:direct-goal}, completing the proof of Theorem~\ref{thm:low}.

\appendix
\section{Endpoint estimates for direct shooting}\label{app:checks}

We retain the notation of Section~\ref{sec:low}. The tables record
rational inequalities after clearing positive denominators. An entry
$m=\floor{D x}$ represents the two bounds $m\le D x<m+1$.

\subsection{First crossings at heights four and six}\label{app:cap}

In Lemma~\ref{lem:cap6} use $\varepsilon=-1,1$
for the lower and upper barriers, respectively. We bound square roots
by squaring positive quantities.

\emph{Height four.}
For $k=1$ we have $-b'(0)=3/32$. For $k=2$ we have
$-b'(0)=(4b_0-1)/20$ and $11547<10^4b_0<11548$.
These give $a_+<-b'(0)<a_-$ and $5a_-<b_0$.
Substituting $S'=-16a(b_0-2ay)$ or $-a(10b_0-14ay)$
in $R,R'$ gives the following strict lower bounds on $10^4$ times each entry.
\[
\begin{array}{c|rrrrrr}
 k&T_+(1)&4T_+(1)-T_-(1)&P_-(1)&-P_-'(1)&P_+(0)&P_+(1)-P_+(0)\\ \hline
 1&1773&4750&16&6116&239&5265\\
 2&499&735&137&5073&212&4483
\end{array}
\]
For $k=2$, reducing powers by $b_0^2=4/3$ gives, for instance,
$P_-(1)=(108656300b_0-125207539)/18750000$.
To compare $\mathcal I$ with the proposed bound $m$, set
\[
 \Delta=3(x_0+x_1)^2(m-\mathcal I)
 =3m(x_0+x_1)^2-(3b_0-2a)x_0-(3b_0-a)x_1 .
\]
Use $x_1^2=1-b_0^2+2ab_0-a^2$ and $x_0^2=1$ or $1-2a(b_0-a)$.
In $\varepsilon\Delta$ take the lower endpoints for factors of positive
terms and the upper endpoints for factors of negative terms. This gives
\[
\begin{array}{cc|c|cc|r}
 k&\varepsilon&m&10^4x_0&10^4x_1&10^4\varepsilon\Delta\\\hline
 1&-&5/8&10000&(4841,4842)&>114\\
 1&+&18/25&(9117,9118)&(4211,4212)&>466\\
 2&-&3/4&10000&(3554,3555)&>429\\
 2&+&51/50&(8056,8057)&(2235,2236)&>50
\end{array}
\]
For the slopes use $4842/8750<277/500$ and $3555/(11547-2200)<381/1000$.

\emph{The derivative test at heights six and eight.}
Write $T_i=[x^i]T$, $S_j=[x^j]S$ and $H=1-\nu\mu^2$.
Then $[x^\ell]W=\sum_{i+j=\ell-m+4}(i/2-j)T_iS_j$.
The term $(i,j)=(4,2)$ vanishes, leaving four coefficients
after $m$ differentiations in \eqref{eq:cap-derivative}.
\[
\begin{array}{c|rrrr}
 k &[x^{-2}]W &[x^{-1}]W &[x^m]W &[x^{m+1}]W\\\hline
 1&2H&-4\mu H-5\nu\mu&\nu(11\mu^2-3)&3\nu\mu\\
 2&-2\mu H&6\nu\mu^2&\nu(1+9\mu^2)&3\nu\mu
\end{array}
\]
After differentiation and multiplication by $(-1)^mx^{m+2}/m!$, the
corresponding factors are $m+1,x,(-1)^mx^{m+2},(-1)^m(m+1)x^{m+3}$.
Hence
\[
 \frac{(-1)^m x^{m+2}}{m!}\frac{\dd^m W}{\dd x^m}=
 \begin{cases}
 (10-4\mu x)(1-\nu\mu^2)-5\nu\mu x+\nu x^6(11\mu^2+15\mu x-3),& k=1,\\
 -8\mu+2\nu\mu^2(3x+4\mu)-\nu x^5\big(1+3\mu(4x+3\mu)\big),& k=2 .
 \end{cases}
\]
For $k=2$, the conditions $X=15/17$ and $1<-3\mu<2X$ suffice.
Indeed, $3x+4\mu>0$ and $4x+3\mu>-3\mu>1$, so the expression is positive.
Also, $2X^2+\mu X>4X^2/3>1$ gives $E(1)>0$.
For $k=1$, using $\mu=(1-X)/\sigma-1$ in Lemmas~\ref{lem:cap6}
and~\ref{lem:cap8} gives
\[
\begin{array}{cc|cccc}
 h&\varepsilon&\sigma&X&\mu&T(Y(1))\\\hline
 6&-&1/5&2/3&2/3&1/25\\
 6&+&19/100&2/3&43/57&317/20000\\
 8&-&1/4&167/274&77/137&31/4000\\
 8&+&1/4&1007/1649&919/1649&1/250
\end{array}
\]
All four barriers in the table satisfy $\sigma\le1/4$ and $1/2<X\le X_*=2/3$. Thus
$E>1-4\sigma\ge0$ and $\mu\ge3-4X\ge1-X$, so $15\mu x\ge15X_*(1-X_*)>3$.
The upper barrier at height six maximizes both $X$ and $\mu$, with $\mu_*=43/57$.
At $x=X_*$, monotonicity and the endpoint values above give
$T\ge T(Y(1))>0$. Thus
\[
 \frac{1-\nu\mu^2}{\nu\mu}>
 2X_*(1-X_*^2)+X_*^2\Big(\frac{1-X_*^2}{\mu}-\mu\Big)
 >\frac5{10-4\mu_*}\ge\frac{5x}{10-4\mu x}.
\]
The middle expression decreases in $\mu$. At $X_*=2/3,\ \mu_*=43/57$ the required difference is
\[
 2X_*(1-X_*^2)+X_*^2\left(\frac{1-X_*^2}{\mu_*}-\mu_*\right)
 -\frac5{10-4\mu_*}=\frac{16273}{975498}>0 .
\]
This proves \eqref{eq:cap-derivative} for $k=1$. For $k=2$, the required
range of $\mu$ for all intercepts is verified in Appendix~\ref{app:eight}.

\emph{Height six, $k=1$.}
The initial gaps $b'(0)-B_-'(0)$ and $B_+'(0)-b'(0)$ are
$(3-2b_0)/96$ and $(14b_0-15)/480$, both positive since $6/5<b_0<5/4$.
Set $J=K(1-\sigma t)-\sigma Y$. Then $M+YB=6J^2/K^2$ and
$KE=J-\sigma Y$, so
\[
 K^2F_\varepsilon
 =6\varepsilon[4TJ(\dot J K-J\dot K)-\dot T J^2 K]
 -\varepsilon b_{0,\varepsilon}K^3(J-\sigma Y+\varepsilon e_\varepsilon tK).
\]
With $(b_{0,-},b_{0,+})=(6/5,5/4)$, substitution in the Hermite
formula gives the coefficients of the interpolants of $F_\varepsilon$.
\[
\begin{array}{c|rrrr}
 \varepsilon&w^3&tw^2&t^2w&t^3\\\hline
 -&36/125&2298/3125&484/3125&171/15625\\
 +&27/125&621/3125&4269214219/10^{10}&373453329/2500000000
\end{array}
\]
For the upper integral, $\phi_+(1)=317/13122>1/42$ and
$-\phi_+'(1)=644323/1062882>3/5$, so
$\sqrt{\phi_+(1)}+\sqrt{\ell_1(1/2)}>\sqrt{1/42}+\sqrt{34/105}>
(154+569)/1000>13/18$. The slope bound follows from $1/(4b_0)<9/40$.

\emph{Height six, $k=2$.}
The bounds $141<100\sqrt2<142$ place $10^3(b^2)'(0)$ between
$10^3u_-'(0)=-1059$ and $10^3u_+'(0)=-1058$.
In each row $d_N$ clears the denominators of $N$.
\[
\begin{array}{c|r|rrrrrr}
 \varepsilon&d_N&200d_N C(1)&200d_N G(1)&d_N N(1)&d_N A(1)&d_N N(2)&d_N A(2)\\\hline
 -&4000&-295551&25886&2531&9&436&208\\
 +&50000&-3676703&350594&31711&39&5644&2212
\end{array}
\]
Thus $T_-(1)=9/2540<3T_+(1)=117/31750$ and
$A_-(1)/N_-(1)=9/2531<(3/50)^2$.
For concavity, $10^5(a,d,e)=(42222,3605,19182)$ gives $aL(1)^2>d$
and \mbox{$10^{10}(196ad-81e^2)=29341716>0$}.
Here $\kappa=1270/1799$.
For each sign, write $N_*=N_\pm(y_*)$. At $y_*$, we have $C=cN_*$,
$C'=0$, $E=2c^2N_*$, and $W=W'=0$. Substitution in $\mathcal R$ gives
\[
 \pm P_\pm(y_*)=-6N_*^2,\qquad
 \mp\frac{P_\pm'(y_*)}{c}
 =N_*\big[8(c+y_*N_\pm'(y_*))+7N_*-J_\pm(y_*)\big].
\]
Since $J_\pm(y_*)<J_\pm(0)<1$, it suffices to bound the bracket with
$J_\pm(y_*)$ replaced by $1$. At $y_*=1/c$ we have
$(N_{*,-},N_{*,+})=(7043/26645,1442/5329)$ and
\[
 8(c+y_*N'(y_*))+7N_*-1-\frac{30N_*}{L(1)}
 =\frac1{16919575}
 \begin{cases}46064959,&\varepsilon=-1,\\43123154,&\varepsilon=1.\end{cases}
\]
For the Hermite comparison use $V'=(LP'+2cP)/L^3$ and
$\ell(i)=V(\eta)+(i-\eta)V'(\eta)$. For instance, $V_-(0)=341/179900$,
$V_+(0)=11/3175$ and $V_+'(0)=185240961/12872415200$.
Substitution gives the componentwise bounds
\[
\begin{aligned}
 10^4\big(\ell_-(0),\ell_-(1),V_-(0)-\ell_-(0),V_-(1)-\ell_-(1)\big)&>(15,45,3,4),\\
 10^4\big(\ell_+(1),-\ell_+',V_+(0)-\ell_+(0),V_+'(0)\big)&>(7,13,13,143).
\end{aligned}
\]
Substituting the same data in $\Lambda_-(i)=(V_-(i)-\ell_-(i))/(i-\eta_-)^2$
and the analogous formula for $\Lambda_+(0)$, then using the identity for
$\Lambda_+'$, gives $10^4(\Lambda_-(0),\Lambda_-(1),\Lambda_+(0),\Lambda_+(1))
>(34,10,16,238)$.

\emph{The two moments.}
In the notation for $Q$ put $q_1=Q(1)$ and write
$\Lambda=L_1/L_0$ with $L_i=2\sqrt{cQ(i)}+2ci+b$.
The endpoint bounds are
\[
\begin{array}{c|c|rrrr}
 \varepsilon&q_1&10^4\sqrt{cq_1}&10^4\sqrt{ca}&10^4\sqrt{q_1}&10^4\sqrt a\\\hline
 -&263/500&>4991&<327&>7252&<475\\
 +&1/2&<4714&>186&<7072&>279
\end{array}
\]
Substituting the strict square root bounds in $L_i$ and
$cv(t)=\sqrt{q_1}-\sqrt a-bt/2$ gives the rational bounds below without further rounding.
\[
\begin{aligned}
 L_{1,-}-16L_{0,-}&>1493/10000,& c_-(v_-(4)-1)&>2079/20000,\\
 (41/2)L_{0,+}-L_{1,+}&>4/3125,& c_+(5/4-v_+(50/11))&>3/3520 .
\end{aligned}
\]
For the logarithmic bounds use $c_-<(56/81)^2$ and $c_+>(1199/1800)^2$,
where $1199/1800=(109/36)(11/50)$. Finally $\xi=1891/2000$,
$3\sqrt{\eta_-}+\sqrt\xi>(3\cdot795+972)/1000>33/10$, and
\[
 (39/10)^2-\frac{50}{11}\left[\left(\frac{50}{11}-\frac54\right)\eta_++\frac54\right]
 =\frac{2709}{96800}>0 .
\]

\subsection{Time, radius and energy of the first maximum}\label{app:peaks}
In each row of \eqref{eq:band6} let $\bar t$ be the slope bound from
Lemma~\ref{lem:cap6}. The estimates there give $\tan\chi_*<\bar t$.
For $k=1$ the values of $1+R+m_0\bar t/2$ are $2.8917$ and $2.51625$,
both less than $\sqrt2\,m_0$. Thus $\ell$ is decreasing up to $\bar t$.
For either flow, $\ell(0)<2$. Set
\[
 A_*=\begin{cases}1/R+2/(3+R),&k=1,\\3/2,&k=2,\end{cases}
 \qquad u=\frac{3A_*+1}{A_*+3},\qquad l=\ell(\bar t).
\]
Since $2\sqrt R\le1+R$ and $(\sqrt{A_*}-1)^3>0$, we have
$\sqrt A\ge\sqrt{A_*}>u$. The upper bound for $T$ in
Lemma~\ref{lem:max6} decreases in both $\sqrt A$ and $\ell(\tan\chi_*)$,
and the lower bound for $Ae^{LT}$ increases in both. Replacing the pair
by $(u,l)$ gives $(10u+l)/(3u(2u+l))$ and $u^2+3ul/2+3l^2/4$, respectively.
It therefore suffices to check the signs of
\[
 \begin{aligned}
 D_T&=3u(2u+l)(Z_--m_0)-(10u+l),\\
 D_E&=(R-1)^2(u^2+3ul/2+3l^2/4)-\bar t^2 .
 \end{aligned}
\]
For the energy test in the same lemma set $N=M^2-4d^2r_-b(r_-)^2$ and
$V=Rb(R)^2-(a(R)-e)^2$. The entries are strict lower bounds for
$10^4$ times the indicated quantities. A dash means $N=M^2$.
\[
 \begin{array}{cc|rr|rrr}
 h&k&D_T&D_E&M&N&V\\ \hline
 4&1&1351&29&82566&8239&3\\
 4&2&13480&48&113&\text{---}&122\\
 6&1&11253&78&31853&1989&155\\
 6&2&1417&2&13&\text{---}&2
 \end{array}
\]
For example, in the last row $u=11/9$, $l=31/20$ and
$D_E=48907/207360000$. In the first row
$V=16R-(3+R^2-4/29)^2=31026439/84100000000$.

\subsection{Cylinder comparisons at height six}\label{app:six}
\emph{Coefficients after the maximum.}
In both rows $r_-R^2>1>r_-^2R$, so the bounds $q_0/R^2\le S\le1/r_-^2$
at interior extrema also hold at the endpoints. For $k=1$,
$q_0>0.99>r_-R$, whence $\sqrt S,\sqrt r\in[r_-,1/r_-]$ and
\[
 \frac1{r_-}<\frac{5(0.99)}{4R}\le\sqrt S\,J_{5/4}
 \le\frac5{4r_-(0.99)}<\frac2R .
\]
For $k=2$, $r_-R<(0.999)^3<q_0^3$ and
$1<3r_-^3/2\le r^3J_{3/2}\le3R^3/(2\cdot0.999)<3$.
These give $r_-\le2b_1\le1/r_-$ and $-1/r<c<0$.

\emph{The endpoint for the second crossing.}
In Lemma~\ref{lem:min6} put $t=m_0-d$ and $a=\sigma^2$. Then
$2s=t(Rm_0-at)$ and $4K=t^2(6a-(Rm_0-at)^2)$. These give
\[
 \begin{array}{c|ccc|rr}
 k&m_0&R&a&\floor{10^4s_k}&\floor{10^4K_k}\\ \hline
 1&37/10&11/10&420/451&21842&37875\\
 2&31/10&41/40&1&12210&37839
 \end{array}
\]
To check either bound, reduce the difference to $u+vd$ using
$d^2=3/2$. If $u,v$ have opposite signs, compare $2u^2$ with $3v^2$.

For the second row let $s_\pm,K_\pm$ be the lower and upper endpoints
given by the table. Set $\theta_\pm=\theta(s_\pm,K_\pm)$, so
$0<\theta_-\le\theta(s_2,K_2)<\theta_+<1$, and put
\[
 X_-=\frac{2\theta_-}{6-\theta_-},\qquad
 P_\pm=\frac{20A(s_\pm)/K_\mp-B(s_\mp)}{8s_\mp}.
\]
Clearing positive denominators gives
\[
 \frac{s_-+6}{12}-\frac{A'(s_-)}{A(s_-)}>\frac{31}{1000},\qquad
 P_--\frac{\mathcal D(s_-)}8>\frac{76}{1000},\qquad
 1+3X_-+3X_-^2-P_+>\frac2{1000}.
\]
In particular $P_->0$, so $P_-\le P(s_2,K_2)\le P_+$ by monotonicity
of $A$ and $B$. Since $X_-\le X$ and $A'/A,\mathcal D$ decrease,
these are the required endpoint comparisons.

\emph{Separation and the equatorial slope.}
For Proposition~\ref{prop:two6}, $\sqrt{r_-}>r_-$ gives
$A\le1/r_-+1/(1+r_-)$ for $k=1$. For $k=2$,
$\widetilde a(R)-a_0(r_-)=3607/196425>0$.
The resulting upper bounds $\bar A$ give
\[
 \begin{array}{c|ccc|c}
 k&\bar A&D&Z_+&(\bar A-1/4)D Z_+^2\\ \hline
 1&27800/16821&7921/7800&101/20&<37\\
 2&4921/3240&9409/9400&87/20&<25
 \end{array}
\]
Both bounds are less than $(25/4)^2$. The alternating series gives
\[
 \pi/4=\arctan(1/2)+\arctan(1/3)>
 1/2-1/24+1/160-1/896+1/3-1/81>25/32 .
\]
Finally, put $X=3r_-^{k-1}/2$. Since $\int_0^1t^2(1-t)^3\dd t=1/60$ and
$0<X\le2$, the coefficient of $X^2$ in the bound for $v(\sqrt X)$
satisfies $1/32+X/(480(4-X))\le1/(32-X)$. For $X=3/2,291/200$,
the expression $1-3X/4+X^2/(32-X)$ equals $-25/488$ and
$-107233/4887200$, respectively.

\subsection{Polar barriers at height eight}\label{app:eight}
We use the notation of Lemma~\ref{lem:cap8}. For $k=1$ the initial
slopes and the bound for $D$ follow from
\[
 \dot Y_-(0)<\frac{34}{31}<\frac{8b_0}{8b_0-1}<\frac{192}{175}<\dot Y_+(0),
 \qquad \frac{17}{48}\frac{250}{167}<\frac{11}{20}.
\]

For $k=2$, using $b_{0,-},b_{0,+}$ in $b'(0)$ and in $-3\mu$ gives
\[
 -\frac{21}{34}<-\frac{181}{300}<b'(0)<-\frac{591}{980}<-\frac{81}{136},
 \qquad \frac{2171}{1377}\le-3\mu\le\frac{9493}{5831}<\frac{30}{17}.
\]
The margin in the estimate for $T_+$ is at least
$1-y_0(b_{0,+}-a_+)^2-2b_{0,+}y_0(3/200)=1691/562500$.
Throughout the intercept interval, $B\ge80/49-21/50>6/5$,
$v\le7/10$ and $w\le112/1125<1/10$, so
$12B^3-1-20v-8w>12(6/5)^3-15-4/5>0$.

For the tangent comparisons, write $\epsilon=\pm1$, $J=\dot K$,
$\tau=Y\dot u/K$ and use the following expressions for the two flows.
\[
 \begin{array}{c|cccc}
 k&u&T&S_0&e\\ \hline
 1&1-t/4&1-2Yu^2&8(u+\tau)^2&b_{0,\epsilon}(u+2\tau)\\
 2&b_{0,-\epsilon}-a_\epsilon t&1-Yu^2&u(3u+4\tau)&u+2\tau
 \end{array}
\]
Here $S_0=M+YB$ with the indicated intercept for $k=2$.
Use $\dot\tau=\dot u-J\tau/K$ and $\ddot\tau=-J(2\dot\tau-\dot u)/K$.
Putting $A=2T\dot S_0-\dot T S_0$ and $C=\epsilon e+\lambda_\epsilon t$ gives
\[
 \begin{aligned}
 F_\epsilon&=K^{2-k}(\epsilon A-KC),\qquad
 \dot A=\dot T\dot S_0+2T\ddot S_0-\ddot T S_0,\\
 \dot F_\epsilon&=(2-k)JF_\epsilon/K+
 K^{2-k}(\epsilon\dot A-JC-K\dot C).
 \end{aligned}
\]
Use $\dot U_+=(\dot F_++U_+)/(1-t)$ for $t<1$ and $U_+(1)=-\dot F_+(1)$.
With $[v]=\floor{10^4v}$ the required entries are
\[
 \begin{array}{cc|rrrrr}
 (k,U)&t_* &[F_+(1)] &[U(0)] &[U(1)] &[U(t_*)] &[\dot U(t_*)]\\ \hline
 (1,U_-)&7/10 &-&123&197&69&-48\\
 (1,U_+)&1/5  &15&-&991&152&-13\\
 (2,U_-)&1/2  &-&-&1810&732&111\\
 (2,U_+)&-    &928&670&4580&-&-
 \end{array}
\]
For example, $F_+(1)=357603613133/228161025000000$ for $k=1$.
Using $[v]\le10^4v<[v]+1$ in the first three rows gives
$10^4L(0)$ in $(101,104),(154,156),(675,678)$ and
$10^4L(1)$ in $(54,56),(141,144),(787,790)$, respectively.

For the height integral, $K(1)\mathcal B(1)^3+2\dot{\mathcal B}$
equals $2\sqrt2(1063/32000)$ for $k=1$ and exceeds
$(3/5)(6/5)^3-81/100$ for $k=2$.
In the intersection formula, $4(-\dot{\mathcal B})\le\mathcal B(0)$ gives
$s\ge6/7$, and $qs^3<s^2$ gives
$3K(1)/14<Y(1)-\xi_k<K(1)/4$.
For $k=1$, $q=1007/1328<4/5$ and $Y(1)-y_0=1/300<3K(1)/14$.
For $k=2$, $Y(1)=y_0$ and $3q/14=45/224>1/5$.
Thus $3/4<\xi_2/y_0<4/5<\xi_1/y_0<1$.

\subsection{The two tangent integrals}\label{app:det}
For $F_\lambda$ in Lemma~\ref{lem:cap8}, write $Y=ct-dt^2$, $\psi(t)=N(Y(t))$,
$A=C_k^2/8$ and $g=\widehat B^{-2}-Y=e/(b_*-a_*t)^2-Y$, where
\[
 (e,b_*,a_*)=(1/2,1,1/4)\quad\text{or}\quad(1,49/30,81/200)
\]
for $k=1,2$, respectively. Thus $F_\lambda=\lambda Ag-\psi$. We have
\[
 \frac{\dddot F_\lambda}6=\frac{\lambda C_k^2 e a_*^3}{2(b_*-a_*t)^5}-2dK,
 \qquad \frac{\ddot F_\lambda(1)}2\ge K(1)^2-2dY(1).
\]
The first expression increases in $t$. For both flows,
$2dK(1)-C_k^2 e a_*^3/(2(b_*-a_*)^5)>1/200$
and $K(1)^2-2dY(1)>7/100$. This proves both derivative signs.

To check the determinants, set $l=v-u$ and use
\[
 \mathcal V(f)=10^4\big(f(x)/l^2,\ \dot f(x)/(2l),\ f[x,x,1]\big),
 \qquad V=\mathcal V(-\psi),\qquad U=\mathcal V(Ag).
\]
For $i=0,1,2$ write $v_i=\floor{V_i}$ and $u_i=\floor{U_i}$. The entries
follow by clearing denominators using
\[
 \begin{aligned}
 \dot\psi&=K(u+v-2Y), &\ddot\psi/2&=-d(u+v-2Y)-K^2,\\
 \dot g&=2e a_* /(b_*-a_*t)^3-K, &
 \ddot g/2&=3e a_*^2/(b_*-a_*t)^4+d
 \end{aligned}
\]
and $f[1/2,1/2,1]=4(f(1)-f(1/2))-2\dot f(1/2)$.
\[
 \begin{array}{cc|rrr|rrr}
 k& &v_0&v_1&v_2&u_0&u_1&u_2\\ \hline
 1&L&-2088&1798&5444&3785&-4360&4936\\
 1&R&192&3483&4115&1372&-2682&6129\\
 2&L&-2292&925&3784&2727&-1602&831\\
 2&R&0&3000&3548&6273&-2873&1155
 \end{array}
\]
For example, in the third row $l=64/125$ and
\[
 \left(-\psi(x),-\frac{\dot\psi(x)}2,-\psi[x,x,1]\right)
 =\left(-\frac{3003}{50000},\frac{148}{3125},\frac{4731}{12500}\right).
\]

Put $D=10^8\Delta/l^2=(V_0+\lambda U_0)(V_2+\lambda U_2)-(V_1+\lambda U_1)^2$
and $s_i=v_i+u_i$. Taking the appropriate endpoints of the unit intervals
in the table gives
\[
 \begin{aligned}
 0&<v_1^2-\max_{j=0,1}(v_0+1)(v_2+j)\le-D(0)
 \le (v_1+1)^2-\min_{j=0,1}v_0(v_2+j)=:H_0,\\
 D'(0)&\ge\min_{j=0,1}v_0(u_2+j)+v_2u_0-2v_1(u_1+1)=:J,\\
 D(1)&\ge s_0s_2-\max\{s_1^2,(s_1+2)^2\}=:M .
 \end{aligned}
\]
Let $j_*=\floor{1000J/H_0}$, $m_*=\floor{1000M/H_0}$ and
$E=i j_*m_*-(800-i)1000(1000+m_*)$.
\[
 \begin{array}{cc|rrr|rr|r|r}
 k&&H_0&J&M&j_*&m_*&i&E\\ \hline
 1&L&14605561&25972048&11051016&1778&756&454&2676272\\
 1&R&11348176&25498394&15376807&2246&1355&349&17170\\
 2&L&9532696&11373874&1549196&1193&162&686&112476\\
 2&R&9006001&39488604&29485278&4384&3273&184&8017088
 \end{array}
\]
The smallest margin is in row two, where
\mbox{$E=349\cdot2246\cdot1355-451\cdot1000\cdot2355=17170>0$}.
In each row $H>0$, $1000a\ge j_*>0$ and $1000b\ge m_*>0$. Since $E>0$,
\[
 w=\frac1{1+ab/(1+b)}\le
 \frac1{1+j_*m_*/(1000(1000+m_*))}<\frac i{800}.
\]

\subsection{The distance and slope at height \texorpdfstring{$7/2$}{7/2}}\label{app:slope}
For the distance $Q$ in Lemma~\ref{lem:cap8}, choose $q_\pm$ as below. Then
$f(L)<q_-<\Phi(T_-(y_0))<Q(z_0)<\Phi(T_+(Y_+(1)))<q_+<G(L)$.
\[
 \begin{array}{c|cc|ccc}
 k&q_-&q_+&f(\ell)&f(L)&f'(L^-)\\ \hline
 1&137/200&1&4/15&6533/9675&-42128/249615\\
 2&77/100&6/5&34/105&15967/21150&-42086/298215
 \end{array}
\]
Indeed, for $k=1$, squaring $1-d_\pm$ gives
$d_-:=38/625<d_0<609/10000=:d_+$. Then
$d_-^2(3969/31)>q_-^2$, $249d_+^2<1$ and $4d_+<f(L)$.
For $k=2$, $d_0=1/5$ and
\[
 47/50<y_0(b_{0,-}-a_-)^2<y_0(b_{0,+}-a_+)^2<97/100.
\]
Thus $\Phi(T_-(y_0))^2>47/75$ and $\Phi(T_+(Y_+(1)))^2<97/75$.
Also $G'=(3z^4+36)/(\mathcal H')^2>0$ and $G(6)=30/17$.

At $Q=G$, $v=12d/(z^2-6)$ and $1-d^2-r^2(1+2d)=2rd^2$.
For the lower barrier, $(1+4d)r^2-1=d(2-7d+4d^2)>0$.
The two expressions for $15g$ differ by $3+2t+2t^2$.
The gaps between $3z^2,15z$ and the respective tangents
$50+27t,56+15t$ are $3t^2+43/4,23/2$.

To check the contact polynomial $P$, put $D=D_k(z,f)$, equal to
$z^2/8$ or $g/2$, respectively. Differentiation gives
\[
 \begin{aligned}
 P'&=zg''-2z+\tfrac12g'(z^2-6g)+zg-\omega(\mathcal H z^2D)',\\
 P^{(4)}&=\begin{cases}
 -416/25-\omega(105z^3-90z),&k=1,\\
 -264/25+\omega(168z^3-972z^2+628z+1944/5),&k=2.
 \end{cases}
 \end{aligned}
\]
With $T=P(9/2)+tP'(9/2)$, the last six columns give $\floor{100v}$ for each quantity $v$.
\[
 \begin{array}{cc|rrrr|rr}
 k&d_0&T(\ell)&(P-T)(\ell)&T(L)&(P-T)(L)&-P^{(4)}(\ell)&-P^{(4)}(L)\\ \hline
 1&d_-&25&43&22&13&1774&2394\\
 1&d_+&25&43&22&12&1775&2395\\
 2&1/5&15&48&30&630&1193&58
 \end{array}
\]
The quantities inside the floor functions are affine in $d_0$. For $k=2$,
$P^{(6)}=72\omega(14z-27)>0$, so the endpoint signs suffice.
On the constant extension the derivative of the bound for $Q'$ is
$-f(L)/2+d_0z/4<0$ for $k=1$ since $z\le8$ and $4d_+<f(L)$, and
$-(1-d_0)f(L)/2<0$ for $k=2$.

Finally, $\mathcal H(\ell)=175/8$ gives $W(\ell)<7105/1224726<1/160$
for $k=1$ and $W(\ell)=35000/2464821<1/70$ for $k=2$.
Hence $W(\ell)<3/200$ and $W(\ell)/f(\ell)<1/20$.
Together with $f(\ell)>11/50$ and $G(\ell)=175/246<18/25$,
these bounds give \eqref{eq:q8} from \eqref{eq:cap8-sharp}.

\subsection{Crossing and separation at heights four and eight}\label{app:distance}
\emph{The last arc at height eight.}
By Appendix~\ref{app:slope}, $w=W(\ell)<1/M_k$ with $M_1=160$ and $M_2=70$.
Then $r^{-3/2}<(70/69)^2<2$ on $[1-w,1]$.
With $f_0=f(\ell)$ we have $401(2+f_0^{-2})<M_k^2$ in both cases.
Completing the square gives $(3Q^2-rzQ)/2\ge-(rz)^2/24$. The strict
margin in the estimate for $q^3Q'$ in Lemma~\ref{lem:max8} follows from
\[
 1-\frac3{800}-\frac{49}{96}-\frac1{4\cdot69}
 -\frac{G(\ell)}{\ell-2}=\frac{27007}{3394800}>0 .
\]
Also $(1+3d)(1-d)^2-1=d(1-5d+3d^2)>0$ for $0<d<w$.

\emph{Inside the cylinder.}
Under the assumption $\xi<1$ in Proposition~\ref{prop:one48},
use $\sqrt r>5/6$, $\sqrt S>3/4$, $1+p^2<5/4$ and $J_\gamma\ge\gamma$.
The entries are strict upper bounds from \eqref{eq:phase6}.
\[
 \begin{array}{c|ccc}
 k&a_0&2b_1&2c\\ \hline
 1&10/7+6/11&24/19&20/7-15/8\\
 2&(2+10/7)/2&3r/2&10/7-147/200
 \end{array}
\]
They are less than $2,r+S,1$, respectively, since $S>3/5$ and
$7/10<r\le1$.

\emph{Outside the cylinder.}
The height-four barriers give $B_-(1)^2<400/401$, so
$\tan\chi_*>1/20$. On $[m,Z]$ we have
$C^2\le(27/8)^2(6/5)^3/4=19683/4000<4A$.
On $[\xi,m]$, for $k=1$, $J_{5/4}\le(5/4)(1+p^2/4)\le13/10$ and
$R^3<9/4$, so $r\sqrt S\,J_{5/4}< (3/2)(13/10)<2$.
For $k=2$, \eqref{eq:band6} and Lemma~\ref{lem:max8} give $|p|<0.27$
at both heights. Hence $J_{3/2}\le(3/2)(1+p^2/2)<8/5$ and
$r^3J_{3/2}<(6/5)^3(8/5)<3$. Thus $c+1/r>0$ in both cases.
Since $B\le1/2$ and $\omega>1$, we have $B(1+P(0))<3/2<2\omega$.

\needspace{10\baselineskip}
For the final comparison in Proposition~\ref{prop:one48}, use
$\pi>25/8$ from Appendix~\ref{app:six} in \eqref{eq:outer48}. The
rational bounds on $\mu$ and $\omega(Z_+-1)$ follow from the last two columns.
\[
 \begin{array}{c|ccc|ccc}
 k&A&B_0&Z_+&w&B_0(4w+25/8)/(8A)&(A/w)(Z_+-1)\\ \hline
 1&3/2&100/231&27/8&11/9&14425/49896&513/176\\
 2&91/55&1/2&13/4&41/32&1815/5824&6552/2255
 \end{array}
\]
The penultimate column exceeds $2/7$ by $169/49896$ and $151/5824$,
respectively. The last column is at most $513/176$.

\section*{Methodology and use of AI}
Motivated by the rigidity theorem of Gao, Li, and Ma~\cite[Theorem~1.4]{glm2018},
the authors asked whether strict $k$-convexity suffices for roundness
and proposed constructing rotationally symmetric counterexamples.
They used OpenAI's ChatGPT and Codex to help develop and refine proofs,
particularly the barriers and weighted Wronskian comparisons in
Section~\ref{sec:low} and the exact estimates in Appendix~\ref{app:checks}.
The tools also assisted with verification scripts, reference checks,
revisions to the abstract and introduction, English editing, and
\LaTeX{} preparation. The authors take full responsibility for the
mathematics, exposition, and attribution.

\needspace{12\baselineskip}

\end{document}